\documentclass[11pt,a4paper,reqno]{amsart}
\usepackage[T1]{fontenc}
\usepackage{lmodern,amssymb,mathrsfs}
\usepackage[final,expansion=false]{microtype}
\usepackage[a4paper,textwidth=150mm,textheight=231mm,centering,headsep=7mm,headheight=15pt]{geometry}
\usepackage{enumitem}
\usepackage{needspace}
\usepackage[hidelinks,bookmarksnumbered,hypertexnames=false,unicode]{hyperref}
\hypersetup{pdftitle={Exponential Equidistribution of Inverse Images of Algebraic Cycles in Projective Space},
 pdfauthor={Qunhuan Liu, Yizhe Yang, and Zhanpeng You},
 pdfsubject={Holomorphic dynamics and positive closed currents},
 pdfkeywords={equidistribution, projective endomorphisms, Green currents, algebraic cycles}}
\setlist[enumerate]{label=\textup{(\roman*)},leftmargin=2em,itemsep=2pt,topsep=4pt,parsep=0pt}
\allowdisplaybreaks[1]
\numberwithin{equation}{section}
\newtheorem{mainthm}{Theorem}

\newtheorem{thm}{Theorem}[section]
\newtheorem{prop}[thm]{Proposition}
\newtheorem{lem}[thm]{Lemma}
\newtheorem{cor}[thm]{Corollary}
\theoremstyle{definition}
\newtheorem{example}[thm]{Example}
\newcommand{\PP}{\mathbb P}
\newcommand{\C}{\mathbb C}
\newcommand{\R}{\mathbb R}
\newcommand{\B}{\mathbb B}
\newcommand{\A}{\mathcal A}
\newcommand{\E}{\mathcal E}
\newcommand{\M}{\mathcal M}
\newcommand{\eps}{\varepsilon}
\newcommand{\dd}{\mathrm d}
\newcommand{\dc}{\mathrm d^c}
\newcommand{\ddc}{\mathrm d\mathrm d^c}
\newcommand{\p}[2]{\left\langle #1,#2\right\rangle}
\newcommand{\id}{\mathrm{id}}
\newcommand{\reg}{\mathrm{reg}}
\newcommand{\topdeg}{\deg_{\rm top}}
\newcommand{\Ch}{\operatorname{Chow}}
\newcommand{\dist}{\operatorname{dist}}
\newcommand{\supp}{\operatorname{supp}}
\newcommand{\codim}{\operatorname{codim}}
\newcommand{\ord}{\operatorname{ord}}
\newcommand{\Vol}{\operatorname{Vol}}
\newcommand{\Jac}{\operatorname{Jac}}
\newcommand{\Lip}{\operatorname{Lip}}
\newcommand{\av}{\operatorname{Av}}
\newcommand{\arx}[1]{\href{https://arxiv.org/abs/#1}{arXiv:#1}}
\newcommand{\mc}{\operatorname{max}}
\newcommand{\ta}{\hyperref[thmA]{Theorem~A}}
\newcommand{\tb}{\hyperref[thmB]{Theorem~B}}
\newcommand{\tc}{\hyperref[redcor]{Theorem~C}}
\newcommand{\K}{\mathcal K}
\newcommand{\Y}{\mathcal Y}
\newcommand{\J}{\mathcal J}
\newcommand{\Crit}{\operatorname{Crit}}
\newcommand{\Chd}{\operatorname{dist}_{\rm Ch}}
\newcommand{\dual}[2]{\left\|#1\right\|_{-#2}}
\newcommand{\lf}[1]{\left\lfloor #1\right\rfloor}
\newcommand{\lc}[1]{\left\lceil #1\right\rceil}
\newcommand{\Cst}{C_{\Y}}
\newcommand{\dstar}{\lambda_*}
\title[Exponential equidistribution of inverse images]{Exponential equidistribution of inverse images of algebraic cycles in projective space}
\author[Q.~Liu]{Qunhuan Liu}
\author[Y.~Yang]{Yizhe Yang}
\author[Z.~You]{Zhanpeng You}
\email[Qunhuan Liu]{\href{mailto:liuqunhuan23@mails.ucas.ac.cn}{liuqunhuan23@mails.ucas.ac.cn}}
\email[Yizhe Yang]{\href{mailto:yangyizhe24@mails.ucas.ac.cn}{yangyizhe24@mails.ucas.ac.cn}}
\email[Zhanpeng You]{\href{mailto:youzhanpeng23@mails.ucas.ac.cn}{youzhanpeng23@mails.ucas.ac.cn}}
\date{}
\begin{document}
\begin{abstract}
We prove the equidistribution conjecture of Dinh and Sibony for holomorphic endomorphisms $f$ of $\PP^k$ of degree $d\ge2$. Let $T$ be the Green current of $f$ and $Z$ an effective cycle of codimension $p$ and degree $s>0$. If $Z$ meets every irreducible component of every proper totally invariant algebraic set properly, then $s^{-1}d^{-pn}(f^n)^*[Z]$ converges exponentially to $T^p$ on $C^2$ test forms. For each $1<\lambda<d$, proper intersection with a suitable finite family of periodic subvarieties yields the rate $O(\lambda^{-n})$. We also give sharp degree asymptotics for reduced inverse images and prove that exponential equidistribution persists after normalization by their own degrees.
\end{abstract}
\maketitle

\section{Introduction}\label{intro}
\subsection{The equidistribution problem}
Let $f$ be a holomorphic endomorphism of $\PP^k$ of algebraic degree $d\ge2$, $\omega$ the Fubini--Study form with $\int_{\PP^k}\omega^k=1$ and $T$ the Green current of $f$. Given a smooth positive closed $(p,p)$ form $S$ of mass one, one knows that $d^{-pn}(f^n)^*S$ tends to $T^p$, with an error $O(d^{-n})$ on $C^2$ forms (see \eqref{greenrate}). What happens if we take for $S$ the current of integration over a subvariety, suitably normalized?

Fix $1\le p\le k$ and put
\[
                     q=k-p,\qquad r=q+1.
\]
We shall allow a nonzero effective $q$-cycle $Z$ and denote its integration current, support and degree by $[Z]$, $|Z|$ and $\deg Z$, respectively. The question is for which $Z$ one has
\begin{equation}\label{Q}
      Q_n(Z):=\frac{(f^n)^*[Z]}{d^{pn}\deg Z}
                     \longrightarrow T^p,\qquad
      T=\lim_{n\to\infty}d^{-n}(f^n)^*\omega .
\end{equation}
Here and in what follows, unless otherwise stated, the components of the inverse image are counted with multiplicities. In particular $\deg(f^n)^*Z=d^{pn}\deg Z$ and $\|Q_n(Z)\|=1$.

Consider for a moment the mapping $z\mapsto z^d$ of $\PP^1$. The inverse images of $1$ under its $n$th iterate are the roots of $z^{d^n}=1$, whereas $0$ has just one inverse image $0$, of multiplicity $d^n$. The same difficulty occurs in $\PP^k$ if we take a point in a proper algebraic subset $E$ which is \emph{totally invariant}, i.e., $f^{-1}E=E$. All the inverse images of such a point belong to $E$.

If $Z$ has positive dimension, it is in general too much to require that $|Z|$ be disjoint from $E$. Even a line intersects every hyperplane in $\PP^k$. Dinh and Sibony proposed in \cite[Conjecture~1.4]{DS08} that it should suffice for \eqref{Q} that $Z$ intersect each irreducible component of each such $E$ properly. In \cite[Conjecture~3.1 and the questions following it]{DS} they further asked how fast the convergence can be if proper intersection is required with certain other subvarieties.

We give an affirmative answer to the conjecture of Dinh and Sibony for all $p$. We shall prove more precisely that the convergence is exponential and that the exponent can be chosen independently of $Z$. We shall also see to what extent one can prescribe this exponent.

Let us recall some results concerning \eqref{Q}. In the case of points Dinh and Sibony \cite[Theorems~1.1 and~1.3]{DSspeed} gave exponential estimates in which the distance of the point to an exceptional set enters logarithmically. The case of hypersurfaces was studied by Favre and Jonsson \cite[Theorem~A and Corollary~B]{FJ} in dimension two and by Dinh and Sibony \cite[Theorem~1.1]{DS08} in arbitrary dimension. Under suitable assumptions they proved the convergence in \eqref{Q}. We refer to Taflin \cite[Theorem~1.2]{Taflin} for exponential estimates in this case.

In arbitrary codimension one can first ask the question for a linear subspace $L$ of $\PP^k$. It follows from a theorem of Russakovskii and Shiffman \cite[Corollary~1.4]{RS} that $d^{-pn}(f^n)^*([L]-\omega^p)$ tends weakly to zero outside a pluripolar set of $L$ in the Grassmannian. Applying \eqref{greenrate} to $\omega^p$ one obtains \eqref{Q} for all these $L$. Here $f$ is arbitrary.

If one is allowed to choose $f$ in a Zariski open dense family, Dinh and Sibony \cite[Theorem~5.4.4]{DSsuper} proved that one has uniform convergence for all positive closed currents of mass one in each bidegree. For generic $f$, exponential estimates on log-H\"older forms $\Phi$ with a bound on $\|\ddc\Phi\|_*$ were obtained by Vergamini \cite[Theorem~1.2]{Vergamini}.

Of particular interest to us are two results of Ahn for a given $f$. Ahn proved exponential convergence assuming first that the current is smooth near a suitable proper invariant analytic set \cite[Theorem~1.3]{Ahn} and then that its super-potentials are bounded near such a set \cite[Theorem~1.2]{Ahn2}. Suppose, for instance, that $Z$ meets this set transversally at a point $x$ where $Z$ is smooth and reduced. Then $\nu([Z]/\deg Z,x)=1/\deg Z>0$, whereas the boundedness assumption would give $\nu([Z]/\deg Z,x)=0$ by \cite[Theorem~4.20]{Ahn2}.

There is also a difference between the cases $p=1$ and $p>1$. In the former case a quasi-potential of $[Z]$ is a quasi-plurisubharmonic function and one may estimate its values along the orbits of $f$. What can take the place of these values when the quasi-potential is a current of bidegree $(p-1,p-1)$? We shall construct a positive current of this bidegree whose mass can be estimated by varying $Z$ in a holomorphic family.

\subsection{Main results}
Recall that a proper irreducible subvariety $Y$ of $\PP^k$ is said to be \emph{periodic} if $f^sY=Y$ for some $s\ge1$. We say that $Z$ intersects $Y$ \emph{properly} if
\begin{equation}\label{proper}
       \dim(|Z|\cap Y)\le\dim Y-p,\qquad \dim\varnothing=-\infty .
\end{equation}
In particular, if $\dim Y<p$, proper intersection means disjointness. Write $\mathscr H_f$ for the family of irreducible components of all proper totally invariant algebraic sets. This family is finite by \cite[Theorem~1.1]{DS}. It consists precisely of the proper irreducible subvarieties $H$ for which $(f^s)^{-1}H=H$ for some $s\ge1$ (Section~\ref{centers}). Its union $\E$, possibly empty, is the largest proper totally invariant algebraic set.

We use the chordal distance between Chow forms on the Chow space $\Ch_{q,s}$ of effective $q$-cycles of degree $s$ in $\PP^k$, with the convention that the distance to the empty set is one. If $S$ is a $(p,p)$ current, we write
\[
 \dual S\alpha=\sup_{\|\Phi\|_{C^\alpha}\le1}|\p S\Phi|,
                   \qquad 0<\alpha\le2 ,
\]
where $\Phi$ ranges over smooth $(q,q)$ forms. We use the Lipschitz norm for $\alpha=1$ and the $C^2$ norm for $\alpha=2$. By smoothing, the estimates extend to $C^\alpha$ tests.

\Needspace{15\baselineskip}
In our first result the exceptional family $\A$ can be chosen before the degree $s$ of the cycle is specified.
\begin{mainthm}\label{thmA}
For every $1<\lambda<d$ there is a finite family $\A=\A(f,p,\lambda)$ of proper irreducible periodic subvarieties with the following properties. For $s\ge1$ put
\[
 \Delta_s=\{Z\in\Ch_{q,s}:\text{\eqref{proper} fails for some }Y\in\A\},
 \qquad L_s(Z)=1+\log\frac1{\Chd(Z,\Delta_s)} .
\]
The set $\Delta_s$ is algebraic and contains no irreducible component of $\Ch_{q,s}$. For every $Z\in\Ch_{q,s}\setminus\Delta_s$, every $n\ge0$ and $0<\alpha\le2$,
\begin{equation*}\tag{A}\label{Agoal}
 \dual{Q_n(Z)-T^p}\alpha
 \le C_{f,p,\lambda,s,\alpha}
        \min\{1,(L_s(Z)\lambda^{-n})^{\alpha/2}\}.
\end{equation*}
\end{mainthm}

\Needspace{9\baselineskip}
Suppose now that we are given only the intersection condition in the conjecture of Dinh and Sibony. Our second result is the following.
\begin{mainthm}\label{thmB}
There exists $\dstar=\dstar(f,p)>1$ such that for every $s\ge1$ and every compact $\K\subset\Ch_{q,s}$ consisting of cycles meeting each $H\in\mathscr H_f$ properly,
\begin{equation*}\tag{B}\label{Bgoal}
       \dual{Q_n(Z)-T^p}\alpha
           \le C_{f,p,\K,\alpha}\dstar^{-n\alpha/2},
    \qquad Z\in\K,\quad n\ge0,\quad 0<\alpha\le2 .
\end{equation*}
\end{mainthm}
Taking the minimum of $\dstar(f,p)$ over $1\le p\le k$, we may even take $\dstar$ to depend only on $f$.

Can we take for $\dstar$ in \tb\ any number between $1$ and $d$, as in \ta? The following example shows that the multiplicity at a single fixed point may prevent this, even if the backward orbit of the point is Zariski dense.

\begin{example}\label{obstruction}
Let $d\ge3$. On the affine chart $\C^k$ apply $P(t)=t^{d-1}(1+t)$ to each coordinate. Homogenization with last coordinate $z_{k+1}^d$ gives an endomorphism of $\PP^k$. For a general codimension $p$ linear subspace $V$ through the affine origin $o$, the hypotheses of \tb\ hold and
\begin{equation}\label{speedob}
             \dual{Q_n(V)-T^p}{2}\ \ge\
                     c\big((d-1)/d\big)^{pn}.
\end{equation}
\end{example}
Indeed, by \eqref{speedob} one must have $\dstar\le(d/(d-1))^p$, which tends to $1$ as $d$ tends to infinity with $p$ fixed. In \ta\ one can simply add $\{o\}$ to $\A$. The proof of the example will be given in Section~\ref{conjectures}.

\subsection{Equidistribution and degree growth of reduced inverse images}\label{reducedintro}
In the question on Hausdorff volume raised by Dinh and Sibony after \cite[Conjecture~3.1]{DS}, a component of an inverse image is counted only once. Already for a point $x$ this leads to the problem of estimating the number of distinct points of $f^{-n}(x)$.

For a finite flat endomorphism inducing a separable extension of function fields, Xie \cite[arXiv version, Corollary~1.21]{Xie} proved that $(\# f^{-n}(x))^{1/n}$ tends to $\topdeg f$ if the backward orbit of $x$ is Zariski dense. In our situation one may ask whether $\# f^{-n}(x)/d^{kn}$ itself has a positive limit.

More generally, given a reduced algebraic set $V$ of pure codimension $p$, how much of the degree $d^{pn}\deg V$ remains if we count every component once? And if \eqref{Q} holds for $V$, do we still have equidistribution after this operation?

\Needspace{21\baselineskip}

\begin{mainthm}\label{redcor}
Let $V\subset\PP^k$ be a nonempty reduced algebraic set of pure codimension $p$ and degree $s$. Put $V_n=(f^{-n}V)_{\rm red}$. There exists $b(V)\in[0,1]$ such that
\begin{equation*}\tag{C}\label{redlimit}
             \frac{\deg V_n}{d^{pn}s}=b(V)+O_{f,p}\bigl(s^{p-2}d^{-n}\bigr).
\end{equation*}
The bound is uniform at fixed degree and codimension. We have $b(V)=0$ if and only if $V\subseteq\E$, and $b(V)=1$ if and only if no irreducible component of $V$ is contained in the branch locus of any iterate of $f$.

If $Q_n(V)\to T^p$ weakly, then $b(V)>0$ and
\[
                   \frac{[V_n]}{\deg V_n}\longrightarrow T^p
                   \quad\text{weakly}.
\]
If $\dual{Q_n(V)-T^p}2=O(e^{-an})$ for some $a>0$, then
\[
                   \dual{\frac{[V_n]}{\deg V_n}-T^p}2=O\bigl(e^{-an}+d^{-n/2}\bigr).
\]
\end{mainthm}
In particular, the exponent $a$ is preserved whenever $0<a\le\tfrac12\log d$.

The remainder in \eqref{redlimit} cannot be improved even for a point satisfying the hypothesis of \tb. Take $P(z)=z^2(1+z)$ and $V=\{0\}$ in Example~\ref{obstruction}. The critical point $-2/3$ maps to $4/27$ and stays on the positive real axis thereafter. Thus the only critical point over the backward orbit of $0$ is $0$ itself, of local degree two. If $N_n=\#P^{-n}(0)$, we lose just one point at each step, i.e., $N_{n+1}=3N_n-1$, $N_0=1$. Hence
\[
                  \frac{N_n}{3^n}=\frac12+\frac12\,3^{-n}.
\]
The backward orbit being infinite, $0\notin\E$. In this example we have exponential equidistribution and $b(V)=1/2$.

Let us note a consequence of \tc. If $Q_n(V)$ converges weakly to $T^p$, multiplying the convergence for the reduced images by the quotient in \eqref{redlimit} gives
\[
             \frac{[V_n]}{d^{pn}\deg V}\longrightarrow b(V)T^p .
\]

Take another such $V'$ of the same degree and codimension. Let $\Vol$ denote volume for a fixed Hermitian metric. Taking the trace measures in the two convergences, we get for any open set $U$ of positive $T^p$ trace mass whose boundary has zero trace mass,
\[
 \lim_{n\to\infty}\frac{\Vol(V_n\cap U)}{\Vol(V'_n\cap U)}
                   =\frac{b(V)}{b(V')}.
\]
For very general reduced targets this limit is one, since components in the branch loci of iterates occur only on a countable union of proper closed sets. In general no nonempty Zariski open set suffices, even for points of $\PP^1$ (Section~\ref{branchvol}).

\subsection{Consequences for the Dinh--Sibony conjectures}\label{conjectures}
For fixed targets the two questions on the speed raised after \cite[Conjecture~3.1]{DS} are answered by \ta\ and \tb. Indeed \eqref{Agoal} gives $O_{V,\lambda,\alpha}(\lambda^{-n\alpha/2})$ for each $V$ in a Zariski open dense subset of $\Ch_{q,s}$. In particular we can take a general projective translate of any given reduced target (Section~\ref{chow}).

\Needspace{6\baselineskip}
We state explicitly the consequence of \tb\ for \cite[Conjecture~1.4]{DS08}.
\begin{cor}\label{invcor}
Let $V$ be a pure codimension $p$ analytic subset of degree $s$ meeting every member of $\mathscr H_f$ properly. Then
\[
 \dual{d^{-pn}(f^n)^*[V]-sT^p}\alpha
 \le C_{V,\alpha}\dstar^{-n\alpha/2}.
\]
\end{cor}
By Chow's theorem $V$ is algebraic. Apply \tb\ with $\K=\{V\}$ and multiply \eqref{Bgoal} by $s$. Upon normalizing $[V]$ to have mass one we obtain also the assertions of \cite[Conjecture~10]{DS16} and \cite[Conjecture~5.2]{DinhICM}.

\begin{proof}[Proof of Example~\ref{obstruction}]
The set $B=\bigcup_{n\ge0}P^{-n}(0)$ cannot be finite, for $P$ would permute $B$, whereas $P(0)=P(-1)=0$. Since the union is increasing, the backward orbit of $o$ is $B^k$, a Zariski dense set. In particular $o\notin\E$. The hyperplanes through $o$ have no base points on any $H\in\mathscr H_f$, so $p$ general members cut all these $H$ properly.

Put $m=(d-1)^n$. Write $P^{\circ n}(t)=t^mU_n(t)$ near zero, $U_n(0)\ne0$, and make the change of variable $t\mapsto tU_n(t)^{1/m}$ in each factor. The germ of the inverse cycle at $o$ is given in the new coordinates by $p$ independent linear combinations of the monomials $z_1^m,\ldots,z_k^m$. The power map being finite, this cone is a complete intersection. Its multiplicity is $m^p$ by homogeneous B\'ezout, with the usual interpretation as length for $p=k$.

On a small polydisk about $o$ all iterates are bounded, whence $T=0$ on a smaller polydisk by Cauchy's estimates. Take $\chi\ge0$ smooth, supported in the latter and equal to $1$ near $o$. By Lelong monotonicity $\p{(f^n)^*[V]}{\chi\omega^q}\ge cm^p$. Dividing by $d^{pn}$ gives \eqref{speedob}.
\end{proof}

The dependence on the Chow distance in \eqref{Agoal} allows the target to vary with $n$.
\begin{cor}\label{moving}
If $Z_n\in\Ch_{q,s}\setminus\Delta_s$ and $L_s(Z_n)=O(\theta^n)$ with $1\le\theta<\lambda$, then
$\dual{Q_n(Z_n)-T^p}\alpha=O((\theta/\lambda)^{n\alpha/2})$.
\end{cor}
Some control of this distance is indispensable. For $f(z)=z^d$ on $\PP^1$ take $Z_L=\{e^{-L}\}$, $L>0$. The Green measure is carried by the unit circle, the $n$th inverse images of $e^{-L}$ by the circle of radius $e^{-L/d^n}$. The smooth function
\[
          \phi(z)=\frac{1-|z|^2}{1+|z|^2},\qquad \phi(\infty)=-1,
\]
satisfies
\[
 \p{Q_n(Z_L)-T}{\phi}
    =\frac{1-e^{-2L/d^n}}{1+e^{-2L/d^n}}
    =\tanh(L/d^n).
\]
If we choose $L=d^n$, this difference is always $\tanh(1)$. Each $Z_L$ has infinite backward orbit and satisfies the hypothesis of \tb\ individually. The limit of the $Z_L$, however, is the totally invariant point $0$. Thus one cannot dispense with the dependence on $Z$ in \ta\ or with the compactness assumption in \tb.

\subsection{Ideas of the proofs}

\emph{Structural disks.}
Move $Z$ by a holomorphic disk of projective automorphisms centered at the identity. Averaging over such disks and over an annulus in the parameter as in Dinh and Sibony \cite{DSsuper} gives a smooth positive closed form $S(Z)$ of mass one. Jensen's formula for the family of inverse images under $f^n$ gives a positive $(p-1,p-1)$ current $K_n(Z)$ with
\[
             \ddc K_n(Z)=d^{-pn}(f^n)^*S(Z)-Q_n(Z).
\]
As the first term on the right tends to $T^p$ with speed $O(d^{-n})$ by \eqref{greenrate}, it suffices, by integration by parts, to estimate the mass of $K_n(Z)$.

Where does the use of one complex parameter enter the estimate? The total space of our family has dimension $q+1$. Accordingly, the trace mass of $K_n(Z)$ on a ball of radius $\rho$ is at most $C\rho^{2(q+1)}(1+|\log\rho|)$. On the other hand, the $\rho$-neighborhood of an algebraic set of pure dimension $q$ and degree $a$ can be covered by $Ca\rho^{-2q}$ balls of radius $3\rho$. Thus in any codimension we gain the factor
\[
 \underbrace{\rho^{2(q+1)}}_{\text{mass in one ball}}\,\cdot\,
 \underbrace{\rho^{-2q}}_{\text{number of balls}}=\rho^2 .
\]
Let us cut the logarithm in Jensen's formula at height $t$. The integral of the truncated function is at most $rt d^{-n}$. For the remaining integral we need consider only $x$ such that $\dist(f^nx,|Z|)\le Ce^{-t}$. Suppose that all such $x$ lie within distance $\rho$ of a set as above. Then by Proposition~\ref{tube},
\[
  \|K_n(Z)\|\le rt d^{-n}+Ca\rho^2(1+|\log\rho|).
\]

\emph{The covering argument for \ta.}
How can one find such an algebraic set? A natural choice would be $f^{-n}|Z|$. We have some freedom here, since only the dimension and degree occur in the estimate. We use the Chow form of $Z$ to find $p$ equations $P$ vanishing on $|Z|$ whose common zero set $V(P)$ has dimension $q$ and intersects the prescribed periodic subvarieties properly. We shall use $f^{-n}V(P)$. The logarithm in \eqref{Agoal} comes from the choice of $P$.

We are thus led to estimate the distance to a common zero of $P\circ f^n$ in terms of the values of these functions. On a suitable slice the functions themselves define a finite covering of a ball. We have to bound its degree from above and the radius of the ball from below. The difficulty occurs when pulling back near a periodic subvariety, where too many sheets may come together. Proper intersection makes it possible to construct the covering on the subvariety first, by induction, and then to transport it to the given point.

In this way we obtain a superexponentially small $\rho$ with $td^{-n}\le C_sL_s(Z)\lambda^{-n}$. This more than compensates for the exponential growth of the degree of $f^{-n}V(P)$.

\emph{Induction and counting for \tb.}
A periodic subvariety used in this induction may lie in $|Z|$, as does the point $o$ in Example~\ref{obstruction}. For a suitable iterate the comparison of inverse images still works away from a finite union $A$ of periodic subvarieties containing $\E$. We distinguish two cases near $A$.

On $H\in\mathscr H_f$ meeting $|Z|$, we have a problem of the same kind for $Z\cdot H$. The intersection condition is inherited and the dimension of the cycle has dropped. We deform the identity to a projection onto $H$ and use two mean inequalities in the parameter to pass from the estimate on $H$ to one in a neighborhood of $H$.

Away from $\E$ we use a counting argument. An orbit which comes very close to $A$ remains close for a long time, whereas at each backward step there is a definite probability of leaving this neighborhood. To make this observation bear on the integral $\int K_n(Z)\omega^r$, we replace the copies of $\omega$ one by one by normalized pullbacks at well separated times. Integration by parts in one factor brings in the normalized inverse cycle multiplied by $q$ forms. All these factors are now pullbacks by a common iterate, and the integral counts inverse images with their multiplicities.

\emph{Removing multiplicities in \tc.}
To compute the loss of degree at the $n$th step it suffices to consider the components in the critical hypersurface of $f$. On this hypersurface only $p-1$ equations are needed in B\'ezout's theorem. This saves a factor $d^n$ and gives \eqref{redlimit}.

If $V\subseteq\E$ we can use the same argument on a hypersurface containing $\E$ to get $b(V)=0$. If $V\not\subseteq\E$, Dinh and Sibony's result \cite[Lemma~6.10]{DS08} gives $b(V)>0$. Only the latter case can occur under \eqref{Q}, since the trace measure of $T^p$ gives no mass to $\E$.

Reducing at time $m$ leaves a loss of only $O_V(d^{-m})$ in the subsequent pullbacks, relative to $d^{pn}\deg V$. By positivity we may use the structural disk of $(f^m)^*V$. Moving the deformation back to $V$ costs $O(d^{-(n-m)})$ by Lemma~\ref{compare}. We take $m=\lf{n/2}$ and apply Corollary~\ref{masscriterion} to $V$.

\section{Structural disks and mass estimates}\label{cycles}
We shall associate to $Z$ a positive current $K_i(Z)$ such that \eqref{Q} holds if and only if $\|K_i(Z)\|$ tends to zero. We make the construction for an arbitrary effective cycle $W\ne0$, since later on we shall have to take for $W$ itself an inverse image.

We put $\dc=\frac{i}{2\pi}(\bar\partial-\partial)$, so that $\ddc\log|z|=\delta_0$ in $\C$, and usually omit the sign $\wedge$. Distances on projective varieties are chordal distances in fixed embeddings. We denote by $B_X(x,\rho)$ the ball in $X$ and put $\dist(x,\varnothing)=1$. The positive constants $C$ and $c$ need not be the same at different occurrences.

\subsection{Green currents and normalized pullbacks}\label{greensub}
Recall that the mass of a positive $(a,a)$ current $R$ on $\PP^k$ is given by $\|R\|=\int R\omega^{k-a}$. If in addition $R$ is closed and $\|R\|=1$, then $R$ is cohomologous to $\omega^a$. We shall use the trace estimates in \cite[Ch.~III, Proposition~1.14 and Section~1.D]{Dem} and the $\ddc$-lemma \cite[Ch.~VI, Lemma~8.6]{Dem}. In applying the latter to smooth exact forms of pure bidegree we can choose the primitives in a bounded set in $C^\infty$ if the forms are in such a set. This follows at once from the continuity of the Green operator for the Fubini--Study metric.

Write $F_i=f^i$ and choose a homogeneous lifting $\widehat f$ of $f$. The function $g_1([z])=d^{-1}\log\|\widehat f(z)\|-\log\|z\|$ is well defined on $\PP^k$. By iteration we have
\begin{equation}\label{green}
 \Omega_i=d^{-i}F_i^*\omega=\omega+\ddc g_i,\qquad
 g_i=\sum_{a=0}^{i-1} d^{-a}g_1\circ F_a .
\end{equation}
We understand $g_0=0$. Denote by $g_\infty$ the sum of the corresponding infinite series. Clearly $\|g_i-g_\infty\|_\infty\le Cd^{-i}$. Choosing $0<\alpha_0\le1$ so that $\Lip(f)^{\alpha_0}<d$ and summing the H\"older seminorms term by term we get $\|g_i\|_{C^{\alpha_0}}\le C$. In particular $T=\omega+\ddc g_\infty$ has H\"older continuous local potentials. We shall frequently use the formula
\begin{equation}\label{tel}
 A^s-B^s=\ddc\left((a-b)\sum_{l=0}^{s-1}A^lB^{s-1-l}\right),
 \quad A=\omega+\ddc a,\quad B=\omega+\ddc b ,
\end{equation}
which is clear for smooth semipositive forms. It holds also for positive currents with continuous potentials by the continuity theorem of Bedford and Taylor \cite{BT}, in the form of \cite[Ch.~III, Corollary~3.6]{Dem}. Notice that each of the $s$ products in the sum has mass one.

Let us verify the assertion in the introduction concerning a smooth positive closed $(p,p)$ form $S$ of mass one. If $S=\omega^p$, use \eqref{tel} with $a=g_i$, $b=g_\infty$ and $s=p$. On transferring $\ddc$ to the test form we obtain a bound by $p\|g_i-g_\infty\|_\infty$ times a constant times its $C^2$ norm. In general write $S-\omega^p=\ddc U$ with $U$ smooth. Since $-C_S\omega^{p-1}\le U\le C_S\omega^{p-1}$, the form $d^{-pi}F_i^*U$ lies between $\pm C_Sd^{-i}\Omega_i^{p-1}$. Integrating by parts once again gives
\begin{equation}\label{greenrate}
           \dual{d^{-pi}F_i^*S-T^p}2\le C_Sd^{-i},
\end{equation}
with $C_S$ uniform for $S$ in a bounded family in $C^\infty$. We may confine ourselves to $C^2$ forms in proving our estimates. In fact for any two positive $(p,p)$ currents $S_1,S_2$ of mass one,
\begin{equation}\label{interp}
 \dual{S_1-S_2}\alpha
    \le C_\alpha\min\{1,\dual{S_1-S_2}2^{\alpha/2}\}.
\end{equation}
Indeed, regularizing a form of $C^\alpha$ norm one by a symmetric kernel of radius $t$ gives a form of $C^2$ norm at most $Ct^{\alpha-2}$ with an error at most $Ct^\alpha$ in the uniform norm. Thus it suffices to take $t^2=\dual{S_1-S_2}2$ if this quantity is in $(0,1)$. The other cases are clear.

\subsection{Finite morphisms and pullbacks of algebraic cycles}\label{finite}
Let $G:X\to Y$ be a finite morphism of degree $a$. In counting inverse images it is convenient to write $G^{-1}(y)$ as an unordered $a$-tuple, allowing repetitions. We explain first how to do this for every $y$ when $Y$ is normal. This will be useful, for instance, when the whole cycle to be pulled back is contained in the branch locus.

We recall the following form of the \L ojasiewicz inequality. If $a,b$ are continuous nonnegative semialgebraic functions on a compact semialgebraic set, then
\begin{equation}\label{loj}
 \{a=0\}\subseteq\{b=0\}\quad\Longrightarrow\quad b\le Ca^c
\end{equation}
for some $C,c>0$. For this inequality and the theorem on semialgebraic projections we refer to \cite[Theorems~2.3 and~2.12]{Coste}. In particular we can apply \eqref{loj} to distance functions in projective embeddings. We also use the fact that a positive nondecreasing semialgebraic function of $t\in(0,1]$ is bounded from below by $ct^M$.

For H\"older estimates of inverse images under ramified coverings of locally irreducible analytic spaces, see Taflin \cite[Propositions~3.2 and~3.4]{Taflin}. In our algebraic situation one can argue as follows.
\begin{lem}\label{inverselist}
Let $G:X\to Y$ be a finite surjective morphism of irreducible projective varieties, with $Y$ normal and $a=\topdeg G$. The map assigning to a general point of $Y$ its unordered fiber extends uniquely to a morphism
\[
 \Phi_G:Y\longrightarrow\operatorname{Sym}^a X,\qquad
         y\longmapsto\sum_{Gx=y}m_x(G)[x],
\]
where the $m_x(G)$ are positive integers. The fibers, counted with multiplicities, vary H\"older continuously with the base point. More precisely, for some $C>0$ and $0<\alpha\le1$, the fibers over any $y,z\in Y$ admit labelings $x_1,\ldots,x_a$ and $x'_1,\ldots,x'_a$ such that
\[
          \max_{1\le i\le a}\dist(x_i,x'_i)\le C\dist(y,z)^\alpha .
\]
\end{lem}
\begin{proof}
Let $Y^\circ$ be a dense Zariski open set over which $G$ is \'etale. On $Y^\circ$ the morphism in question is obtained by taking the $a$-fold fiber product over $Y^\circ$, deleting the pairwise diagonals and dividing by $\mathfrak S_a$. Indeed, before taking the quotient we have a finite \'etale covering parametrizing all orderings of a fiber, with its natural map to $X^a$.

To extend the morphism take the closure $\Gamma$ of its graph in $Y\times\operatorname{Sym}^a X$. For $(y,\xi)\in\Gamma$ we have $(\operatorname{Sym}^aG)(\xi)=a[y]$. Hence $\xi$ is supported on $G^{-1}(y)$ and there are only finitely many choices for $\xi$. Thus $\Gamma\to Y$ is proper with finite fibers, hence finite. It is birational and $Y$ is normal. This proves that it is an isomorphism and gives the unique extension $\Phi_G$.

For two unordered $a$-tuples consider the function
\[
              \min_{\sigma\in\mathfrak S_a}\max_{1\le i\le a}
                        \dist(x_i,x'_{\sigma(i)}).
\]
It is continuous and semialgebraic on $X^a\times X^a$ and invariant under $\mathfrak S_a\times\mathfrak S_a$. The induced function on the quotient is continuous and its graph is semialgebraic by projection. Evaluated at $(\Phi_G(y),\Phi_G(z))$ it vanishes on the diagonal of $Y\times Y$. The estimate now follows from \eqref{loj}.

Given $x$ over $y$, take $x_j\to x$ with $Gx_j\in Y^\circ$. By the estimate $x_j$ tends in distance to the support of $\Phi_G(y)$, so $x$ occurs in this list. Its multiplicity $m_x(G)$ is the number of points of a nearby general fiber in a ball about $x$ whose closure contains no other point over $y$, again by the estimate.
\end{proof}

We return to an endomorphism $G$ of $\PP^k$ of algebraic degree $D>0$. By ampleness $G$ is finite and $\topdeg G=D^k$. Moreover $G$ is flat, by miracle flatness (\href{https://stacks.math.columbia.edu/tag/00R4}{Stacks Project, Tag~00R4}), since both spaces are smooth of the same dimension and the fibers are zero-dimensional. Applying conservation of rank over a small neighborhood of $Gx$, we see from the last assertion in the proof that $m_x(G)$ is just the length of the fiber at $x$.

For flat pullbacks and proper intersections of cycles we use the conventions of \cite[Chs.~1, 2 and~7--8]{Ful}. In particular, $\deg(f^i)^*W=d^{pi}\deg W$ for a $q$-cycle $W$. We record the following change of variables formula for use in Section~\ref{terminal}.

\begin{lem}\label{trace}
Let $G:\PP^k\to\PP^k$ be a finite surjection, let $Y\subset\PP^k$ be irreducible of dimension $s$ and write $G^*Y=\sum_X e_X X$. For each irreducible component $X$ of $G^{-1}(Y)$ we have $e_X=m_x(G)$ at a general point $x$ of $X$. For any smooth $(s,s)$ form $U$ on $\PP^k$ and bounded Borel function $\phi$ on $\PP^k$,
\begin{equation}\label{traceeq}
 \sum_X e_X\int_{X_{\reg}}\phi\,G^*U
       =\int_{Y_{\reg}}(\operatorname{Tr}_G\phi)\,U,\qquad
 \operatorname{Tr}_G\phi(y)=\sum_{Gx=y}m_x(G)\phi(x).
\end{equation}
The pullback of the integration current satisfies $G^*[Y]=[G^*Y]$.
\end{lem}
\begin{proof}
Take a small ball $B$ in $Y_{\reg}$ about a general point $y$. Over $B$ the maps $G|_X$ split into sheets and distinct components do not meet. On a sheet through $x$ over $y$ the corresponding summand of the finite flat algebra over $B$ is locally free of rank $e_X$, the length at the generic point of $X$. On the other hand its fiber at $y$ is $\mathcal O_{\PP^k,x}/(G^*\mathfrak m_{\PP^k,y})\mathcal O_{\PP^k,x}$, of dimension $m_x(G)$. Thus $e_X=m_x(G)$ even when $Y$ lies in the branch locus. Changing variables on the sheets gives \eqref{traceeq}, the exceptional analytic subsets having measure zero.

To identify the pullback current, average $[Y]$ over projective automorphisms tending to the identity. By \cite[Theorem~1.1]{DSpull} the pullbacks of the smooth averages tend to $G^*[Y]$. The latter is supported on $G^{-1}(Y)$, hence is a linear combination of the $[X]$ by \cite[Ch.~III, Corollary~2.14]{Dem}. For smooth $\phi$ the function $\operatorname{Tr}_G\phi$ is continuous by Lemma~\ref{inverselist}, so passage to the limit in the change of variables formula gives
\[
 \p{G^*[Y]}{\phi\,G^*\omega^s}
      =\p{[Y]}{(\operatorname{Tr}_G\phi)\,\omega^s}.
\]
Take $\phi$ supported near a general point of $X$, where $G^*\omega^s$ restricts to a volume form. Comparison with \eqref{traceeq} gives $e_X$ as coefficient of $[X]$.
\end{proof}

The same proof applies to $\id\times G$ on $\PP^1\times\PP^k$. The inverse list at $(\zeta,y)$ consists of the pairs $(\zeta,x)$ with $x$ in the inverse list at $y$. One uses a product K\"ahler form and regularizes by automorphisms of the two factors.

\subsection{Structural disks}\label{disk}
We use the structural disks of Dinh and Sibony \cite[Sections~2.1 and~2.5, in particular Lemma~2.5.3]{DSsuper}. Given an effective $q$-cycle $W$ of degree $e_W>0$, we first move $W$ and then take inverse images. Jensen's formula will be applied in the variable of this deformation.

Let $B$ run over a ball about $0$ in the space of complex $(k+1)\times(k+1)$ matrices, small enough that $a_{\zeta,B}=[I+\zeta B]$ is an automorphism for $|\zeta|\le1$. We write $\av_B$ for integration against a fixed smooth probability density compactly supported in the ball.

For each $B$ the cycle over $\zeta=0$ is $W$. To compare it with the cycles over $1/2<|\zeta|<1$, fix a smooth radial probability measure $\tau$ supported in this annulus and put
\[
  \mathcal G(\zeta)=\int\log^+\frac{|\xi|}{|\zeta|}\,\dd\tau(\xi),
      \qquad \ddc\mathcal G=\tau-\delta_0 .
\]
The kernel $\mathcal G$ is nonnegative, vanishes outside the unit disk and satisfies
$\{\mathcal G>t\}\subset\{|\zeta|<e^{-t}\}$ for $t>0$.

We shall need the degree of the cycle swept out by the family. For this calculation in Section~\ref{massloc} it is convenient to complete the parameter disk to $\PP^1$. Consider
\[
 \Psi_B([s:t],[z])=\bigl([s:t],[(sI+tB)z]\bigr).
\]
An indeterminacy on $\PP^1\times|W|$ requires $Bz\in\C z$ for some $[z]\in|W|$. For a given $[z]$ these are $k$ independent linear conditions on $B$. Since $q<k$, the exceptional matrices form a set of measure zero. For all other $B$ put, with $\pi$ denoting projection onto $\PP^k$,
\[
   \mathcal W_{i,B}=(\id\times F_i)^*(\Psi_B)_*(\PP^1\times W).
\]
Over $|\zeta|<1$, $\zeta=t/s$, the fiber is $F_i^*(a_{\zeta,B}W)$. In particular $\mathcal W_{i,B}$ has pure dimension $r=q+1$ and no component over the disk is contained in $\{\zeta=0\}$. It follows from \cite[Ch.~III, Corollary~4.10]{Dem} that $\log|\zeta|$ is locally integrable on this cycle. So is $\mathcal G$, since $\mathcal G+\log|\zeta|$ is bounded near $0$. Define
\begin{align}
 K_i(W)&=\frac{1}{e_Wd^{pi}}\av_B\pi_*
                   \bigl(\mathcal G[\mathcal W_{i,B}]\bigr),\label{Kdef}\\
 S(W)&=\frac1{e_W}\av_B\int [a_{\zeta,B}W]\,\dd\tau(\zeta).\nonumber
\end{align}
Notice that $e_WK_i(W)$ is additive in $W$. We justify the integration with respect to $B$ in the proof of the following proposition.

\begin{prop}\label{diskprop}
The form $S(W)$ is smooth, strongly positive, closed and of mass one, with uniform bounds in every $C^l$ norm. The strongly positive $(p-1,p-1)$ current $K_i(W)$ satisfies
\begin{equation}\label{diskdd}
   \ddc K_i(W)=P_i^+(W)-Q_i(W),\qquad
                 P_i^+(W)=d^{-pi}F_i^*S(W).
\end{equation}
For $0\le m\le i$,
\begin{equation}\label{diskmass}
    \|K_i(W)\|\le C,\qquad
    \int K_i(W)\Omega_m^r=d^{-m}\|K_{i-m}(W)\|.
\end{equation}
For every smooth real $\varphi$ with $\Theta=\omega+\ddc\varphi\ge0$ we have
\begin{equation}\label{potentialcomparison}
 \left|\int K_i(W)\Theta^r-d^{-m}\|K_{i-m}(W)\|\right|
     \le r\,\operatorname{osc}(\varphi-g_m).
\end{equation}
\end{prop}
\begin{proof}
Fix $x$. The map $B\mapsto a_{\zeta,B}x$ is submersive for $\zeta\ne0$, with uniform estimates for $x\in\PP^k$, $1/2\le|\zeta|\le1$. The average over $B$ therefore has a smooth kernel, uniformly on the annulus. Applying it to $[W]/e_W$, a positive closed current of mass one, proves the assertions about $S(W)$.

We omit the average over $B$ in \eqref{Kdef} and write $K_i^B,S^B$ for the corresponding currents. For almost all $B$ the divisor formula on $\mathcal W_{i,B}$ gives
\[
 \ddc K_i^{B}=\frac1{e_Wd^{pi}}\left(
   \int [F_i^*(a_{\zeta,B}W)]\,\dd\tau(\zeta)-[F_i^*W]\right).
\]
In this formula the fiber at the origin has to be taken with its multiplicities. Indeed, before pullback the Cartier divisor $\zeta=0$ cuts out $W$. Its intersection commutes with flat pullback by $\id\times F_i$ as an equality of cycles by \cite[Proposition~2.3(d) and its proof]{Ful}. This gives $F_i^*W$ at the origin and, on replacing $\zeta$ by $\zeta-\xi$, $F_i^*(a_{\xi,B}W)$ at $\xi$. Each term after normalization has mass one.

To calculate $\int K_i^B\Omega_m^r$, observe that $\mathcal W_{i,B}$ is the flat pullback of $\mathcal W_{i-m,B}$ under $\id\times F_m$. Hence by the projection formula
\[
 (\id\times F_m)_*\mathcal W_{i,B}=d^{km}\mathcal W_{i-m,B}.
\]
Testing against $\min(\mathcal G,t)\,\pi^*\omega^r$ and letting $t\to\infty$ gives
\[
 \int K_i^B\Omega_m^r
   =d^{(k-p-r)m}\|K_{i-m}^B\|=d^{-m}\|K_{i-m}^B\|.
\]
At time zero the moving map has bounded differential on the disk. Hence
$\|K_0^{B}\|\le C\int_{|\zeta|<1}\mathcal G\,\dd{\rm area}$.

We can now prove \eqref{potentialcomparison}. Applying \eqref{tel} and integrating by parts, we get
\[
 \int K_i^{B}(\Theta^r-\Omega_m^r)=
   \sum_{j=0}^{r-1}\int(\varphi-g_m)\,\ddc K_i^{B}\,
                            \Theta^j\Omega_m^{r-1-j}.
\]
As $\ddc K_i^B$ is the difference of two positive closed currents of mass one, each integral on the right is bounded in absolute value by $\operatorname{osc}(\varphi-g_m)$. In particular, taking $\Theta=\omega$ and $m=i$ gives
$\|K_i^{B}\|\le d^{-i}\|K_0^{B}\|+r\operatorname{osc}g_i\le C$.

It follows that we may take the average in $B$ in all these formulas. Indeed, replacing $\mathcal G$ in \eqref{Kdef} by $\min(\mathcal G,t)$ gives measurable pairings, by continuity of the family over the disk and of finite pullback \cite[Theorem~1.1]{DSpull}. We then let $t$ increase to infinity and use monotone convergence. By Lemma~\ref{trace} and the same continuity the normalized integral over the annulus is $d^{-pi}F_i^*S^B$. Its average gives $P_i^+(W)$ in \eqref{diskdd}.
\end{proof}

\subsection{A mass estimate near algebraic sets}\label{massloc}
For $V\subset\PP^k$ let $V_\rho=\{x:\dist(x,V)\le\rho\}$. Suppose that, when $F_ix$ is near $|W|$, we know that $x$ is near an algebraic set $V$ of dimension $q$. How small is the mass of $K_i(W)$ there? We allow an exceptional set $E$ in the following proposition. We shall have $E=\varnothing$ in \ta, whereas in \tb\ most of the work will be to estimate the integral over $E$.

\begin{prop}\label{tube}
There are constants $C_0,C>0$ with the following property. Let $V$ be a pure $q$-dimensional algebraic set of degree $a$ and $E$ a Borel set. Suppose that for some $t>0$ and $0<\rho<1/10$,
\begin{equation}\label{tubecondition}
 \{x:\dist(F_i x,|W|)\le C_0e^{-t}\}\subseteq V_\rho\cup E .
\end{equation}
If $R$ is a smooth strongly positive closed $(r,r)$ form of mass one with $R\le M_R\omega^r$, then
\begin{equation}\label{localbound}
 \int K_i(W)R\le rt d^{-i}
      +CM_R a\rho^2(1+|\log\rho|)
      +\int_E K_i(W)R .
\end{equation}
\end{prop}
\begin{proof}
With $B$ fixed as above, the integral in \eqref{Kdef} with weight $\mathcal G\le t$ is bounded by the corresponding integral over the whole cycle with constant weight $t$. The latter is computed in cohomology. Let $h_1,h_2$ be the hyperplane classes on the two factors. Then $[\pi^*R]=h_2^r$ and $(\id\times F_i)_*h_2^r=d^{(k-r)i}h_2^r$. Since the spatial coordinate of $\Psi_B$ has bidegree $(1,1)$ and no base point on $\PP^1\times|W|$ for general $B$,
\[
 \int_{\mathcal W_{i,B}}\pi^*R
   =d^{(k-r)i}\int_{\PP^1\times W}(h_1+h_2)^r
   =r e_W d^{(p-1)i}.
\]
Here we have used $h_1^2=0$ and $q=r-1$. Multiplying by $t/(e_Wd^{pi})$ gives $rt d^{-i}$.

For $\mathcal G(\zeta)>t$ we have $|\zeta|<e^{-t}$. On the moving cycle $F_ix\in a_{\zeta,B}|W|$ and $\dist(a_{\zeta,B}y,y)\le C_0|\zeta|$ for all $y$. Thus we have in fact proved
\begin{equation}\label{shallow}
 \int_{\{\dist(F_ix,|W|)>C_0 e^{-t}\}}K_i(W)R\le rt d^{-i}.
\end{equation}

In view of \eqref{tubecondition}, it remains to estimate the integral on $V_\rho$ if we leave the last term of \eqref{localbound} as it stands. Let us estimate first the integral on $B(x,\rho)$. We may take $x=[1:0:\cdots:0]$ by a unitary change of coordinates. Denote by $\omega_\rho$ the pullback of $\omega$ by $[z_0:z']\mapsto[\rho z_0:z']$. In the affine coordinates $z'/z_0$ this is a dilation of ratio $1/\rho$. Thus $\omega_\rho\ge c\rho^{-2}\omega$ on $B(x,\rho)$ for $\rho<1/2$, while a potential of $\omega_\rho$ with respect to $\omega$ is
\[
        \log\frac{\|(\rho z_0,z')\|}{\|(z_0,z')\|}\in[\log\rho,0].
\]
Consequently \eqref{potentialcomparison} with $m=0$ gives
\begin{equation}\label{ball}
 \int_{B(x,\rho)}K_i(W)\omega^r
      \le C\rho^{2r}\int K_i(W)\omega_\rho^r
      \le C\rho^{2r}(1+|\log\rho|).
\end{equation}

Choose a maximal $\rho$-separated subset of $V$. The balls of radius $\rho/3$ with these centers are disjoint and each cuts out on $V$ a volume at least $c\rho^{2q}$ by \cite[Ch.~III, (5.8) and Theorem~7.7]{Dem}. Since the total volume is at most $Ca$, the number of centers is at most $Ca\rho^{-2q}$. On the other hand the balls with the same centers and radius $3\rho$ cover $V_\rho$. Summing \eqref{ball} over these balls and observing that $2r-2q=2$, we get
\begin{equation}\label{tubeineq}
                 \int_{V_\rho}K_i(W)\omega^r
                      \le Ca\rho^2(1+|\log\rho|).
\end{equation}
Using $R\le M_R\omega^r$ in \eqref{tubeineq} and adding \eqref{shallow} proves \eqref{localbound}.
\end{proof}

\subsection{A mass criterion for equidistribution}\label{decaysub}
It follows immediately from \eqref{diskdd}, by transferring $\ddc$ to the test form and using \eqref{greenrate} for $S(W)$, that
\begin{equation}\label{error}
          \dual{Q_i(W)-T^p}2\le C\bigl(d^{-i}+\|K_i(W)\|\bigr).
\end{equation}
Conversely, suppose $Q_j(W)\to T^p$. Then $\ddc K_j(W)\to0$ by \eqref{diskdd}. In order to prove $\|K_j(W)\|\to0$ we use the identity
\[
 \|K_j(W)\|-d^{-1}\|K_{j-1}(W)\|
       =\int K_j(W)(\omega^r-\Omega_1^r)
\]
from \eqref{diskmass}. The form in parentheses is fixed and $\ddc$-exact. We give the argument also for upper limits of masses, which we shall encounter on restriction to a totally invariant subspace.

\begin{lem}\label{decay}
Let $G:\PP^m\to\PP^m$ have algebraic degree $D>1$, put $\Omega=D^{-1}G^*\omega$ and fix $1\le s\le m$. Choose a smooth form $U$ with $\ddc U=\omega^s-\Omega^s$. Suppose $L_j$ are positive currents of bidimension $(s,s)$ with $\int L_j\Omega^s=D^{-1}\|L_{j-1}\|$ for $j\ge1$. Then
\begin{equation}\label{massrec}
       \|L_j\|=D^{-1}\|L_{j-1}\|+\p{\ddc L_j}U .
\end{equation}
If $\|L_0\|\le C$ and $|\p{\ddc L_j}U|\le e_j$ for $j\ge1$, then
\[
                 \|L_j\|\le CD^{-j}+\sum_{h=1}^j D^{h-j}e_h .
\]
In particular, $\|L_j\|\to0$ if $e_j\to0$, and $\|L_j\|=O(\lambda^{-j})$ if $e_j=O(\lambda^{-j})$ for some $1<\lambda<D$.

For a family $L_{j,\epsilon}$ satisfying the same identity, the same bounds hold for $a_j=\limsup_{\epsilon\to0}\|L_{j,\epsilon}\|$ provided $a_0\le C$ and
\[
           \limsup_{\epsilon\to0}|\p{\ddc L_{j,\epsilon}}U|
                    \le e_j\qquad(j\ge1).
\]
\end{lem}
\begin{proof}
Pairing $\omega^s=\Omega^s+\ddc U$ with $L_j$ gives \eqref{massrec}. Put $a_j=\|L_j\|$ in the first case and take upper limits for fixed $j$ in the second. In either case $a_j\le D^{-1}a_{j-1}+e_j$, which gives the bound by iteration. If $e_j\to0$ the bound gives $A:=\limsup a_j<\infty$ and the recurrence gives $A\le D^{-1}A$. Hence $A=0$. For $e_j=O(\lambda^{-j})$ sum the geometric series with ratio $\lambda/D$.
\end{proof}

\begin{cor}\label{masscriterion}
Fix the averaging data in \eqref{Kdef} and let $\mathscr F$ be a nonempty family of nonzero effective $q$-cycles. No degree bound is required.
\begin{enumerate}
\item $Q_j(W)\to T^p$ weakly, uniformly for $W\in\mathscr F$, if and only if $\sup_{W\in\mathscr F}\|K_j(W)\|\to0$. Here uniformity is understood for each fixed smooth test form.
\item For $1<\lambda<d$,
\begin{equation}\label{equiv}
 \sup_{W\in\mathscr F}\dual{Q_j(W)-T^p}2=O(\lambda^{-j})
 \quad\text{if and only if}\quad
 \sup_{W\in\mathscr F}\|K_j(W)\|=O(\lambda^{-j}).
\end{equation}
\end{enumerate}
\end{cor}
\begin{proof}
By \eqref{error} we need only prove the necessity of the mass estimates. Apply Lemma~\ref{decay} with $G=f$, $s=r$ and $L_j=K_j(W)$. The identity and the uniform bound at $j=0$ follow from \eqref{diskmass}. For the single smooth form $U$ occurring in the lemma, we have by \eqref{diskdd}, \eqref{greenrate} and the uniform bounds on $S(W)$,
\[
  |\p{\ddc K_j(W)}U|
       \le C_Ud^{-j}+|\p{Q_j(W)-T^p}U|.
\]
Taking for $e_j$ the supremum of the right hand side over $W\in\mathscr F$, we have $e_j\to0$ in \textup{(i)} and $e_j=O(\lambda^{-j})$ in \textup{(ii)}. This proves both assertions.
\end{proof}

We end this section by comparing two ways of forming a structural disk. In the applications to \tb\ and \tc\ we keep $\tau$ fixed but may use two different matrix densities in \eqref{Kdef}. The tilde refers to the second density. Both are fixed and they may be equal.

\begin{lem}\label{compare}
Let $W$ be a nonzero effective $q$-cycle, $W_m=F_m^*W$ and $n=i+m$, where $i,m\ge0$. For every smooth strongly positive closed $(r,r)$ form $R$ of mass one,
\begin{equation}\label{compareeq}
             |\p{K_i(W_m)-\widetilde K_n(W)}R|\le C d^{-i}.
\end{equation}
The constant is independent of $i,m,W$ and $R$.
\end{lem}
\begin{proof}
Write $L=K_i(W_m)-\widetilde K_n(W)$. The test form $\Omega_i^r$ is particularly convenient, for by \eqref{diskmass}
\[
 \p L{\Omega_i^r}=d^{-i}\bigl(\|K_0(W_m)\|-\|\widetilde K_m(W)\|\bigr).
\]
This is $O(d^{-i})$. To change the test form, note that both families have the same normalized central fiber $Q_i(W_m)=Q_n(W)$. On subtracting in \eqref{diskdd} we are left with smooth forms,
\begin{equation}\label{shortdisk}
 \ddc L=d^{-pi}F_i^*S(W_m)-d^{-pn}F_n^*\widetilde S(W).
\end{equation}
By Proposition~\ref{diskprop} and the $\ddc$-lemma we can choose smooth real forms $U_1,U_2$ with uniformly bounded coefficients such that
\[
 \ddc U_1=S(W_m)-\omega^p,\qquad
 \ddc U_2=\widetilde S(W)-\omega^p.
\]
In view of \eqref{shortdisk} and \eqref{tel} a smooth solution of $\ddc V=\ddc L$ is
\[
 V=d^{-pi}F_i^*U_1-d^{-pn}F_n^*U_2
       +(g_i-g_n)\sum_{a=0}^{p-1}\Omega_i^a\Omega_n^{p-1-a}.
\]
Arguing as for \eqref{greenrate} we have $\pm d^{-pi}F_i^*U_1\le Cd^{-i}\Omega_i^{p-1}$ and $\pm d^{-pn}F_n^*U_2\le Cd^{-n}\Omega_n^{p-1}$. Also $\|g_i-g_n\|_\infty\le Cd^{-i}$ by \eqref{green}. Integration of each mixed product of $p-1$ factors against either $R$ or $\Omega_i^r$ gives one. The form $R-\Omega_i^r$ being $\ddc$-exact, we conclude that
\[
 |\p L{R-\Omega_i^r}|=|\p V{R-\Omega_i^r}|\le Cd^{-i}.\qedhere
\]
\end{proof}

\section{Quantitative analytic coverings}\label{covers}
Suppose that $g_1,\ldots,g_p$ are holomorphic and that all the $g_j(x)$ are small. We want to find a common zero near $x$. If $g=(g_1,\ldots,g_p)$ is biholomorphic near $x$, it suffices to estimate the oscillation of $g^{-1}$ on a ball containing $0$ and $g(x)$. We shall use the same argument when, after a suitable restriction, $g$ gives a finite covering of a ball about $0$. In this case we keep the component over a smaller ball which contains $x$. This component must also contain a point over $0$.

In the application to \ta\ we have to compose our functions with $f^n$. It is therefore important to know how the degree $M$ of the covering and the radius $e^{-\mathfrak r}$ of the ball change in the course of the construction. We deal in this section with one step of the construction.

\subsection{Matching inverse images and separating local sheets}\label{matching}
We give first two consequences of the description of the fibers in Lemma~\ref{inverselist}. For \tb\ we shall need an explicit exponent in the H\"older estimate. For \ta\ it will be more convenient to have a bound on the number of sheets over a ball of a given radius.

Let $G$ be an endomorphism of $\PP^k$. It follows from \cite[Proposition~4.1]{DSspeed}, applied to the graph of $G$ in local coordinates, that the points $x$ over $y$ and $x'$ over $z$ can be numbered, with repetitions, in such a way that for corresponding points
\begin{equation}\label{globalmatch}
    \dist(x,x')\le C\dist(y,z)^{1/a},\qquad a=\topdeg G .
\end{equation}
One can improve the exponent $1/a$ as follows. Assume that $m_x(G)\le\delta$ if $Gx\notin A$, where $A\subsetneq\PP^k$ is algebraic and $\delta\ge1$. Then for $\dist(y,z)<\dist(y,A)/2$ one can arrange that
\begin{equation}\label{match}
 \dist(x,x')\le C\dist(y,A)^{-M}\dist(y,z)^{1/\delta}.
\end{equation}
In fact the distance of both points to $A$ is at least $\dist(y,A)/2$. We may thus take $m=\lf\delta$ in \cite[Proposition~4.2]{DSspeed}.

For clarity, fix $y_0$ and take mutually disjoint relatively compact coordinate balls about the points of $G^{-1}(y_0)$. By properness their union contains the inverse image of a ball about $y_0$. The part of the graph in each of these coordinate neighborhoods is proper over the latter ball, being open and closed in the graph over it. Hence the two local results just cited apply separately to these parts, each of degree at most $a$. A finite covering by smaller balls gives the estimates for all sufficiently close $y,z$. For the remaining pairs it suffices to enlarge $C$.

We now consider the second question. How large a ball about $Gx$ can we take if we want to keep at most $m$ sheets near $x$?
\begin{prop}\label{clusters}
Let $G:X\to Y$ be as in Lemma~\ref{inverselist}. Suppose that $A\subsetneq Y$ is algebraic and that $m_x(G)\le m$ whenever $Gx\notin A$, where $m\ge1$ is an integer. Given $\epsilon>0$, there exists $C>0$ such that if $Gx=y$ and $\dist(y,A)\ge e^{-\mathfrak{h}}$ for some $\mathfrak{h}\ge0$, there is an open neighborhood $U$ of $x$ of diameter $<\epsilon$ for which
\[
              G:U\longrightarrow B_Y(y,e^{-C(1+\mathfrak{h})})
\]
is finite, proper, open and onto, with at most $m$ points in each fiber counted with multiplicity. For $m=\topdeg G$ the radius can be taken independent of $y$ on all of $Y$.
\end{prop}
\begin{proof}
Let $a=\topdeg G$ and write $\Phi_G(y)=\sum_{i=1}^a[x_i]$. Following Dinh and Sibony \cite[Proposition~4.2]{DSspeed} and Taflin \cite[Proposition~3.4]{Taflin}, we consider, for $m<a$, the function
\[
     s_m(y)=\min_{\substack{I\subseteq\{1,\ldots,a\}\\ |I|=m+1}}
                      \max_{i,j\in I}\dist(x_i,x_j).
\]
It is continuous and semialgebraic as is the matching distance in Lemma~\ref{inverselist}. Since $s_m(y)=0$ means that one of the $x_i$ occurs more than $m$ times, we get from \eqref{loj}
\[
        s_m(y)\ge c\dist(y,A)^M\ge c e^{-M\mathfrak{h}}=:s
\]
with $M>0$ and $0<c\le\epsilon$. For $m\ge a$ put $s=\epsilon$. In either case a ball of diameter less than $s$ contains at most $m$ entries.

There is a $\varrho\in[s/8,s/4]$ such that $|\varrho-\dist(x,x_i)|\ge s/(20a)$ for all $i$. In fact the excluded intervals have total length at most $s/10$. By Lemma~\ref{inverselist}, on moving $y$ in $B=B_Y(y,e^{-C(1+\mathfrak h)})$ we can move the $x_i$ by less than $s/(40a)$, provided $C$ is sufficiently large. Such a $C$ can be chosen independently of $\mathfrak h$, since $C_0e^{-\alpha C(1+\mathfrak h)}<s/(40a)$ for all $\mathfrak h\ge0$ if $C$ is large.

Thus no point of $G^{-1}(B)$ is on the sphere of radius $\varrho$ about $x$. In particular
\[
                       U=B_X(x,\varrho)\cap G^{-1}(B)
\]
is open and closed in $G^{-1}(B)$, and every fiber over $B$ has as many entries in $U$ as the fiber over $y$. This proves the assertion, since $G$ is proper and finite, and is open by Lemma~\ref{inverselist}.

For $m=a$ the choice of $C$ uses only $\epsilon$ and the constants in that lemma.
\end{proof}

\subsection{Oscillation estimates on finite coverings}
A \emph{marked cover} is a finite proper holomorphic surjection
\[
 h:(W,w_*)\longrightarrow\B^p(0,e^{-\mathfrak{r}}),\qquad \deg h=M,\quad \mathfrak{r}\ge0,
\]
from a reduced space $W$ of pure dimension $p$ with a distinguished point $w_*$. Here $M$ is the cardinality of a general fiber. We use the logarithmic radius $\mathfrak r$ to record successive restrictions.

The marked value $h(w_*)$ may differ from the center $0$. Whenever a smaller concentric ball contains this value, any reduced irreducible component over the ball through $w_*$ still maps onto it by the proper mapping theorem \cite[Ch.~II]{Dem}. Its degree is at most $M$.

\begin{lem}\label{osc}
If $g:W\to\C^a$ is holomorphic and $\|g\|_\infty\le K$, the image under $g$ of each connected component of $h^{-1}\B^p(0,e^{-\mathfrak{r}-Mu})$ has diameter at most $C_aKM e^{-u}$ for $u\ge1$.
\end{lem}
\begin{proof}
It suffices to prove the lemma for a function $g$ of modulus at most one. For a regular value $t$ of $h$ outside the discriminant put
\[
          P(t,\xi)=\prod_{h(w)=t}\big(\xi-g(w)\big).
\]
The coefficients being bounded and holomorphic off the discriminant, $P$ extends holomorphically in $t$ and $P(h(w),g(w))=0$ for all $w$. Now fix $|\xi|\le1$. By Schwarz's lemma, since $|P(t,\xi)|\le 2^M$,
\[
 |P(t,\xi)-P(0,\xi)|\le 2^{M+1}e^{\mathfrak{r}}|t|.
\]
For $|h(w)|<e^{-\mathfrak r-Mu}$ this gives $|P(0,g(w))|\le 2^{M+1}e^{-Mu}$. Hence $g(w)$ belongs to one of the $M$ disks of radius $4e^{-u}$ about the zeros of $P(0,\cdot)$. Each connected component of their union has diameter at most $8Me^{-u}$, as desired.
\end{proof}

Suppose, for example, that $a:W\to X$ is holomorphic with image in a bounded projective chart and that we want $a(W)$ to be in the ball about $a(w_*)$ of radius $e^{-\mathfrak h}$, $\mathfrak h\ge0$. Taking $u=\mathfrak h+\log M+C$ in the lemma, we see that it suffices to increase $\mathfrak r$ by at most
\begin{equation}\label{shrink}
                           CM(1+\mathfrak{h}+\log M),
\end{equation}
and keep a component through $w_*$. Of course the smaller ball must still contain $h(w_*)$. The constants can be chosen uniformly for charts with fixed margins.

\Needspace{9\baselineskip}
In the proof of Theorem~\ref{slow} we shall also have to change the functions defining $h$ when we move the marked point. We need the following elementary observation.

\begin{lem}\label{pert}
Put $\rho=e^{-\mathfrak r}$ and $W_0=h^{-1}\B^p(0,3\rho/4)$. Suppose $h':W_0\to\C^p$ is holomorphic with $\|h'-h\|_\infty<\rho/8$, $w_*\in W_0$ and $|h'(w_*)|<\rho/4$. Then there is an irreducible component $W'$ of $(h')^{-1}\B^p(0,\rho/4)$ through $w_*$ such that, with $W'$ given its reduced structure, the restriction
\[
                 h'|_{W'}:W'\longrightarrow\B^p(0,\rho/4)
\]
is a finite proper surjection of degree at most $M$.
\end{lem}
\begin{proof}
It is enough to check that, before taking a component, the degree is still $M$. Let $h_s=(1-s)h+sh'$, $\Delta_2=\{|s|<2\}$, and consider
\[
 \mathscr W=\{(s,w)\in\Delta_2\times W_0:
                  |h_s(w)|<\rho/4\}
 \ \longrightarrow\ \Delta_2\times\B^p(0,\rho/4),
 \quad (s,w)\longmapsto(s,h_s(w)).
\]
Throughout $\mathscr W$ we have $|h(w)|<\rho/2$, so properness follows from that of $h$. A fiber is compact analytic and has finite image under $h$, hence is finite. The open subset $\mathscr W$ of $\Delta_2\times W$ is reduced and pure of dimension $p+1$. Its pushforward cycle is consequently a multiple of the base.

To identify the coefficient, intersect with $s=s_0$. By the product structure the pulled-back divisor has multiplicity one on each component. The projection formula identifies the coefficient with the degree on this slice. At $s_0=0$ it is $M$, hence the same holds at $s_0=1$. We finish by taking a reduced component through $w_*$.
\end{proof}

\subsection{Construction and pullback of marked coverings}
We next construct a marked cover for the values of a system of homogeneous polynomials. Let $X$ be an irreducible projective variety of dimension $m$, and fix a morphism $\psi:X\to\PP^k$. By extending locally in affine charts we see that $\psi$ is Lipschitz. For $P=(P_1,\ldots,P_p)$ homogeneous of degree $e\ge1$ with joint coefficient norm one write
\[
 |P|([z])=\|P(z)\|/\|z\|^e,\quad
 \ell_i([z])=|z_i|/\|z\|,\quad P^{(i)}([z])=P(z)/z_i^e .
\]
Denote the common zero set by $V(P)$. We want to restrict $P^{(i)}\circ\psi$ to a slice of dimension $p$ through $x$. If $\psi x\in V(P)$, this amounts locally to making $x$ an isolated zero on the slice. For a quantitative version put
\[
 \Sigma(\psi,X)=\{P:\dim\psi^{-1}V(P)>m-p\},\qquad
 L(P,\Sigma)=1+\log^+\frac1{\dist(P,\Sigma)}.
\]
Here the distance is in the coefficient space. By upper semicontinuity of the fiber dimension for projective morphisms, $\Sigma(\psi,X)$ is closed semialgebraic. If $m<p$, the condition $P\notin\Sigma(\psi,X)$ just means that $V(P)\cap\psi(X)=\varnothing$.

\begin{lem}\label{startcover}
Fix $\tau>0$ and sufficiently small $\eps>0$. There is a constant $C$ such that if
\[
 L\ge L(P,\Sigma(\psi,X)),\quad \ell_i(\psi x)\ge\tau,\quad
                       |P|(\psi x)<e^{-2CL},
\]
then there are a marked cover $h$ and a holomorphic $a:W\to X$ with
\begin{gather*}
 a(w_*)=x,\qquad a(W)\subset B_X(x,\eps),\quad
          \psi a(W)\subset B(\psi x,\eps),\\
               h=P^{(i)}\psi a,\qquad \mathfrak{r}\le CL,\quad M\le C .
\end{gather*}
For $m<p$ the hypotheses are incompatible.
\end{lem}
\begin{proof}
For $0<t\le1$ set
\[
 \mathcal P_t=\{(P,x):\|P\|=1,\ x\in X,\
        \dist(P,\Sigma(\psi,X))\ge t,\ \ell_i(\psi x)\ge\tau\}.
\]
By compactness of $\{x\in X:\ell_i(\psi x)\ge\tau\}$ choose $0<s_0<\eps$ so that each $\overline B_X(x,s_0)$ lies in a bounded part of one of finitely many affine charts and maps into $B(\psi x,\eps)\cap\{\ell_i\ge\tau/2\}$. The minimum over $i$ works independently of $P$ and $t$.

We claim that there is an $\eta=\eta(t)>0$ with the following property. Whenever $(P,x)\in\mathcal P_t$ and $|P|(\psi x)<\eta$, we can pass $m-p$ hyperplanes $H_1,\ldots,H_{m-p}$ through $x$ and choose $0<s<s_0$ so that
\[
 |P|(\psi y)>2\eta\quad\text{for }y\in X\cap H_1\cap\cdots\cap H_{m-p},
 \quad \dist(x,y)=s .
\]
For $m<p$ this means simply that $|P|(\psi x)\ge\eta$ throughout $\mathcal P_t$. This case, and more generally the case in which there are no zeros on $\mathcal P_t$, follows by compactness.

At a zero $(P,x)$ in $\mathcal P_t$ we have $\dim_x\psi^{-1}V(P)=m-p$, by the choice of $P$ in one direction and the principal ideal theorem in the other.
Intersecting with $m-p$ general hyperplanes through $x$ isolates this zero on the slice. Fix $s<s_0$ so small that the sliced sphere of radius $s$ contains no zero. For $(P',x')$ close to $(P,x)$ move the hyperplanes by a unitary transformation close to the identity carrying $x$ to $x'$. On the new sliced sphere $|P'|\circ\psi$ is bounded away from zero uniformly. Otherwise a sequence of points on these spheres would have a limit point on the original sphere at which $|P|\circ\psi$ vanished.

Cover the compact set of zero pairs by finitely many such neighborhoods. Taking account also of the minimum on their complement, if nonempty, gives the required $\eta$.

Let $I_t$ be the interval of admissible $\eta\in(0,1]$. It has left endpoint zero and $I_t\subset I_{t'}$ for $t<t'$. As the incidence conditions are semialgebraic, quantifier elimination makes $\{(t,\eta):\eta\in I_t\}$ semialgebraic. Thus $\eta(t)=\frac12\sup I_t$ is admissible and bounded below by $ct^A$.

Put $t=e^{1-L}$ and take $C$ large enough that $\tau^{-e}e^{-2CL}<e^{-CL}<\eta(t)$ for $L\ge1$. On the slice inside $B_X(x,s)$ the map $P^{(i)}\circ\psi$ takes $x$ into $\B^p(0,e^{-CL})$. It is proper over this ball by the boundary estimate and $|P^{(i)}|\ge|P|$. Its fibers are finite, being compact analytic sets in an affine chart. Each component through $x$ has dimension at least $p$ by the number of cuts, and at most $p$ by finiteness. Take one such component with the reduced structure. Its image fills the ball.

A general fiber consists of isolated solutions on the graph of $\psi$ of the $m-p$ hyperplane equations and $P_j(z)=\xi_jz_i^e$, $1\le j\le p$. Multiply each equation by the requisite power of a linear form on the opposite factor missing these points. The degrees in the Segre embedding are $1,\ldots,1,e,\ldots,e$. Thus $M\le e^p\deg_{\rm Segre}(\operatorname{graph}\psi)$ by B\'ezout for isolated intersections \cite[Examples~8.4.6 and~12.3.1]{Ful}, even with excess components elsewhere.
\end{proof}

\Needspace{14\baselineskip}
We shall use \eqref{shrink} before taking a fiber product. Observe in the next lemma that the factor $m_0$ affects the new degree, while only the old degree $M$ enters the choice of the new radius.
\begin{lem}\label{fiber}
Let $\mathfrak{h}\ge0$ and let $G:U\to B_X(y,e^{-\mathfrak{h}})$ be a finite, proper, open holomorphic surjection with at most $m_0$ points per fiber and $Gx=y$. Let $h:(W,w_*)\to\B^p(0,e^{-\mathfrak{r}})$ be a marked cover of degree $M$ and $a:W\to X$ a holomorphic map into a bounded chart with $a(w_*)=y$. For a constant $C$ depending only on the chart bounds and $X$, put
\begin{equation}\label{pullcost}
        \mathfrak{r}'=\mathfrak{r}+CM(1+\mathfrak{h}+\log M).
\end{equation}
If $|h(w_*)|<e^{-\mathfrak{r}'}$, there is a marked cover $h':(W',w'_*)\to\B^p(0,e^{-\mathfrak{r}'})$ of degree at most $m_0M$, with maps $s:W'\to W$ and $a':W'\to U$ such that
\[
 s(w'_*)=w_*,\qquad a'(w'_*)=x,\qquad h'=h\circ s,\qquad Ga'=a\circ s.
\]
\end{lem}
\begin{proof}
Restrict as in \eqref{shrink} and retain a component through $w_*$, again denoted by $W$. This gives $a(W)\subset B_X(y,e^{-\mathfrak h})$. Form the reduced fiber product
\[
                 Z=\{(w,z)\in W\times U:a(w)=Gz\} .
\]
The projection $s$ onto $W$ is finite and proper by base change. It is also open. Indeed it maps $(O\times V)\cap Z$ onto $O\cap a^{-1}(G(V))$ for $O\subset W$, $V\subset U$ open.

Let us check that we can choose a component through $(w_*,x)$ of dimension $p$. Finiteness gives the upper bound. The finitely many components through this point together contain a neighborhood of it \cite[Ch.~II, Theorem~5.3]{Dem}. Their images under $s$ are analytic by Remmert's theorem \cite[Ch.~II, Theorem~8.8]{Dem}, and by openness they cover a neighborhood of $w_*$. They cannot all have dimension less than $p$.

Take such a component $W'$ and let $a'$ be its second projection. Then $h\circ s$ maps $W'$ onto the smaller ball. A general value gives at most $M$ choices for $w$, and for each of them at most $m_0$ choices for $z$, even if $a(W)$ lies entirely in the branch locus.
\end{proof}

\subsection{Transport by finite projections}
Suppose we have constructed a covering on $Y\subset X$ with the marked point over $y\in Y$. In Section~\ref{chow} we shall need one with the marked point over a nearby $x\in X$. If $X=\PP^m$ we can move $y$ to $x$ by a small unitary transformation and then use Lemma~\ref{pert}. For general $X$ we do this on $\PP^m$ after a finite projection. We explain how to lift the motion, even if $Y$ is contained in the ramification locus.

Fix a linear projection $\pi:X\to\PP^m$ with general center disjoint from $X$. It is finite, since a positive-dimensional fiber would meet the center, which is a hyperplane in the corresponding linear fiber space. Put $e_\pi=\topdeg\pi$.

\begin{lem}\label{transport}
For every irreducible $Y\subset X$ there are a proper closed algebraic subset $E_Y\subsetneq Y$ and constants $C\ge1,c,\mu>0$, $0<\theta\le1$, with the following property. Let $x\in X$, $y\in Y$, $\dist(y,E_Y)\ge t>0$, $t\le1$, $\delta=\dist(x,y)$. Assume
\[
                         4C\delta^\theta<c(t/2)^\mu .
\]
Given a marked cover $h:W\to\B^p(0,e^{-\mathfrak{r}})$ of degree $M_0$ and a holomorphic map $a:W\to Y$ with $a(w_*)=y$ and $a(W)\subset B(y,t/2)$, there are a marked space $(W',w'_*)$ and maps $s:W'\to W$, $a':W'\to X$ with $s(w'_*)=w_*$, $a'(w'_*)=x$ and
\[
       \sup_{W'}\dist(a',a\circ s)\le C\delta^\theta .
\]
Moreover $h\circ s$ covers the same ball with degree at most $e_\pi M_0$.
\end{lem}
\begin{proof}
Consider first the points in the same fiber as a point $u\in Y$. Let $\Gamma$ be the closure in $Y\times X$ of
\[
                  \{(u,z):\pi u=\pi z,\ u\ne z\},
\]
and let $E_Y=\{u:(u,u)\in\Gamma\}$. We have $E_Y\ne Y$. Otherwise the diagonal over $Y$ would be a component of $\Gamma$, since $\dim\Gamma\le\dim Y$ by finiteness. This contradicts the definition of $\Gamma$. Applying \eqref{loj} on $\Gamma$ we get
\begin{equation}\label{sep}
           \dist(u,z)\ge c\dist(u,E_Y)^\mu .
\end{equation}
If $\Gamma$ is empty there is nothing to estimate here.

Choose a unitary $T_0$ with $T_0\pi y=\pi x$ and $\|T_0-I\|\le C'\delta$. Let $W'$ be any reduced irreducible component through $(w_*,x)$ of
\[
               \{(w,z)\in W\times X:\pi z=T_0\pi a(w)\}.
\]
It has dimension $p$. Indeed we impose $m$ local equations on $W\times X$ and the first projection is finite. Denoting the two projections by $s,a'$, we see as in Lemma~\ref{fiber} that $h\circ s$ is a covering of degree at most $e_\pi M_0$.

It remains to estimate the continuous function $d(w,z)=\dist(z,a(w))$ on $W'$. By Lemma~\ref{inverselist} some point over $\pi a(w)$ is within $C\delta^\theta$ of $z$. Any such point other than $a(w)$ is at distance at least $c(t/2)^\mu$ from $a(w)$ by \eqref{sep}. Thus $d$ takes values in
\[
 [0,C\delta^\theta]\ \cup\ [c(t/2)^\mu-C\delta^\theta,\infty).
\]
The intervals are disjoint by hypothesis. As $W'$ is connected and $d(w_*,x)=\delta\le C\delta^\theta$, only the first interval occurs.
\end{proof}

\section{Periodic subvarieties and proof of Theorem A}\label{chow}
The factor $M$ in \eqref{shrink} explains why we cannot simply pull a covering back $n$ times by $f$. Its degree might increase by $d^{kn}$. We want to allow an increase of at most $Cb^n$ for an arbitrarily given $b>1$. The main result of this section is Theorem~\ref{slow}, in which we obtain at the same time a bound $CLb^n$ for $\mathfrak r$. Here $L$ measures the distance of the equations from the systems failing proper intersection, on a logarithmic scale.

\subsection{Orbit visits and periodic exceptional sets}
In studying the local degrees of iterates one is led to multiplicative cocycles. See Dinh \cite[Theorem~1.2]{DinhCocycle} and \cite[Section~3]{DSspeed} for the case of $\PP^k$. The estimate we need follows from a simple observation about returns to an algebraic set.
\begin{lem}\label{visits}
Let $F:X\to X$ be a finite surjective morphism of an irreducible projective variety. Given a proper algebraic subset $V\subset X$ and $\varepsilon>0$, there exist a forward invariant finite union $A$ of proper irreducible periodic subvarieties and a constant $C_\varepsilon$ such that for all $x\in X$ and $n\ge1$,
\[
 F^n x\notin A\quad\Longrightarrow\quad
 \#\{0\le j<n:F^j x\in V\}\le\varepsilon n+C_\varepsilon .
\]
\end{lem}
\begin{proof}
We use induction on $\dim V$, starting with the empty set. We may suppose $V$ irreducible, since in the case of $h$ components we can use $\varepsilon/h$ for each and take the union of the exceptional sets.

If $F^sV=V$, take $A=\bigcup_{i=0}^{s-1}F^iV$. An orbit ending outside $A$ cannot have visited $V$.

Otherwise, separate off those points of $V$ which return within $J$ steps. They form the set
\[
                    V_J=\bigcup_{i=1}^J(V\cap F^{-i}V).
\]
This has smaller dimension, for $F^iV\subset V$ would imply equality by finiteness. Two visits to $V\setminus V_J$ are separated by more than $J$ steps. There can thus be at most $1+n/J$ of them.

Choose $J\ge2/\varepsilon$ and use the induction hypothesis for $V_J$ with $\varepsilon/2$. Outside the resulting exceptional set at time $n$ the total number of visits is at most
\[
              1+\frac nJ+\frac{\varepsilon n}{2}+C_{\varepsilon/2}
                      \le \varepsilon n+1+C_{\varepsilon/2}.\qedhere
\]
\end{proof}

We deduce the following bound for the number of sheets to be used in a pullback.
\begin{prop}\label{degreebound}
Let $F:X\to X$ be a finite surjection of a normal irreducible projective variety. For every $\beta>1$ there exist a forward invariant finite union $A$ of proper irreducible periodic subvarieties and an integer $\ell_0\ge1$ such that
\[
    \ell\ge\ell_0,\quad F^\ell x\notin A
                 \quad\Longrightarrow\quad m_x(F^\ell)\le\beta^\ell .
\]
\end{prop}
\begin{proof}
Let $V$ be the inverse image of the complement of a dense Zariski open set over which $F$ is \'etale. We have $m_x(F)=1$ for $x\notin V$ and $m_x(F)\le b:=\topdeg F$ everywhere. Moreover the list of inverse images by $F^\ell$ is obtained by successively taking the lists for $F$. This holds over a general point, hence everywhere by Lemma~\ref{inverselist}. Choose $\varepsilon>0$ with $b^\varepsilon<\beta$. By Lemma~\ref{visits} there is an $A$ as in the statement such that for $F^\ell x\notin A$,
\[
       m_x(F^\ell)=\prod_{j=0}^{\ell-1}m_{F^jx}(F)
                      \le b^{\varepsilon\ell+C_\varepsilon}.
\]
This is less than $\beta^\ell$ as soon as $\ell$ is sufficiently large.
\end{proof}

\subsection{Descent along periodic subvarieties}\label{descent}
There is one more question concerning returns. The estimate of Lemma~\ref{transport} is useful near $Y$ only if we have some separation from $E_Y$. If the next few returns all fail to give this separation, the following lemma will allow us to work on a smaller periodic variety.
\begin{lem}\label{advance}
Let $F:X\to X$ be a finite surjection. Suppose $F^sY=Y$ for an irreducible $Y$, let $J=F^s$, and let $E\subsetneq Y$ be algebraic. There are fixed integers $a,a_0\ge0$ and an algebraic set $Y'\subset E$ with $JY'=Y'$ such that for all large $\mathfrak{h}$ and all $x\in X$ one of the following holds.
\begin{enumerate}
\item Some $0\le j\le a$ has $\dist(J^j x,E)\ge e^{-\mathfrak{h}}$.
\item $Y'$ is nonempty and $\dist(J^{a_0}x,Y')\le C e^{-c\mathfrak{h}}$.
\end{enumerate}
All components of $Y'$ are periodic under $F$ and have smaller dimension than $Y$.
\end{lem}
\begin{proof}
For $E=\varnothing$ the first alternative holds. Otherwise the points whose entire forward $J$-orbit stays in $E$ form $S=\bigcap_{j\ge0}J^{-j}E=\bigcap_{j=0}^a J^{-j}E$ for some $a$ by Noetherianity. Since $JS\subset S$ and $J$ is proper, the closed sets $J^iS$ decrease to a stationary value $Y'=J^{a_0}S$. Then $J$ permutes the components of $Y'$ and $Y'\subset E\subsetneq Y$.

If the first alternative fails, $u(x):=\max_{0\le j\le a}\dist(J^jx,E)<e^{-\mathfrak h}$. This continuous semialgebraic function has zero set $S$, so compactness excludes $S=\varnothing$ for large $\mathfrak h$. By \eqref{loj}, $\dist(x,S)\le Cu(x)^c$. Applying the fixed Lipschitz map $J^{a_0}$ proves the second alternative.
\end{proof}

\Needspace{18\baselineskip}
\subsection{The quantitative covering theorem}
In the course of the proof we shall restrict an iterate to a periodic subvariety and pass to its normalization. This is why we formulate the theorem for a normal projective variety $X$ with a morphism $\psi$ to $\PP^k$, where the equations are given.
\begin{thm}\label{slow}
Let $X$ be a normal irreducible projective variety of dimension $m$ and $F:X\to X$ a finite surjection. Given $p\ge1$ and $b>1$, there exists a finite family $\A_X=\A_X(F,p,b)$ of proper irreducible periodic subvarieties with the following property. Fix a morphism $\psi:X\to\PP^k$, an equation degree $e\ge1$, $\tau>0$ and sufficiently small $\eps>0$. Set
\[
 \Sigma_X=\bigcup_{Y\in\A_X\cup\{X\}}\Sigma(\psi|_Y,Y).
\]
There is a constant $C$ such that whenever $L\ge L(P,\Sigma_X)$, $y_n=\psi F^n x$ and
\begin{equation}\label{tiny}
           \ell_i(y_n)\ge\tau,\qquad |P|(y_n)<\exp(-2CL b^n),
\end{equation}
there is a marked cover with initial map $a:W\to X$ and $a(w_*)=x$, satisfying
\begin{align}
  \dist(a(w),x)&<\eps,\qquad \dist(\psi F^n a(w),y_n)<\eps,\nonumber\\
  h=P^{(i)}\circ\psi F^n\circ a &: W\longrightarrow\B^p(0,e^{-\mathfrak{r}}),
               \qquad \mathfrak{r}\le CL b^n,\quad M\le C b^n.\label{budgets}
\end{align}
The constant $C$ is uniform in $L,x,i,n$ and in all $p$-tuples $P$ of homogeneous polynomials of degree $e$ with joint coefficient norm one.
\end{thm}

\begin{proof}
We prove the theorem by induction on $m$. Let us indicate first at which point of the orbit the induction is to be used. Divide the orbit into blocks of a fixed length. As long as the endpoints are sufficiently far from the set $A$ of Proposition~\ref{degreebound}, we can pull a covering back along these blocks with a good bound on the degree. We need therefore construct a covering only at the first endpoint close to $A$. We shall do this by applying the induction hypothesis on a periodic subvariety and using Lemma~\ref{transport}.

If $m<p$, take $\A_X=\varnothing$. Lemma~\ref{startcover} at $F^nx$ shows that \eqref{tiny} cannot hold. For any bounded set of $n$ the theorem follows from the same lemma applied to $\psi F^n$, since $\Sigma(\psi F^n,X)=\Sigma(\psi,X)$ by finiteness and surjectivity of $F^n$. We may thus suppose $m\ge p$ and $n$ large. Denote the constant to be chosen in \eqref{tiny} and \eqref{budgets} by $C_\star\ge1$. In the proof $C,c$ will be independent of $C_\star,P,L,x,i,n$.

\smallskip
\noindent\emph{Step 1. Choice of scales and periodic subvarieties.}
Let $u>1$ and $1<\vartheta<u$. We shall use Proposition~\ref{degreebound} with $\beta=u$ and the induction hypothesis with $\vartheta$ in place of $b$.

For a periodic $Y$ of dimension $h$ we need the orbit at distance at most $e^{-Lb_h^n}$ from $Y$, but at least $e^{-L\xi_h^n}$ from the set $E_Y$ of Lemma~\ref{transport}. Here $n$ is the original length of the orbit, even when we work with a shorter part of it. We need only the following inequalities,
\begin{equation}\label{scaleorder}
  b_{h-1}<\xi_h\quad(h\ge1),\qquad
  \vartheta\xi_h<b_h,\qquad u^2 b_m<b .
\end{equation}
The three inequalities will be used in Steps 2, 3 and 4, respectively. The first permits a passage to lower dimension, the second a perturbation of the equations after shrinking the covering, and the last a pullback to the initial point. To satisfy all three take $u^{2m+6}<b$ and put
\[
 b_h=u^{2h+3},\qquad \xi_h=u^{2h+2}\quad(0\le h\le m),\qquad
 \vartheta=\sqrt u .
\]
Indeed $b_{h-1}/\xi_h=u^{-1}$ for $h\ge1$ and $\vartheta\xi_h/b_h=u^{-1/2}$.

We specify the subvarieties to be used. Apply Proposition~\ref{degreebound} with $\beta=u$ and fix $\ell\ge\ell_0$ for the length of a block. Begin with the components of $A$. For each $Y$ already chosen, fix a period $s$ and apply Lemma~\ref{advance} to the set $E_Y$ in Lemma~\ref{transport}. Add all components of the resulting $Y'$ to the list. Repeating this process gives only finitely many varieties, since the dimension decreases at each step.

On each such $Y$ we pass to the normalization $\nu:\widetilde Y\to Y$. The universal property (\href{https://stacks.math.columbia.edu/tag/035Q}{Stacks Project, Tag~035Q}, part~(4)) gives a unique lift $F_Y:\widetilde Y\to\widetilde Y$ with $\nu F_Y=F^s\nu$. This lift is dominant with finite fibers, since $F^s\nu$ is finite and onto. Being proper, it is surjective and finite (\href{https://stacks.math.columbia.edu/tag/02LS}{Stacks Project, Tag~02LS}). We may thus apply induction to $F_Y$, replacing $b$ by $\vartheta$. Include in $\A_X$ precisely the following varieties as $Y$ runs through the list,
\begin{equation}\label{phase}
 F^\iota(\nu C'),\qquad 0\le\iota<s,\qquad
 C'\in\{\widetilde Y\}\cup\A_{\widetilde Y}(F_Y,p,\vartheta).
\end{equation}
All of them are proper, irreducible and periodic, and the list is independent of $\psi$ and of the equations. The reason for retaining all residues $\iota$ is the following. Put $\psi_\iota=\psi F^\iota\nu$. Under the finite surjection $C'\to F^\iota(\nu C')$ inverse images preserve dimension and emptiness. Thus
\[
 \Sigma(\psi_\iota|_{C'},C')
  =\Sigma(\psi|_{F^\iota(\nu C')},F^\iota(\nu C'))\subseteq\Sigma_X .
\]
Consequently the same $L$ is admissible in the induction on $\widetilde Y$ for each $\psi_\iota$.

\smallskip
\noindent\emph{Step 2. Selection of the intermediate orbit point.}
Write $x_j=F^jx$ and inspect the orbit at the multiples of $\ell$ in $[0,n]$. Stop at the first such time $j_*$ for which $\dist(x_{j_*},A)\le e^{-Lb_m^n}$. If there is no such time, put $j_*=\ell\lf{n/\ell}$. In this case fewer than $\ell$ iterates remain, and Lemma~\ref{startcover} applied at $x_{j_*}$ to $\psi F^{n-j_*}$ gives $\mathfrak r\le CL$ and $M\le C$. We proceed directly to Step~4.

In the former case let $j=j_*$. We have for some $Y$ on our list, of dimension $h$,
\begin{equation}\label{nearB}
                      \dist(x_j,Y)\le e^{-L b_h^n}.
\end{equation}
Use Lemma~\ref{advance} with $E=E_Y$, $\mathfrak h=L\xi_h^n$. We shall repeat this operation only on passing to a variety of smaller dimension. Since the list is finite and each application takes a bounded number of iterates, we may fix beforehand a bound $N_0\ge1$ for the total number, including the last returns. If at any stage $n-j<N_0$, apply Lemma~\ref{startcover} at $x_j$ to $\psi F^{n-j}$ and go to Step~4.

In the second case of Lemma~\ref{advance}, the new point is at distance at most
\[
          Ce^{-cL\xi_h^n}\le e^{-L b_{h'}^n}
\]
from a component of dimension $h'<h$, by \eqref{scaleorder}. This component is on our list, so \eqref{nearB} holds again at the new time $j$.

We are left with the first case of the lemma, say for $Y$ of dimension $h$. After a bounded multiple of its period, at a time $j'$ with $j_*\le j'\le j_*+N_0$, put $x'=x_{j'}$ and take $y\in Y$ nearest to $x'$. We have
\begin{equation}\label{liftA}
 \delta:=\dist(x',y)\le Ce^{-L b_h^n},\qquad
 \dist(y,E_Y)\ge t_0:=\tfrac12 e^{-L\xi_h^n}.
\end{equation}

Indeed \eqref{nearB} gives the first estimate in \eqref{liftA} by Lipschitz continuity of the bounded iterate preserving $Y$. Since $\dist(x',E_Y)\ge2t_0$ and $\delta=o(t_0)$ we get the second. In fact, for the exponents of Lemma~\ref{transport},
\[
 \frac{\delta^\theta}{t_0^\mu}
 \le C\exp\big(-\theta Lb_h^n+\mu L\xi_h^n\big)
 \le C e^{-\theta L b_h^n/2}\longrightarrow0
\]
uniformly for $L\ge1$ because $\xi_h/b_h=u^{-1}$. Hence $4C\delta^\theta<c(t_0/2)^\mu$.

\smallskip
\noindent\emph{Step 3. Construction and transport of the covering.}
There are two requirements on the covering produced by induction at $y$. It must be small enough to admit transport to $x'$, and its radius after shrinking must still be large compared with the error of transport.

Write $n-j'=st+\iota$ with $0\le\iota<s$, take $\widetilde y\in\nu^{-1}y$ and put $z=\psi_\iota F_Y^t\widetilde y=\psi F^{n-j'}y$. Since $y_n=\psi F^{n-j'}x'$, the Lipschitz estimate gives
\[
 \dist(z,y_n)\le Ce^{Cn-L b_h^n},\qquad
 |P|(z)\le e^{-2C_\star Lb^n}+Ce^{Cn-L b_h^n}.
\]
Here $|P|$ is uniformly Lipschitz as the degree is fixed and $\|P\|=1$. In particular $\ell_i(z)\ge\tau/2$. Given $C_Y$, we have $|P|(z)<e^{-2C_YL\vartheta^t}$ for large $n$, since $t\le n$ and $\vartheta<\min(b_h,b)$. If $h<p$, this contradicts Lemma~\ref{startcover} for $\psi_\iota$ at $F_Y^t\widetilde y$. Otherwise by induction there is a map $\widetilde a$ with $\widetilde a(w_*)=\widetilde y$ such that
\[
 h_0=P^{(i)}\psi_\iota F_Y^t\widetilde a,\qquad
        \mathfrak{r}_0\le C_Y L \vartheta^t,\qquad M_0\le C_Y \vartheta^t .
\]
We take the initial image in a bounded chart and the final one in $B(z,\eps/4)\cap\{\ell_i\ge\tau/3\}$ by making the tolerance in the induction sufficiently small.

The other condition concerns the radius. We have to arrange that the image of $\nu\widetilde a$ lie in $B(y,t_0/2)$ without making the radius too small for Lemma~\ref{pert}.

By Lemma~\ref{osc} and the Lipschitz continuity of $\nu$, the diameter of the image of each component is less than $t_0/2$ on restricting the covering as in \eqref{shrink}, with
\begin{equation}\label{R1}
 \mathfrak{r}_1\le \mathfrak{r}_0+CM_0(1+L\xi_h^n+\log M_0)
       \le C L(\vartheta\xi_h)^n=o(L b_h^n),
\end{equation}
by the second inequality of \eqref{scaleorder}. In particular we have not lost the marked point. Indeed the above bound for $|P|(z)$ gives, as $n+\mathfrak r_1=o(Lb_h^n)$,
\[
      |h_0(w_*)|\le (2/\tau)^e |P|(z)=o(e^{-\mathfrak{r}_1}).
\]
Retain a reduced irreducible component through $w_*$. Then $\nu\widetilde a$ maps it into $B(y,t_0/2)$.

By Lemma~\ref{transport} we have a map $a'$ through $x'$ with a projection $s'$ to this component, $\deg(h_0\circ s')\le e_\pi M_0$. The displacement is bounded by $C\delta^\theta$, so $a'$ takes values in $B_X(x',\eps)$ by \eqref{liftA}. After composition with $\psi F^{n-j'}$ the displacement is at most $Ce^{Cn}\delta^\theta$. To compare it with the new radius, use \eqref{R1} and \eqref{liftA} to obtain
\[
 e^{\mathfrak{r}_1+Cn}\delta^\theta
 \le C\exp\big(\mathfrak{r}_1+Cn-\theta Lb_h^n\big)\longrightarrow0 .
\]
Thus at the end of the orbit the error is $o(e^{-\mathfrak r_1})$. Since $\dist(z,y_n)=o(1)$, the transported image lies in $B(y_n,\eps)\cap\{\ell_i\ge\tau/4\}$, where the derivatives of $P^{(i)}$ are bounded independently of $P$. Consequently
\[
 \|P^{(i)}\psi F^{n-j'}a'-h_0\circ s'\|_\infty<e^{-\mathfrak{r}_1}/8,\qquad
                 |P^{(i)}(y_n)|<e^{-\mathfrak{r}_1}/4 .
\]
Lemma~\ref{pert} now gives the covering at $x'$ at the cost of adding $\log4$ to $\mathfrak r_1$. In either construction, here or by Lemma~\ref{startcover} in Step~2, we have reached the bounds $M\le C\vartheta^n$, $\mathfrak r\le CLb_m^n$.

\smallskip
\noindent\emph{Step 4. Pullback to time zero.}
Suppose the covering was obtained at time $j_1$, $j_*\le j_1\le j_*+N_0$. Pull it back from $j_1$ to $j_*-\ell$ if $j_*>0$ and $\dist(x_{j_*},A)\le e^{-Lb_m^n}$, and to $j_*$ otherwise. This takes a single pullback of length $0\le\ell'\le N_0+\ell$.

For $\ell'>0$ use Proposition~\ref{clusters} with the full degree $(\topdeg F)^{\ell'}$. The radius is then fixed. Since $M\le C\vartheta^n$, the exponent prescribed by \eqref{pullcost} satisfies
\[
  \widehat{\mathfrak r}^{(0)}
    \le \mathfrak r+C(1+n)\vartheta^n
    \le CLb_m^n=o(Lb^n).
\]
For large $n$ the marked value therefore satisfies
\[
     |P^{(i)}(y_n)|\le\tau^{-e}\exp(-2C_\star Lb^n)
                     <\exp(-\widehat{\mathfrak r}^{(0)}).
\]
Thus Lemma~\ref{fiber} applies with $\mathfrak r^{(0)}=\widehat{\mathfrak r}^{(0)}$. For $\ell'=0$ we keep the same covering. In either case
\[
 M^{(0)}\le C\vartheta^n,\qquad \mathfrak{r}^{(0)}\le CLb_m^n .
\]

All remaining blocks have length $\ell$ and end at distance at least $e^{-Lb_m^n}$ from $A$. For these blocks Propositions~\ref{degreebound} and~\ref{clusters} allow us to take $m_0=\lf{u^\ell}$ and $\mathfrak h=C(1+Lb_m^n)$ in Lemma~\ref{fiber}. The initial neighborhoods may be taken in bounded charts with diameter less than $\eps$. In each pullback the final image can only shrink and the marked value stays the same.

After $N$ such pullbacks we have $M^{(N)}\le C\vartheta^nu^{N\ell}$. To see that we can make the next one, if any, note that $1+\mathfrak h+\log M^{(N)}\le CLb_m^n$. Thus the exponent in \eqref{pullcost} for the next pullback satisfies
\[
 \widehat{\mathfrak{r}}^{(N+1)}
 \le \mathfrak{r}^{(N)}+CLb_m^n\vartheta^n u^{N\ell}.
\]
Summing up to this step, we have $(N+1)\ell\le n$ and hence
\[
 \widehat{\mathfrak{r}}^{(N+1)}
 \le CLb_m^n\left(1+\vartheta^n\sum_{t=0}^{N}u^{t\ell}\right)
 \le CL(\vartheta u b_m)^n=o(Lb^n),
\]
since $\vartheta u b_m<u^2b_m<b$. Thus even at this stage $|P^{(i)}(y_n)|<\exp(-\widehat{\mathfrak r}^{(N+1)})$. Lemma~\ref{fiber} applies with $\mathfrak r^{(N+1)}=\widehat{\mathfrak r}^{(N+1)}$ and gives $M^{(N+1)}\le u^\ell M^{(N)}$. At time zero we conclude that $M\le C(\vartheta u)^n$ and $\mathfrak r=o(Lb^n)$.

All the comparisons for large $n$ are uniform in $L,C_\star\ge1$. Enlarging $C_\star$ to include bounded $n$ gives \eqref{budgets} with the asserted dependence of the constants.
\end{proof}

\subsection{Chow forms and proper intersection}
We next choose the equations to which Theorem~\ref{slow} will be applied. It suffices for Proposition~\ref{tube} that their common zero set contain $|Z|$ and have dimension $q$.
Fix $1<\lambda<d$ and take
\begin{equation}\label{bgamma}
                         1<b<\gamma<d/\lambda .
\end{equation}
Let $\A=\A_X$ be given by Theorem~\ref{slow} for $X=\PP^k$, $F=f$, $\psi=\id$. Recall that the Chow form $R_Z(H_0,\ldots,H_q)$ of $Z\in\Ch_{q,s}$ has degree $s$ in the coefficients of each hyperplane and vanishes precisely when their intersection meets $|Z|$. In this embedding the Chow space is projective and the universal incidence is closed \cite[3.16 and Definition~3.21]{Kol}.

Hence $\Delta_s$ is algebraic by upper semicontinuity of fiber dimension. For fixed $Z$ and $Y\in\A$, write $G=\operatorname{PGL}_{k+1}$. By transitivity
\[
       \dim\{(g,x)\in G\times |Z|:gx\in Y\}=\dim G+q+\dim Y-k.
\]
A general $gZ$ therefore meets $Y$ properly. Since $\A$ is finite and the connected group $G$ preserves each Chow component, $\Delta_s$ contains no component.

\begin{lem}\label{chowchoice}
For every $Z\notin\Delta_s$ of degree $s$ there is a normalized $p$-tuple of degree $e=(q+1)s$ satisfying
\[
        |Z|\subset V(P),\qquad P\notin\Sigma_X,\qquad
                L(P,\Sigma_X)\le C_s L_s(Z).
\]
\end{lem}
\begin{proof}
We use the classical equations of Chow and van der Waerden \cite[Ch.~3, Section~2, Corollary~2.6]{GKZ}. The hyperplanes through $[z]$ have equations $l^{\mathsf T}\zeta=0$ with $l=Uz$, $U$ skew-symmetric. Indeed, given $l^{\mathsf T}z=0$, choose $w$ with $w^{\mathsf T}z=1$ and take $U=lw^{\mathsf T}-wl^{\mathsf T}$. For a tuple $U=(U_0,\ldots,U_q)$ of such matrices let
\[
 T_U R(z)=R(U_0z,\ldots,U_qz).
\]
As $U$ varies, the forms $T_U R_Z$ cut out $|Z|$ set-theoretically. They clearly vanish there. Through any other point one can pass $q+1$ hyperplanes whose intersection misses $|Z|$, by cutting successively. The degree of the equations is $(q+1)s$ also for reducible cycles, the Chow form being multiplicative.

Suppose $Z\notin\Delta_s$. Choose $p$ of these equations successively, cutting $X$ and the members of $\A$ at the same time. At each stage the components already in $|Z|$ satisfy the required dimension bound. For each of the remaining components the condition that the next equation vanish identically on it is proper algebraic in $U$. There are only finitely many conditions to avoid and the space of tuples is irreducible.

Let $\widehat\Sigma$ be the affine cone of bad systems including zero. As $T=(T_{U^1},\ldots,T_{U^p})$ varies, the open sets $\{Z:TR_Z\notin\widehat\Sigma\}$ thus cover $\Ch_{q,s}\setminus\Delta_s$ and lie in it since the equations vanish on $|Z|$. Take a finite subcover given by $T_1,\ldots,T_N$. For unit Chow vectors put
\[
 \delta(R)=\max_{\nu\le N}\dist(T_\nu R,\widehat\Sigma) .
\]
This is well defined on the Chow space, continuous and semialgebraic, and vanishes precisely on $\Delta_s$. For an index $\nu$ realizing the maximum, homogeneity of the distance to a cone and \eqref{loj} give
\[
 \dist\left(\frac{T_\nu R_Z}{\|T_\nu R_Z\|},\widehat\Sigma\right)
   =\frac{\delta(R_Z)}{\|T_\nu R_Z\|}
   \ge \frac{c}{\max_\mu\|T_\mu\|}\Chd(Z,\Delta_s)^M .
\]
For $\Delta_s=\varnothing$ use the positive minimum of $\delta$. Taking logarithms gives the desired bound.
\end{proof}

\subsection{From approximate zeros to a thin tube}
\begin{proof}[Proof of \ta]
Choose $P$ as in Lemma~\ref{chowchoice}. Let $L=L(P,\Sigma_X)$ and $V_n=f^{-n}V(P)$. As the equations intersect properly on $X$, $V_n$ has pure dimension $q$ and reduced degree at most $e^pd^{pn}$. We claim that for each $C_0>0$ and all large $n$,
\begin{equation}\label{thinA}
 \{\dist(f^n x,|Z|)\le C_0 e^{-L\gamma^n}\}
    \subset\{\dist(x,V_n)\le\rho_n\},\quad
 \rho_n=\exp[-cL(\gamma/b)^n].
\end{equation}
Take $x$ on the left and choose $i$ with $\ell_i(f^nx)\ge(k+1)^{-1/2}$. Since $P$ vanishes on $|Z|$ and $\|P\|=1$, we have $|P^{(i)}(f^nx)|\le Ce^{-L\gamma^n}$. We may apply Theorem~\ref{slow} by \eqref{bgamma}. Shrink the ball to radius $\exp(-L\gamma^n/2)$. It still contains the marked value and in Lemma~\ref{osc} we have
\[
        u=(L\gamma^n/2-\mathfrak{r})/M\ge c'L(\gamma/b)^n .
\]
Choose $w$ over $0$ in the component through $w_*$. Then $a(w)\in V_n$ and $\dist(a(w),x)\le CMe^{-u}\le\rho_n$ on decreasing $c$. This proves \eqref{thinA}.

Thus \eqref{tubecondition} holds in Proposition~\ref{tube} for $W=Z$, $i=n$, $t=L\gamma^n$, $V=V_n$ and $E=\varnothing$. Taking $R=\omega^r$ in \eqref{localbound} gives
\[
 \|K_n(Z)\|\le rL(\gamma/d)^n
                  +C e^p d^{pn}\rho_n^2(1+|\log\rho_n|).
\]
The second term decreases superexponentially, uniformly in $L\ge1$, because $\gamma>b$. For the first we use the other inequality $\gamma<d/\lambda$, which gives the bound $rL\lambda^{-n}$. Since $L\le C_sL_s(Z)$, \eqref{error} proves \eqref{Agoal} for $\alpha=2$ after a change of constant for bounded $n$. Apply \eqref{interp} to conclude.
\end{proof}

\section{Induction on the dimension of the cycle and proof of Theorem B}\label{invariantproof}
\subsection{Outline of the argument}\label{outlineB}
The exceptional set $A$ in this proof is chosen to control local degrees, independently of the family $\A$ of \ta. We take an iterate $F$ of degree $D$ for which $F^{-1}H=H$ for each $H\in\mathscr H_f$. We can arrange that $m_x(F)<D$ for $Fx\notin A$, where $A$ is a finite union of periodic subvarieties containing $\E$. No extra hypothesis on the intersection of $Z$ with $A$ will be made.

If we follow an orbit for only $i$ of the $n$ steps, the target at the last step has to be $W=(F^{n-i})^*Z$. Indeed $F^{-i}|W|=F^{-n}|Z|$. Suppose $F^ix$ is very close to $|W|$. As long as the end of the orbit stays sufficiently far from $A$, we can lift a nearest point of $|W|$ by \eqref{match}. For the rest of the orbit the cruder estimate \eqref{globalmatch} suffices, leaving us within the range of Proposition~\ref{tube}.

For visits near a member $H$ of $\mathscr H_f$ meeting $Z$ we argue by induction on the dimension of the cycle, passing to $Z\cdot H$. Visits close to $A$ but away from $\E$ are dealt with by counting. Namely, whenever $\dist(y,\E)\ge\rho>0$, at least one of the inverse images of $y$ by $F$ is at distance $\ge c\rho^M$ from $A$ (Lemma~\ref{escape}). Thus, starting at any point of
\[
        \{\dist(\cdot,A)<c\rho^M/2,\quad \dist(\cdot,\E)\ge\rho\}
\]
we have conditional probability at least $D^{-k}$ of leaving this region at the next inverse step, multiplicities being counted. The probability of remaining there for $m$ steps is at most $(1-D^{-k})^m$. We shall need the estimate near $\E$ twice, in replacing the factors of the test form and in making the final count.

\emph{Curves in $\PP^3$.}
For a curve $Z$ meeting a totally invariant plane $H$ properly, $Z\cdot H$ is a zero-cycle of degree $\deg Z$. In order to apply induction its support has to miss all proper totally invariant sets of $H$. Meeting the planes properly does not ensure this. For instance the line parametrized by $[s:s:t:t]$ meets every coordinate plane properly. For the coordinate power map its intersection point $[0:0:1:1]$ with $H=\{x_0=0\}$ belongs to the totally invariant line $\{x_0=x_1=0\}$ in $H$.

For a curve satisfying the hypothesis of \tb\ we have $q=1$, $r=2$ and $K_n(Z)$ of bidegree $(1,1)$. Write $J_n(R)=\p{K_n(Z)}R$ for the map $F$. The two replacements are
\[
 J_n(\omega^2)\ \longrightarrow\ J_n(R_{j_1}\omega)\
                 \longrightarrow\ J_n(R_{j_1}R_{j_2}).
\]
Only one summand is shown at each stage, apart from coefficients and errors. The forms $R_{j_a}$ are normalized pullbacks by $F^{j_a}$, where $j_2\ge2j_1$. On integrating by parts in the first factor we encounter $Q_nR_{j_2}$. Since $Q_n$ is the normalized inverse cycle, both factors in this measure are, up to normalization, pullbacks by $F^{j_2}$. The count is therefore given by Lemma~\ref{trace}, even at branch values.

\subsection{Totally invariant subspaces}\label{centers}
Let $H$ be an irreducible component of a proper totally invariant algebraic set. Every component of the set is the image of a component, so $f$ permutes them. Take $s$ such that $f^s$ fixes each one. A component of $f^{-s}H$ maps onto $H$ by flatness. It lies in one of the fixed components, which must consequently contain $H$ and so equal $H$. This proves $f^{-s}H=H$.

Conversely, if $H$ is proper and irreducible and $f^{-s}H=H$, applying $f^{s-j}$ gives $f^{-j}H=f^{s-j}H$ for $0\le j\le s$. It follows that $\bigcup_{j=0}^{s-1}f^jH$ is totally invariant and has $H$ as a component. This characterization gives $\mathscr H_{f^a}=\mathscr H_f$ for every $a\ge1$.

Applied to $f^s$, the linearity theorem of Luo--Meng \cite[Linearity Theorem]{LM} shows that $H$ is linear. One may also apply Matsuzawa--Yoshikawa \cite[Theorem~1.1]{MY} to the union above. In unitary coordinates adapted to $H$ we have
\begin{equation}\label{normal}
 H=\{[z:w]:w=0\},\qquad
 \dist([z:w],H)=\frac{\|w\|}{\|(z,w)\|},\qquad c=\codim H .
\end{equation}

For the induction it is useful to allow the supports to vary as follows. Let $\Y$ be a closed subset of $I\times\PP^k$, $I$ a compact metric space, with algebraic fibers $Y_t$ of dimension at most $q$. Suppose
\[
                 \dim(Y_t\cap H)\le\dim H-p
          \quad\text{for all }t\in I,\ H\in\mathscr H_f .
\]
We prove \eqref{Bgoal} for all effective $q$-cycles of bounded degree supported in some $Y_t$, by induction on $q$ simultaneously in all ambient dimensions. We allow $\Cst$ to depend on the family and the degree bound, the exponents only on $f,p$. The universal family over $\K$ gives the assertion of \tb.

For a common multiple $a$ of the periods, to be fixed below, $F=f^a$ satisfies $F^{-1}H=H$ for all $H\in\mathscr H_f$. We write
\[
 D=d^a,\quad F_j=F^j,\quad x_j=F_jx,\quad
 Q_j=\frac{F_j^*[Z]}{D^{pj}\deg Z},\quad \Omega_j=D^{-j}F_j^*\omega .
\]
The notation of Section~\ref{cycles}, in particular $g_j$ in \eqref{green}, will refer to $F,D$ in place of $f,d$.

Separate the subspaces into $\mathscr H_+=\{H\in\mathscr H_f:\dim H\ge p\}$ and its complement $\mathscr H_-$ in $\mathscr H_f$. The latter are disjoint from all $Y_t$, with a uniform positive separation by compactness.

For $H\in\mathscr H_+$ of codimension $c$, proper intersection with a linear space gives a $(q-c)$-cycle $Z\cdot H$ of degree $\deg Z$ on $H$, still of codimension $p$. If $V\subset H$ is totally invariant under $F|_H$, then $F^{-1}V=(F|_H)^{-1}V=V$. Hence $\mathscr H_{F|_H}\subset\mathscr H_f$. For each member $H'$ of this smaller family we have $(Y_t\cap H)\cap H'=Y_t\cap H'$. The dimension condition on $H$ follows, and induction applies to the closed family with fibers $Y_t\cap H$.

When $\mathscr H_+$ is empty, in particular when $q=0$, Proposition~\ref{local} is vacuous. We take $b_*=\log D$, $v_0=1/4$ and $\widehat V=V$ in Lemma~\ref{signed}. We can then omit Section~\ref{compression}. Sections~\ref{replace} and~\ref{terminal} therefore cover the initial case of the induction.

\subsection{Local degrees and exceptional sets}\label{locdegr}
For the comparison of inverse images it will suffice to bound the local degree outside the inverse image of $A$. For the volume estimate we need a bound on the order of the Jacobian, and we need it at every point outside $\E$, including points of $A\setminus\E$.

\begin{lem}\label{jacgrowth}
There exist $C>0$ and $1<\rho<d$ such that
\[
              \sup_{x\notin\E}\ord_x\Jac(f^n)\le C\rho^n
              \qquad(n\ge1).
\]
\end{lem}
\begin{proof}
One can deduce this from Parra \cite[Theorems~4.3 and~4.7, see also (6.6)]{Parra}, whose exceptional set is totally invariant and hence contained in $\E$. We include a direct argument for projective space. As in the proof of \cite[Theorem~4.3]{Parra}, the observation is that a single Jacobian can be used to estimate the degrees of many reduced inverse images at once.

Put $\kappa_n(x)=1+\ord_x\Jac(f^n)$ and $\kappa_0=1$. We shall use the two elementary inequalities
\[
 \kappa_{n+m}(x)\le\kappa_n(x)\kappa_m(f^nx),
 \qquad \kappa_n\le(k+1)d^n .
\]
To check the first, write $G=f^n$. For a nonzero holomorphic germ $u$ at $Gx$ we have $\ord_x(u\circ G)\le\kappa_n(x)\ord_{Gx}u$. Indeed we may assume $u(Gx)=0$. Take a partial derivative $v$ of $u$ of order one with $\ord_{Gx}v=\ord_{Gx}u-1$.
Multiplying the chain rule by the adjugate of $\mathrm dG$ shows that $(\Jac G)(v\circ G)$ belongs to the ideal of first derivatives of $u\circ G$, whence
$\ord_x(u\circ G)\le\kappa_n(x)+\ord_x(v\circ G)$.
This proves the assertion by induction on the order of $u$. Apply it to $u=\Jac(f^m)$ in local coordinates. The other inequality follows from the degree $(k+1)(d^n-1)$ of the homogeneous polynomial $P_n$ representing $\Jac(f^n)$.

For $t>0$ put $S_t=\bigcap_{n\ge0}\{\kappa_n\ge td^n\}$. These are proper algebraic sets, since eventually $td^n>1$. We shall use the following inclusion, valid for each fixed $t$ once $N$ is large enough,
\[
              \{\kappa_N\ge td^N\}\subset S_{t/(k+1)} .
\]
Indeed $td^N\le\kappa_N(x)\le(k+1)d^{N-n}\kappa_n(x)$ gives the inequalities defining the right hand side for $0\le n\le N$. By Noetherianity a finite initial segment suffices.

If some $S_t$ is not contained in $\E$, choose among all components of all $S_t$ not contained in $\E$ one of least codimension $c$, say $Y$ in $S_\eta$. By finite flatness $Y_j=(f^{-j}Y)_{\rm red}$ is pure of codimension $c$. Every component maps onto $Y$ and hence none lies in $\E$.

Taking $X=\PP^k$ and return time one in \cite[Theorem~6.1 and Lemma~6.10]{DS08}, we get for a suitable $\gamma>0$
\[
      \deg Y_j\ge\gamma d^{cj},\qquad
      \sum_{j=0}^M d^{-cj}\deg Y_j\ge\gamma(M+1).
\]
On the other hand, the sum on the left is bounded. To see this, fix $M$, put $t=\eta d^{-M}/4$ and take $N>M$ large enough for the preceding inclusion to hold and for $td^N\ge1$. Let $h=\lf{td^N}$.

Consider the linear system $\mathcal L$ generated by all derivatives of order $h$ of $P_N$. Euler's identity identifies its base locus as
\[
 \{\ord_xP_N>h\}\subset\{\kappa_N\ge td^N\}\subset S_{t/(k+1)} .
\]
Off $\E$ this locus has dimension at most $k-c$ by minimality of $c$. For $x\in Y_j$, $0\le j\le M$, the chain rule gives
\[
 \ord_x P_N\ge\ord_{f^jx}P_{N-j}\ge\eta d^{N-j}-1 .
\]
Thus each member of $\mathcal L$ has order at least $\eta d^{N-j}-1-h\ge\eta d^{N-j}/2$ at $x$, since $1\le h\le\eta d^{N-j}/4$.

Cut by a general $c$-plane $\Lambda$ and set $\Gamma_j=\Lambda\cap Y_j$, $\Gamma=\bigcup_{j=0}^M\Gamma_j$. Each $\Gamma_j$ consists of $\deg Y_j$ distinct points, all off $\E$ since $\dim(Y_j\cap\E)<k-c$. On $\Lambda\setminus\E$ the base locus is finite. Cutting successively with $c$ general members of $\mathcal L|_\Lambda$ therefore gives isolated intersections at the points of $\Gamma$, as each new cut can avoid containing any of the positive-dimensional components off $\E$.

A point $z$ of $\Gamma$ may occur several times. Use the first occurrence $\ell(z)=\min\{j:z\in\Gamma_j\}$ to estimate its intersection multiplicity from below by $(\eta d^{N-\ell(z)}/2)^c$, by \cite[Corollary~12.4]{Ful}. The sum of these multiplicities is at most $((k+1)d^N)^c$ by \cite[Theorem~12.3]{Ful}, irrespective of excess components in $\E$. The total weight of $z$ in the sum is at most $d^{-c\ell(z)}/(1-d^{-c})$. Consequently
\[
 \gamma(M+1)\le \sum_{j=0}^M d^{-cj}\#\Gamma_j
 \le\frac{\sum_{z\in\Gamma} d^{-c\ell(z)}}{1-d^{-c}}
 \le\frac{(2(k+1)/\eta)^c}{1-d^{-c}} .
\]
This is impossible for $M$ large. Hence $S_t\subseteq\E$ for all $t>0$.

Taking $t=1/4$ in the inclusion, we can now fix $a_0$ such that $d^{a_0}>4$ and $\kappa_{a_0}<d^{a_0}/4$ off $\E$. Put $\rho=d\,4^{-1/a_0}$. For $x\notin\E$ and $n=ma_0+s$, $0\le s<a_0$, we have by total invariance and submultiplicativity
\[
 \kappa_n(x)\le (d^{a_0}/4)^m(k+1)d^s
       \le 4(k+1)\rho^n .\qedhere
\]

\end{proof}

We now choose the same iterate for the three estimates needed below.

\begin{lem}\label{escape}
There is a proper algebraic set $A\supseteq\E$ with $f(A)\subset A$ such that for all sufficiently large common multiples $a$ as above there are $1<\delta<D$, an integer $m_J\ge1$ and $c,M>0$ satisfying
\begin{align}
 m_x(F)&<\delta &&\text{if }Fx\notin A,\label{locgap}\\
 \max_{Fz=y}\dist(z,A)&\ge c\dist(y,\E)^M &&\text{for all }y,\label{escapeeq}\\
 \ord_x\Jac F&\le m_J &&\text{if }x\notin\E,\qquad \Delta:=1+2m_J<D.\label{jacgap}
\end{align}
\end{lem}
\begin{proof}
Choose $1<\beta<d$ and apply Proposition~\ref{degreebound} to $f$. Adjoining $\E$ to the exceptional set so obtained gives a finite union $A$ of periodic subvarieties. For all sufficiently large $a$ we have $m_x(F)\le\beta^a$ when $Fx\notin A$. This gives \eqref{locgap} with any $\beta^a<\delta<D$.

For the second assertion we argue as in \cite[Lemma~4.5]{DSspeed}. The sets $C_j=\{y:f^{-j}y\subset A\}$ are closed since the flat maps $f^j$ are open, and decrease since $f(A)\subset A$. Their intersection is $\E$ by \cite[Lemma~3.3]{DSspeed}. Thus $C_b=\E$ for some $b$. By \eqref{loj} we have
\[
      \max_{f^bw=y}\dist(w,A)\ge c\dist(y,\E)^M,
\]
since the left hand side is continuous semialgebraic with zero set $\E$. If $\E$ is empty use its positive minimum. For a maximizing $w$ take any $z$ with $f^{a-b}z=w$, $a\ge b$. Then
\[
 \dist(w,A)\le \max\{1,\Lip(f^{a-b})\}\dist(z,A).
\]
Here we used $f^{a-b}A\subset A$. Since $Fz=y$, this gives \eqref{escapeeq}.

Finally we can take $m_J=\lc{C\rho^a}$ by Lemma~\ref{jacgrowth}. Since $\rho<d$, we have $1+2m_J=o(d^a)$, which gives \eqref{jacgap}.
\end{proof}

In what follows we fix such an $F$. For a nonempty closed set $V$ put $L_V(y)=-\log\dist(y,V)$, so that $L_V(y)\ge t$ means $\dist(y,V)\le e^{-t}$. Put $L_\varnothing=0$.
\subsection{Choice of scales and a volume estimate}\label{volsection}
In following inverse images for $i$ steps we shall use the exponent $1/\delta$ in \eqref{match} from time $i$ down to time $\lc{\sigma i}$, and the exponent $1/D^k$ before that. The number $\sigma$ must be small enough to allow for the loss in the earlier steps. More precisely, put $a_*=\log_D\delta<1$ and take $0<\sigma<1/4$ so that
\begin{equation}\label{sigma}
                 (1-a_*)(1-\sigma)-(k-1)\sigma>0.
\end{equation}
To specify the neighborhoods of $\E$ in which the induction hypothesis will be used, fix
\begin{equation}\label{thresholds}
   0<\eta<\frac1{20(r+1)},\qquad
   \tau_j=D^{-\eta j},\qquad H_j=\tau_jD^j .
\end{equation}
Denote by $\Vol$ the volume for $\omega^k$. We estimate the volume of the set of points whose images at time $j$ are very near $A$ but at distance at least $e^{-2H_j}$ from $\E$.

In dimension two Favre and Jonsson \cite[Section~6, especially Proposition~6.3]{FJ} used the order of vanishing of the Jacobian to bound the volume of a forward image from below. In our case the neighborhood of $\E$ varies with $j$, so in \eqref{onevol} below we have to keep the dependence on its radius $\rho$.
\begin{lem}\label{volume}
There are $\beta_0,\nu>0$ such that for $0<\beta\le\beta_0$, fixed $c_0>0$ and all sufficiently large $j$,
\begin{equation}\label{volgoal}
 \Vol\{x:L_A(x_j)\ge c_0 D^{(1-\beta)j},\
                       L_\E(x_j)\le 2H_j\}\le \exp(-D^{\nu j}).
\end{equation}
The exponent $\nu$ stays fixed when $\beta$ decreases.
\end{lem}
\begin{proof}
We begin with a bound for the image of a Borel set $B$ in a single step. If $\dist(B,\E)\ge\rho$, $0<\rho\le1$, then
\begin{equation}\label{onevol}
 \Vol(FB)\ge c\rho^M\Vol(B)^\Delta.
\end{equation}
Work on finitely many compact semialgebraic pieces of slightly larger charts. By \eqref{jacgap} the derivatives of the local Jacobian $J$ through order $m_J$, including $J$ itself, have no common zero off $\E$. By polarization and \eqref{loj}, at each point of $B$ one of finitely many real directional derivatives of $\Re J,\Im J$ has modulus at least $c\rho^C$. Its modulus stays above $c\rho^C/2$ on the ball of radius $c'\rho^C$, by boundedness of derivatives through order $m_J+1$. We need $O(\rho^{-C'})$ such balls.

On any one ball let $h$ be the order of the derivative in question. If $h>0$, the length cut out by $|J|\le t$ on a line parallel to the chosen direction is at most $C(t/\rho^C)^{1/h}$ by \cite[Lemma~1.2]{CCW}. If $h=0$, there is nothing to estimate for $t<c\rho^C/2$, and for larger $t$ we may use the whole ball. Integration in the transverse variables and summation over the covering give, on comparing the coordinate and metric Jacobians and increasing $C'$ if necessary,
\[
 \Vol(B\cap\{|\Jac F|\le t\})\le C\rho^{-C'}t^{1/m_J},\qquad 0<t<1.
\]
Assume $\Vol(B)>0$. Take $t=c\rho^{C''}\Vol(B)^{m_J}$, with $C''$ large and then $c$ small, so that the last bound is at most $\Vol(B)/2$. A change of variables gives
\[
    D^k\Vol(FB)\ge\int_B|\Jac F|^2\omega^k
                       \ge \tfrac12t^2\Vol(B),
\]
which is \eqref{onevol}, since $\Delta=1+2m_J$.

The advantage of \eqref{onevol} is the exponent $\Delta<D$. Its drawback is the factor $\rho^M$, which becomes small near $\E$. For this reason we shall use it only for the last part of the orbit.

Let $B$ now denote the set in \eqref{volgoal}, assumed to have positive volume, and put $s_h=-\log\Vol(F_hB)$. The Lipschitz bound and invariance of $\E$ give $\dist(F_hB,\E)\ge e^{-CH_j}$ for $0\le h\le j$. Hence $s_{h+1}\le\Delta s_h+CH_j$ for $h<j$. At the other end, covering a fixed hypersurface containing $A$ as in Proposition~\ref{tube} gives $s_j\ge cD^{(1-\beta)j}$. Solving the preceding inequality backwards for $l=\lf{\theta j}$ steps, we obtain at $h=j-l$
\[
 s_h\ge c\Delta^{-l}D^{(1-\beta)j}-CH_j .
\]
Put $\xi_0=\log_D\Delta<1$. The exponent $1-\beta-\theta\xi_0$ should exceed $1-\eta$ to absorb the last term, and $1-\theta$ to allow division by $D^h$ below. Both inequalities hold with a fixed margin if we first choose $0<\theta<1/2$ with $\theta\xi_0<\eta/3$ and then $0<\beta_0<\min\{\eta/3,\theta(1-\xi_0)/3\}$, for all $\beta\le\beta_0$. Thus $s_h\ge D^{h+\xi j}$ for some $\xi>0$.

For the first $h$ steps we use the volume estimate of Bayraktar \cite[Theorem~3.1]{Bay}, refining that of Guedj \cite[Theorem~0.1]{Gue}. The first dynamical degree of $F$ is $D$ and $\int F_h^*\omega\,\omega^{k-1}=D^h$. Hence
\[
 (C_1\Vol(B))^{C_2D^h}\le\Vol(F_h B)\le\exp(-D^{h+\xi j}).
\]
Thus $\Vol(B)\le C_1^{-1}\exp(-D^{\xi j}/C_2)$, which proves \eqref{volgoal} with any fixed $0<\nu<\xi$.
\end{proof}

\subsection{Reduction to three propositions}\label{scheme}
In Lemma~\ref{compare} we were free to choose the stage at which to deform a cycle. For $0\le i\le n$ set
\[
 K_{i,n}:=K_i(F_{n-i}^*Z),\qquad
 P_{i,n}^+:=P_i^+(F_{n-i}^*Z).
\]
Here $n$ counts all the pullbacks, $i$ only those following the deformation. In particular $K_{n,n}=K_n(Z)$. Use one radial measure $\tau$ throughout. For $i<n$ the matrix density is fixed independently of $\Y$. For $i=n$ it is chosen once for the whole family $\Y$, subject to the support condition in Section~\ref{regular}.

Observe that the negative term in \eqref{diskdd} is independent of $i$, since $\deg(F_{n-i}^*Z)=D^{p(n-i)}\deg Z$ and $F_i^*(F_{n-i}^*Z)=F_n^*Z$. We have, with $J_n$ defined by the second equality,
\begin{equation}\label{longdisk}
 \ddc K_{i,n}=P_{i,n}^+-Q_n\quad(0\le i\le n),\qquad
 J_n(R):=\p{K_{n,n}}{R}.
\end{equation}
By Proposition~\ref{diskprop}, $P_{i,n}^+\le C\Omega_i^p$ for $i<n$, with $C$ independent of $i,n,Z$. For $i=n$ the constant may depend on $\Y$. Applying Lemma~\ref{compare} to $F$ with $W=Z$ and $m=n-i$ gives
\[
             |\p{K_{i,n}-K_{n,n}}R|\le\Cst D^{-i}
\]
for every smooth strongly positive closed $(r,r)$ form $R$ of mass one.

By \eqref{error} it suffices to prove exponential decay of $J_n(\omega^r)$. The exponents in the following three propositions are independent of $\Y$ and the degree bound.

The first proposition is the only one in which we apply the induction hypothesis. Notice that it is the image of the support of $R$ at time $l$ which is required to be near $H$. We allow $R$ to depend on $n$.

\begin{prop}\label{local}
There exist $b_*>0$, $v_0>0$ such that for every fixed $0<v\le v_0$ and $C_0>0$ the following holds. Let $R$ be a smooth strongly positive closed $(r,r)$ form of mass one. If for $H\in\mathscr H_+$ and $0\le l\le vn$ one has
\begin{equation}\label{suppR}
     F_l(\supp R)\subset\{\dist(\cdot,H)\le e^{-n^2}\},\qquad
                R\le\exp(C_0D^{vn})\omega^r ,
\end{equation}
then $J_n(R)\le C_{\Y,v,C_0}e^{-b_*n}$.
\end{prop}

Fix $v$ as above sufficiently small that
\begin{equation}\label{choicev}
                   v<1/4,\qquad b_*>2v\log D .
\end{equation}
In the next two propositions $\beta>0$ will be sufficiently small and fixed. We use $c_*>0$ as a lower bound for the times divided by $n$. The constants and the lower bound on $n$ may depend on $\beta,c_*,v$.

Put $\J_i=\{\lc{\sigma i},\ldots,i\}$. In estimating $J_n(U\omega)$ we fix a length $i$ and sum over the possible times $j\in\J_i$ of a visit near $A$, when $A\ne\varnothing$. In particular at the $h$th step we choose $i_h$, whereas $j_h$ runs through $\J_{i_h}$.

We keep the $q$ factors of $U$ fixed and replace the last $\omega$ in each summand by $R_j=D^{-j}F_j^*B^{(j)}$ for a smooth semipositive closed $(1,1)$ form $B^{(j)}$ of mass one. If we have already made $s$ replacements, $U$ contains $s$ such pullbacks at times $t_\mu$ and $q-s$ copies of $\omega$. We impose an upper bound on $t_\mu$ to control the density of $U$.

\begin{prop}\label{recur}
There is $\gamma_0>0$, independent of $\beta$ and $c_*$, with the following property. If $A\ne\varnothing$, the smooth positive closed $(1,1)$ forms $R_j$ of mass one defined in \eqref{pure} below satisfy, for $c_*n\le i\le vn$ and
\begin{equation}\label{old}
   U=\omega^{q-s}\prod_{\mu=1}^s R_{t_\mu},\qquad
      0\le s\le q,\quad 1\le t_\mu\le\gamma_0 i ,
\end{equation}
the estimate
\begin{equation}\label{receq}
       J_n(U\omega)\le \Cst D^{-\beta\sigma i/4}
           + C D^{\beta i}\sum_{j\in\J_i}J_n(UR_j).
\end{equation}
If $A=\varnothing$ the first term alone bounds $J_n(\omega^r)$.
\end{prop}

After $r$ applications of this estimate there is no $\omega$ left. For the resulting products we have the following bound.

\begin{prop}\label{endprop}
If $A\ne\varnothing$, there exists $\kappa>0$, independent of $\beta$ and $c_*$, such that for $c_*n\le j_1<\cdots<j_r\le vn$ and $j_{h+1}\ge2j_h$,
\begin{equation}\label{endmass}
              J_n(R_{j_1}\cdots R_{j_r})\le \Cst D^{-\kappa j_1}.
\end{equation}
\end{prop}

Propositions~\ref{local}, \ref{recur} and~\ref{endprop} are proved in Sections~\ref{compression}, \ref{replace} and~\ref{terminal}, respectively.

\subsection{Choice of time scales and proof of Theorem B}\label{timechoice}
We return to the family of Section~\ref{centers}. Assuming \tb\ in smaller dimension of the cycle, take $F=f^a$ as in Lemma~\ref{escape}, choose $\sigma,\eta$ by \eqref{sigma} and \eqref{thresholds} and fix $v$ by Proposition~\ref{local} and \eqref{choicev}. When $A$ is empty, Proposition~\ref{recur} with $U=\omega^q$, $i=\lf{vn}$ already gives exponential decay of $J_n(\omega^r)$ for any $0<c_*<v$ and sufficiently small fixed $\beta>0$.

Suppose $A\ne\varnothing$. In applying Proposition~\ref{recur} successively to the $r$ factors we have to separate the times sufficiently for Proposition~\ref{endprop} to apply at the end. Fix $\gamma_0,\kappa$ as in these two propositions, before choosing $\beta$ or $c_*$. Suppose for the moment that $i_1<\cdots<i_r\le vn$ are integers satisfying
\begin{equation}\label{timeneed}
 c_* n\le\sigma i_1,\qquad
 i_h\le\gamma_0 i_{h+1},\qquad 2i_h\le\sigma i_{h+1}\quad(h<r).
\end{equation}
Put $J_{n,0}=J_n(\omega^r)$ and, for $1\le h\le r$, set
\[
 J_{n,h}=\max_{j_\mu\in\J_{i_\mu},\ 1\le\mu\le h}
                 J_n(R_{j_1}\cdots R_{j_h}\omega^{r-h}).
\]
Whatever the choice of the $j_\mu$, we have $j_\mu\ge c_*n$, $j_\mu\le\gamma_0i_h$ for $\mu<h$, and $2j_h\le j_{h+1}$ for $h<r$. The first $h-1$ factors are therefore admissible in \eqref{old}, and the last product in \eqref{endmass}. Estimating the sum in \eqref{receq} by $n$ times the largest summand gives, with $b=\sigma/4$,
\begin{equation}\label{scalarrec}
 J_{n,h-1}\le\Cst D^{-b\beta i_h}+CnD^{\beta i_h}J_{n,h},
 \qquad J_{n,r}\le\Cst D^{-\kappa\sigma i_1}.
\end{equation}

To get a bound of order $D^{-b\beta i_h}$ in the first inequality we need $b i_{h+1}>(1+b)i_h$, with room to absorb $n$. Choose an integer $\Lambda$ such that
\[
    \Lambda^{-1}<\gamma_0,\qquad \sigma\Lambda>2,\qquad b\Lambda>1+b .
\]
Set $i_h=\lf{vn\Lambda^{h-r}}$, $c_*=\sigma v\Lambda^{1-r}/2$. Then $i_{h+1}\ge\Lambda i_h$ and \eqref{timeneed} holds for large $n$. There is just one more restriction. In \eqref{scalarrec} the estimate at the last stage involves the smallest of our times. We thus take $\beta>0$ in the common range of the propositions so small that
\[
                  2(1+b)\beta\Lambda^{r-1}<\kappa\sigma .
\]

Now $J_{n,h-1}\le\Cst D^{-b\beta i_h}$ follows by descending induction. For $h=r$ we have $i_r\le2\Lambda^{r-1}i_1$ and consequently $\kappa\sigma i_1-(1+b)\beta i_r\ge cn$ for some $c>0$. At every subsequent step we have
\[
 b\beta i_{h+1}-(1+b)\beta i_h
 \ge(b\Lambda-1-b)\beta i_h\ge c'n .
\]
This absorbs the factor $n$ in \eqref{scalarrec}. Taking $h=1$ gives $J_n(\omega^r)\le\Cst e^{-cn}$ with a possibly smaller $c>0$.

Thus in either case \eqref{error} gives the $C^2$ estimate for $F$, since $J_n(\omega^r)=\|K_{n,n}\|$. Only the rates for the finitely many $F|_H$ enter from the induction hypothesis, so $c$ depends only on $f$ and $p$.

To finish, write $N=an+s$, $0\le s<a$, and apply the result for $F$ to $Z_s=(f^s)^*Z$. Since $f$ is finite and permutes $\mathscr H_f$, the closed family with fibers $(f^s)^{-1}Y_t$ still has the required intersection property. Also $\deg Z_s=d^{ps}\deg Z$, so the normalized pullback of $Z_s$ by $F_n$ is that of $Z$ by $f^N$. By \eqref{green} the Green current is unchanged on passing to $F$. Absorbing the finitely many factors $e^{cs/a}$ in the constant gives \eqref{Bgoal} for $\alpha=2$ with $\dstar=e^{c/a}$. The conclusion follows from \eqref{interp}.\qed

\section{Localization near totally invariant subspaces}\label{compression}
Fix a member $H$ of $\mathscr H_+$, of codimension $c$. There is a slight difficulty in using the induction hypothesis for $Z\cdot H$ in Proposition~\ref{local}. It is the image of $\supp R$ by $F_l$ that lies close to $H$, and even this image may very well be disjoint from $H$.

We project onto $H$ at time $l$, deforming the projection at $t=0$ to the identity at $t=1$. Regularizing and averaging over projections gives a nonnegative function $u(t)$. Induction controls $u(0)$ and we seek a bound on $u(1)$, which tends to $D^lJ_n(R)$. Writing $\M_\delta$ for the mean over $|t-1|<\delta$, we shall prove
\[
 \begin{aligned}
  \M_\delta u&\le C(1+|\log\delta|)\big(u(0)+\Cst\rho^{\alpha_0}\big),\\
  u(1)&\le \M_\delta u+CB_lD^l\delta^{\gamma_l}.
 \end{aligned}
\]
Here $\rho$ measures the variation of the projections. The first inequality comes from a majorant for $\ddc u$ and the second from a minorant (see \eqref{umean} and \eqref{recover}). Notice the logarithm in the first one. We can afford to take $\delta$ very small, as we must do in the second inequality on account of the size of $B_l$ and the smallness of the H\"older exponent $\gamma_l$.

\subsection{Regularization and proper restriction}\label{regular}
It is convenient to do the regularization once, before taking any inverse images. This dispenses with the question whether $K_{m,m}$ itself has a restriction to $H$. In fact only the limit of the $\ddc$ of the restrictions and a bound on their masses will enter the proof.

We make one preliminary choice in the definition of $K_{0,0}$. Given $t\in I$, a general $(p-1)$-plane of $H$ misses $Y_t$, since $\dim(Y_t\cap H)+(p-1)<\dim H$. Its integration current, smoothed by automorphisms of $H$ sufficiently close to the identity, gives a strongly positive closed $(r-c,r-c)$ form $R_H$ of mass one with $\supp R_H\cap Y_t=\varnothing$. The disjointness persists for nearby parameters by closedness of $\Y$. Thus for the finitely many $H$ under consideration a finite covering of $I$ suffices. The distances in question being bounded away from zero, we can choose the ball of matrices in \eqref{Kdef} so small that even $\supp K_{0,0}$ misses $\supp R_H$ for the corresponding choice of $R_H$.

We start with the identity $\ddc K_{0,0}=S(Z)-[Z]/\deg Z$. Regularizing all three currents with the same kernel \cite[Sections~2.1 and~2.5]{DSsuper} at $\theta=\epsilon>0$ gives $\ddc K_{0,0}^\epsilon=S^\epsilon-Q_0^\epsilon$. For $m\ge0$ write
\[
 (K_{m,m}^\epsilon,P_{m,m}^{+,\epsilon},Q_m^\epsilon)
 :=D^{-pm}F_m^*(K_{0,0}^\epsilon,S^\epsilon,Q_0^\epsilon).
\]
These forms are smooth and strongly positive. With the density of Section~\ref{scheme} fixed, the forms $S^\epsilon$ are uniformly bounded for $Z$ in the family $\Y$. We may therefore take $C_\diamond$ independent of $Z$ and $\epsilon$ such that $C_\diamond\omega^p-S^\epsilon$ is strongly positive. Pulling back gives
\begin{equation}\label{curvature}
 \ddc K_{m,m}^\epsilon=C_\diamond\Omega_m^p-N_m^\epsilon,\qquad
 N_m^\epsilon=C_\diamond\Omega_m^p-P_{m,m}^{+,\epsilon}+Q_m^\epsilon\ge0 .
\end{equation}
The two closed forms on the right have the same mass $C_\diamond$.

As $\epsilon$ tends to zero, $S^\epsilon$ tends to $S(Z)$ in $C^\infty$. For the other term we shall use the following weak limits, with $m$ fixed.
\begin{equation}\label{graphlimit}
 Q_m^\epsilon\longrightarrow Q_m,\qquad
 Q_m^\epsilon|_H\longrightarrow
 \frac{(F_m|_H)^*[Z\cdot H]}{D^{pm}\deg Z}.
\end{equation}
Let us justify the second limit, first for $m=0$. In this assertion the mode of convergence of the regularizations matters. We have Hartogs convergence to $[Z]/\deg Z$ by \cite[Proposition~3.1.6 and Remarks~3.2.4]{DSsuper}. Moreover $[H]\wedge[Z]=[Z\cdot H]$, the intersection being proper \cite[Corollary~4.3.7]{DSsuper}. Keeping $[H]$ fixed and applying \cite[Proposition~4.2.6]{DSsuper} to each component gives
\[
             [H]\wedge Q_0^\epsilon\ \longrightarrow\
                           [Z\cdot H]/\deg Z .
\]
Any smooth test form on $H$ extends smoothly to $\PP^k$, so this is precisely the required weak convergence on $H$.

For $\epsilon>0$ we have $(F_m^*Q_0^\epsilon)|_H=(F_m|_H)^*(Q_0^\epsilon|_H)$. Apply the continuity theorem for finite maps \cite[Theorem~1.1]{DSpull} on $\PP^k$ and on $H$ to get \eqref{graphlimit}. The multiplicities are those of Lemma~\ref{trace}, even over branch values.

\subsection{Induction on the target dimension}
On $H$ the codimension is still $p$, whereas the dimension of the cycle has dropped from $q$ to $q-c$. Thus the exponent $r$ in the mass integral has to be replaced by $r-c$.
\begin{lem}\label{indH}
Let $\iota_H$ be the inclusion of $H\in\mathscr H_+$, $\omega_H=\iota_H^*\omega$ and $\Omega_{m,H}=\iota_H^*\Omega_m$. There is $b_0>0$ independent of $\Y$ and the degree bound such that
\begin{equation}\label{Hlimit}
 a_m(H):=\limsup_{\epsilon\to0}\int_H\iota_H^*K_{m,m}^\epsilon\,\omega_H^{r-c}
                                    \le C_{\mathcal Y}e^{-b_0m}.
\end{equation}
\end{lem}
\begin{proof}
We use Lemma~\ref{decay} on $H$, with $s=r-c$. In taking upper limits we keep $m$ and $Z$ fixed. The resulting bounds will be uniform in $Z$.

To estimate $a_0(H)$, take a smooth form $U_H$ such that $\ddc U_H=\omega_H^{r-c}-R_H$. By the choice of $R_H$ in Section~\ref{regular}, $\iota_H^*K_{0,0}^\epsilon$ vanishes on $\supp R_H$ for $\epsilon$ small. It follows that
\[
 \int_H K_{0,0}^\epsilon|_H\,\omega_H^{r-c}
 =\int_H (S^\epsilon-Q_0^\epsilon)|_H\,U_H\le\Cst
\]
since both $S^\epsilon|_H$ and $Q_0^\epsilon|_H$ have mass one and we need only finitely many $U_H$.

Let us check the normalization in Lemma~\ref{decay}. As $F\iota_H=\iota_H(F|_H)$, we have
\[
 (F|_H)^*\mathcal O_H(1)\simeq\iota_H^*F^*\mathcal O_{\PP^k}(1)
                  \simeq\mathcal O_H(D).
\]
In particular the algebraic and topological degrees of $F|_H$ are $D$ and $D^{k-c}$, respectively. Restricting $K_{m,m}^\epsilon=D^{-p}F^*K_{m-1,m-1}^\epsilon$ to $H$, we get for $m\ge1$
\[
 \int_H\iota_H^*K_{m,m}^\epsilon\,\Omega_{1,H}^{r-c}
 =D^{k-c-p-(r-c)}\|\iota_H^*K_{m-1,m-1}^\epsilon\|
 =D^{-1}\|\iota_H^*K_{m-1,m-1}^\epsilon\|.
\]
It remains to estimate the term involving $\ddc$ in \eqref{massrec}. By \eqref{graphlimit}, for fixed $m$,
\[
 \ddc(\iota_H^*K_{m,m}^\epsilon)\ \longrightarrow\
 D^{-pm}(F_m|_H)^*
       \left(S(Z)|_H-\frac{[Z\cdot H]}{\deg Z}\right).
\]
The two currents in parentheses have mass one on $H$. For the first we can use \eqref{greenrate}, and for the second we can use induction since $\dim(Z\cdot H)=q-c<q$. Their normalized pullbacks tend to the same current $T_{F|_H}^p$, with error $O_{\Y}(e^{-c_Hm})$ in the $C^2$ dual norm. Thus the last assertion of Lemma~\ref{decay} gives \eqref{Hlimit} for any $0<b_0<\min\{\log D,\min_H c_H\}$.
\end{proof}

For later use we show that, for any smooth closed $(r,r)$ form $R$,
\begin{equation}\label{closedlimit}
              \lim_{\epsilon\to0}\p{K_{m,m}^\epsilon}R=\p{K_{m,m}}R .
\end{equation}
To see this, write $R=c_R\Omega_m^r+\ddc U_R$. For the first summand, apart from the factor $c_R$, the pairing on the left is $D^{-m}\|K_{0,0}^\epsilon\|$ by change of variables, and that on the right is $D^{-m}\|K_{0,0}\|$ by \eqref{diskmass}. For the second summand, integrate by parts and use \eqref{graphlimit}.

Take now $R,l$ as in Proposition~\ref{local} and let $m=n-l$. The current $\mathscr R_l=D^{(1-p)l}(F_l)_*R$ is strongly positive closed of mass one. As the regularization is made at time zero, we have $F_l^*K_{m,m}^\epsilon=D^{pl}K_{n,n}^\epsilon$. Consequently
\begin{equation}\label{pushlimit}
 \p{K_{m,m}^\epsilon}{\mathscr R_l}=D^l\p{K_{n,n}^\epsilon}R
                                \longrightarrow D^l J_n(R).
\end{equation}
Notice that $\mathscr R_l$ may be singular. In \eqref{pushlimit} we have used \eqref{closedlimit} only with the smooth form $R$.

\subsection{A supermean estimate by deformation}\label{supermean}
Use the coordinates of \eqref{normal}, in which $H$ is given by $w=0$, and put $s=k-c$, $m=n-l$. The simplest deformation to try is $[z:w]\mapsto[z:tw]$. At $t=0$ this would leave us with a pairing on $H$ for which mass bounds alone do not suffice. We introduce a small variation of the projection which disappears at $t=1$. For $|t|<3$ put
\[
 a_{t,B}[z:w]=[(I+(1-t)B)z:tw],\qquad
       u(t)=\av_B\p{a_{t,B}^*K_{m,m}^\epsilon}{\mathscr R_l}.
\]
Here $B$ runs through the $(s+1)\times(s+1)$ matrices with a smooth probability density obtained by dilation to radius $\rho=e^{-\kappa_1 n}$. We choose $\kappa_1>0$ at the end of the proof. By \eqref{suppR}, $\|w\|\le Ce^{-n^2}\|z\|$ on $\supp\mathscr R_l$, so for large $n$ there is no indeterminacy near this support even at $t=0$. The maps are holomorphic in both variables, with $a_{1,B}=\id$ and $a_{0,B}=\iota_H g_B\pi_H$ for $\pi_H[z:w]=[z]$, $g_B[z]=[(I+B)z]$.

Denote the projections by $\pi_t,\pi_x$ and suppress $\pi_x^*$ in writing $\mathscr R_l$ on the product. In differentiating $u$ we use the identity
\[
 \ddc_t(\pi_t)_*(\Xi\wedge\mathscr R_l)
      =(\pi_t)_*(\ddc_{t,x}\Xi\wedge\mathscr R_l).
\]
It suffices that $\Xi$ be smooth near the support of $\mathscr R_l$. Indeed we may insert a cutoff in $x$, equal to one there and supported in $\{\|w\|<\|z\|\}$. Its derivatives contribute nothing, and the identity follows by closedness and properness of the projection on the support. We understand the same cutoff in applications of Stokes' formula below. For fixed $\epsilon$ all differentiations under the integral in $B$ are justified by local uniform bounds on the derivatives of the smooth pullbacks.

At the center of the disk the projection formula reads
\[
 u(0)=\p{\av_B g_B^*(\iota_H^*K_{m,m}^\epsilon)}{S_H},
 \qquad S_H=(\pi_H)_*\mathscr R_l.
\]
The current $S_H$ is strongly positive closed of bidegree $(r-c,r-c)$ on $H$. To compute its mass, observe that near $\supp\mathscr R_l$
\[
 \pi_H^*\omega_H-\omega=\ddc\log\frac{\|z\|}{\|(z,w)\|}.
\]
Thus $\int_H S_H\omega_H^{p-1}=\int\mathscr R_l\omega^{p-1}=1$. For $p>1$ this follows by \eqref{tel} and Stokes' formula, and for $p=1$ it is immediate.

The averaging in $B$ costs a factor $\rho^{-2s}$. To see this at a given point of $H$, take it to be $[e_0]$ by a unitary change of coordinates. Only the first column $(b_0,b')$ of $B$ occurs in $g_B[e_0]=[1:b'/(1+b_0)]$. Its marginal density is at most $C\rho^{-2(s+1)}$, uniformly in the coordinates. Make the change $b'=(1+b_0)\zeta$ with $b_0$ fixed and then integrate in $b_0$. The Jacobian is bounded and the latter integral supplies a factor $O(\rho^2)$. Since the differentials of the $g_B$ are bounded, the trace inequality now gives, for any smooth strongly positive $(p-1,p-1)$ form $\Xi$ on $H$,
\[
            \av_B g_B^*\Xi\le C\rho^{-2s}
                    \left(\int_H \Xi\omega_H^{r-c}\right)\omega_H^{p-1}.
\]
Apply this to $\iota_H^*K_{m,m}^\epsilon$ and integrate against $S_H$. By Lemma~\ref{indH}, using $s\le k$, we obtain
\begin{equation}\label{u0}
                 \limsup_{\epsilon\to0}u(0)
                            \le\Cst \rho^{-2k}e^{-b_0m}.
\end{equation}

We turn to the upper bound for $\ddc_tu$. In integrating the positive term of \eqref{curvature} along a fiber we may subtract its value with the map frozen at $t=0$. Indeed the latter term has no differential in $t$ and, after multiplication by $\mathscr R_l$, has degree $k+1$ in $x$.

Fix $B$ and write $\Phi(t,x)=a_{t,B}x$, $\Phi_0(t,x)=a_{0,B}x$. Put $\alpha=\Phi^*\Omega_m$ and $\alpha'=\Phi_0^*\Omega_m$. In terms of the linear lifts above and any representative $v_x$ of $x$ we have
\[
 \alpha-\alpha'=\ddc_{t,x} \varphi_B,\qquad
 \varphi_B=\log\frac{\|\widehat a_{t,B}v_x\|}{\|\widehat a_{0,B}v_x\|}
             +g_m(\Phi)-g_m(\Phi_0).
\]
Both the distance between the images and the absolute value of the logarithm are $O(\rho+e^{-n^2})$ on $\supp\mathscr R_l$. Hence $|\varphi_B|\le C\rho^{\alpha_0}$ by \eqref{green}. The primitive suggested by \eqref{tel} is
\[
 b(t)=C_\diamond\av_B(\pi_t)_*
         \left(\varphi_B\sum_{a=0}^{p-1}\alpha^a(\alpha')^{p-1-a}\mathscr R_l\right).
\]
On each fiber the two forms $\alpha,\alpha'$ differ from $\omega$ by $\ddc$ of smooth functions near the support. The computation of $\|S_H\|$ applies verbatim to the mixed integrals, each of which is one. In particular $|b|\le\Cst\rho^{\alpha_0}$, and $b(0)=0$ since $\varphi_B$ vanishes there. On the product we get from \eqref{curvature} and \eqref{tel}
\[
 \ddc_t(u-b)=\av_B(\pi_t)_*
    \left((C_\diamond(\alpha')^p-\Phi^*N_m^\epsilon)\mathscr R_l\right)\le0 .
\]
Here $(\alpha')^p\mathscr R_l=0$ as observed above. Adding $\Cst\rho^{\alpha_0}$ to $u-b$ gives a nonnegative superharmonic function on $|t|<3$.

Green's formula on $|t|<5/2$ for this last function yields, for $0<\delta<1/4$,
\begin{equation}\label{umean}
 \M_\delta u\le C(1+|\log\delta|)(u(0)+\Cst\rho^{\alpha_0}).
\end{equation}
For completeness, let $G$ be the positive Green function of the disk of radius $5/2$. For $|\xi|\le2$, $G(0,\xi)\ge\log(5/4)$, whereas near $1$ we have $G(t,\xi)\le C-\log|t-\xi|$. Upon putting $t=1+\delta\zeta$ and averaging, the latter bound gives $C+|\log\delta|$, uniformly in $\xi$, by local integrability of the logarithm. For $|\xi|>2$ Harnack's inequality gives $\M_\delta G(\cdot,\xi)\le CG(0,\xi)$. The harmonic summand in Green's formula is estimated in the same way.

\subsection{A submean estimate and completion of the proof}\label{submean}
It remains to pass from the mean about $1$ to the value at $1$. For this we look for a continuous function $v_1$ on $|t-1|<1/4$ satisfying
\[
 v_1(1)=0,\qquad |v_1(t)|\le CD^l|t-1|^{\gamma_l},\qquad
 \ddc_t(u+B_lv_1)\ge0 .
\]
The constants $B_l,\gamma_l$ must be independent of the regularization, since the radius in \eqref{recover} will be chosen in terms of them.

\smallskip
\noindent\emph{Domination of the pushforward current.}
The coefficients of $\mathscr R_l$ need not be bounded near the branch values of $F_l$. A useful majorant is furnished by the direct image of the Fubini--Study form. Put
\[
 \Theta=D^{(1-k)l}(F_l)_*\omega,\qquad
          \mathscr A h(y)=D^{-k}\sum_{Fx=y}m_x(F)h(x).
\]
The multiplicity formula gives $(F_l)_*g_l=D^{kl}\mathscr A^l g_l$. Since $(F_l)_*\Omega_l=D^{(k-1)l}\omega$, the pushforward of \eqref{green} reads
\[
           \Theta=\omega+\ddc h_l,\qquad h_l=-D^l\mathscr A^l g_l.
\]
For $0<\alpha\le1$, matching the two fibers in the definition of $\mathscr A$ by \eqref{globalmatch} gives $[\mathscr A h]_{\alpha D^{-k}}\le C^\alpha[h]_\alpha$. The power of $C$ is worth keeping, as $C\ge1$ is the same for all $\alpha$. Iteration gives
\[
 [\mathscr A^l g_l]_{\alpha_0D^{-kl}}
 \le C^{\alpha_0\sum_{j=0}^{l-1}D^{-kj}}[g_l]_{\alpha_0}
 \le C^{\alpha_0/(1-D^{-k})}[g_l]_{\alpha_0}.
\]
Using $\|\mathscr A h\|_\infty\le\|h\|_\infty$ and the uniform $C^{\alpha_0}$ bound for $g_l$, we obtain
\begin{equation}\label{Holder}
      \gamma_l=\alpha_0D^{-kl},\qquad
      \|h_l\|_\infty+[h_l]_{\gamma_l}\le CD^l.
\end{equation}

In particular $\Theta^r$ is well defined on $\PP^k$. Let $M_n=\exp(C_0D^{vn})$. At a regular value, denote the local inverses of $F_l$ by $\phi_a$ and let $T_a=\phi_a^*\omega$. It follows from \eqref{suppR} that
\begin{equation}\label{Bl}
 \mathscr R_l\le M_nD^{(1-p)l}\sum_a T_a^r
       \le B_l\Theta^r,\qquad B_l=M_n D^{k(r-1)l}.
\end{equation}
Indeed, $(\sum_a T_a)^r\ge\sum_a T_a^r$ and $(1-p)+(k-1)r=k(r-1)$. To see that the last inequality in \eqref{Bl} holds everywhere, let $C_l$ be the set of branch values of $F_l$. Then
\[
 \int_{C_l}\mathscr R_l\wedge\omega^{p-1}
   =D^{(1-p)l}\int_{F_l^{-1}(C_l)}R\wedge F_l^*\omega^{p-1}=0 .
\]
Here $F_l^{-1}(C_l)$ is a proper analytic set and the last integrand is smooth. As the trace measure controls all the coefficients of $\mathscr R_l$ \cite[Ch.~III, Proposition~1.14 and Section~1.D]{Dem}, we have $\mathbf 1_{C_l}\mathscr R_l=0$. The assertion follows from the positivity of $\Theta^r$.

\smallskip
\noindent\emph{Construction of the correcting potential.}
We keep $\epsilon>0$ fixed while regularizing $\Theta$ and let $\epsilon$ tend to zero only after combining the two mean inequalities. To construct $v_1$, recall that
\[
 \ddc K_{m,m}^\epsilon=P_{m,m}^{+,\epsilon}-Q_m^\epsilon\ge -Q_m^\epsilon .
\]
To find a potential in the parameter for the contribution of $Q_m^\epsilon$, use the coordinates $(t,y)=(t,ax)$, $a=a_{t,B}$, valid for $|t-1|<1/4$. Then $Q_m^\epsilon$ is fixed in the $y$ variable and we need only compute the variation of $\Theta$ under $a^{-1}$. Write $\Theta_{t,B}=a_*\Theta$ and let
\[
 h_{t,B}(y)=\log\frac{\|\widehat a^{-1}v_y\|}{\|v_y\|}
                      +h_l(a^{-1}y)-h_l(y).
\]
Denoting the second projection in these coordinates by $\pi_y$ and writing $\Psi(t,y)=a_{t,B}^{-1}y$, we obtain from the Fubini--Study formula, on the whole product,
\[
 \Psi^*\Theta-\pi_y^*\Theta=\ddc_{t,y}h_{t,B}.
\]
Accordingly we set
\[
 v_1(t)=\av_B\int_{\PP^k}h_{t,B}\,Q_m^\epsilon
                   \sum_{j=0}^{r-1}\Theta_{t,B}^j\Theta^{r-1-j}.
\]
All the measures occurring here have mass one. In fact $Q_m^\epsilon$ is smooth, strongly positive and closed of mass one, and $p+r-1=k$, whence
\[
       \int_{\PP^k} Q_m^\epsilon\Theta_{t,B}^{j}\Theta^{r-1-j}=1
                  \quad(0\le j<r).
\]
For $t=1$ the integrand vanishes. Moreover $a^{-1}$ moves each point by at most $C|t-1|$ and the logarithm in $h_{t,B}$ admits the same bound in absolute value. Hence \eqref{Holder} gives $|v_1(t)|\le CD^l|t-1|^{\gamma_l}$ with $C$ independent of $\epsilon$ and $\Y$.
It remains to verify continuity and the formula
\begin{equation}\label{productmeasure}
 \ddc_t v_1
   =\av_B(\pi_t)_*\big(\pi_y^*Q_m^\epsilon\wedge(\Psi^*\Theta)^r\big)
   =\av_B(\pi_t)_*\big(\Phi^*Q_m^\epsilon\wedge\pi_x^*\Theta^r\big).
\end{equation}

Suppose first that $\Theta$ is smooth. For fixed $B$ put $\Xi=\Psi^*\Theta$ and $\Xi_0=\pi_y^*\Theta$. By \eqref{tel},
\[
 \ddc_{t,y}\left(h_{t,B}\,\pi_y^*Q_m^\epsilon
     \sum_{j=0}^{r-1}\Xi^j\Xi_0^{r-1-j}\right)
     =\pi_y^*Q_m^\epsilon\wedge(\Xi^r-\Xi_0^r).
\]
The product $\pi_y^*Q_m^\epsilon\wedge\Xi_0^r$ is pulled back from $\PP^k$ and vanishes by degree. On the left, integration in $y$ amounts to restricting $\Xi$ and $\Xi_0$ to the fiber, where they are just $\Theta_{t,B}$ and $\Theta$. Averaging in $B$ proves the first equality of \eqref{productmeasure}.

The change of coordinates $G_B(t,x)=(t,a_{t,B}x)$ gives the second. Indeed $\Psi\circ G_B=\pi_x$, $\pi_y\circ G_B=\Phi$, so that
\[
 G_B^*\big(\pi_y^*Q_m^\epsilon\wedge\Xi^r\big)
   =\Phi^*Q_m^\epsilon\wedge\pi_x^*\Theta^r,
\]
and $\pi_t\circ G_B=\pi_t$.

For arbitrary $\Theta$ as above, smooth it by automorphisms approaching the identity. This gives $\Theta_\nu=\omega+\ddc h^{(\nu)}\ge0$, with $h^{(\nu)}\to h_l$ uniformly by the formula in homogeneous coordinates. For each $B$ the local plurisubharmonic potentials of both pullbacks converge locally uniformly on the product. Their mixed powers thus converge weakly and have locally bounded masses by the Bedford--Taylor theorem \cite{BT}, \cite[Ch.~III, Corollary~3.6]{Dem}. We may consequently multiply by the potential differences, which converge uniformly on compact sets, and by the fixed smooth form $\pi_y^*Q_m^\epsilon$.

There are two points concerning passage to the limit in \eqref{productmeasure}. First, the same argument works on the fibers even if $t_\nu\to t$, since the maps on the fibers then converge smoothly. The integral defining $v_1$ for fixed $B$ is therefore continuous, and the mass-one identities above give a common local bound for these integrals, also before passage to the limit. This proves continuity of $v_1$ and justifies passage to the limit on the left after averaging. Secondly, test the last member of \eqref{productmeasure} against a smooth function of compact support. On this support the coefficients of $\Phi^*Q_m^\epsilon$ are bounded independently of $B$ for fixed $\epsilon$, and $\Theta_\nu^r$ has mass one. We may thus use dominated convergence in $B$ on the right as well. The two expressions on the right are still related by $G_B$.

\smallskip
\noindent\emph{The submean inequality.}
We can now use \eqref{Bl} for $\Theta^r$ itself. Its pullback by $\pi_x$ may be multiplied by the smooth strongly positive form $\Phi^*Q_m^\epsilon$ without changing the direction of the inequality. Recalling $\ddc K_{m,m}^\epsilon\ge-Q_m^\epsilon$, we find by \eqref{productmeasure}
\[
 \ddc_t u\ge -\av_B(\pi_t)_*(\Phi^*Q_m^\epsilon\wedge\pi_x^*\mathscr R_l)
                      \ge -B_l\ddc_t v_1.
\]
Since $v_1(1)=0$, the submean inequality for $u+B_lv_1$ at $1$ gives
\begin{equation}\label{recover}
 u(1)\le\M_\delta u+CB_lD^l\delta^{\gamma_l}.
\end{equation}

\begin{proof}[Conclusion of the proof of Proposition~\ref{local}]
Combine \eqref{umean} and \eqref{recover} before letting $\epsilon$ tend to zero. With $n,l,\delta$ fixed, use \eqref{pushlimit} at $1$ and \eqref{u0} at $0$. This gives
\[
 D^l J_n(R)\le\Cst(1+|\log\delta|)
 \big(e^{2k\kappa_1 n-b_0(n-l)}+e^{-\alpha_0\kappa_1n}\big)
 +CB_l D^l\delta^{\gamma_l}.
\]
Fix $\kappa_1>0$ with $2k\kappa_1<b_0/4$. The expression in parentheses is $O(e^{-b'n})$ for $b'=\min(b_0/2,\alpha_0\kappa_1)$ since $l\le vn<n/4$. To make the last summand small after division by $D^l$ we choose $\delta$ so that $B_l\delta^{\gamma_l}=e^{-n^2}$. For this choice \eqref{Holder} and \eqref{Bl} imply
\[
 1+|\log\delta|=1+\gamma_l^{-1}(\log B_l+n^2)
 \le C(1+C_0)(1+n^2)D^{(k+1)vn}.
\]
It is now enough to take $0<v_0<1/4$ such that $(k+1)v_0\log D<b'/2$. Dividing by $D^l$, we obtain
\[
 J_n(R)\le C_{\Y,C_0}(1+n^2)e^{-b'n/2}+Ce^{-n^2}.
\]
Hence we may take $b_*=b'/4$. The bounded values of $n$ are covered by \eqref{suppR} and \eqref{diskmass}. Neither $v_0$ nor $b_*$ depends on $\Y$ or on the degree bound.
\end{proof}

\section{Replacing one factor of the test form}\label{replace}
We prove Proposition~\ref{recur}. Fix $v$ as in \eqref{choicev} and $c_*n\le i\le vn$. Let $U$ be as in \eqref{old}. In estimating $J_n(U\omega)$ we may, by Lemma~\ref{compare}, replace $K_{n,n}$ by $K_{i,n}$. We can then use the argument for \ta\ as long as $x_j=F_jx$ does not approach $A$ too closely for $j\in\J_i$. As we shall see in Section~\ref{awayA}, what remains is to estimate
\begin{equation}\label{hitset}
 \int_{E_j}K_{i,n}U\omega,\qquad
 E_j=\{x:L_A(x_j)\ge D^{(1-\beta)j}\},\qquad j\in\J_i .
\end{equation}
The factor $\mathbf 1_{E_j}\omega$ in this integral need not be closed, so Lemma~\ref{compare} does not apply to it directly.

\subsection{The construction of two auxiliary closed forms}\label{auxforms}
Assume $A\ne\varnothing$. The inverse image count in Section~\ref{terminal} requires a factor of the form $D^{-j}F_j^*B^{(j)}$. This form vanishes on $\ker\mathrm dF_j$, so at a critical point of $F_j$ it cannot dominate a positive multiple of $\omega$. We shall use two smooth semipositive closed forms of mass one satisfying
\[
 R'_j\ge\eps_2s_j\omega\quad\text{on }E_j,\qquad
 R_j=D^{-j}F_j^*B^{(j)},\qquad s_j=c_0D^{-\beta j}.
\]
Thus we may majorize \eqref{hitset} by $(\eps_2s_j)^{-1}\int K_{i,n}UR'_j$. Our problem is to replace $R'_j$ in the integral by $R_j$, with a small error on the right.

We shall have $R'_j-R_j=\ddc V_j$ with $V_j$ nonnegative. Integrating by parts and using \eqref{longdisk} we get
\begin{equation}\label{partsV}
 \begin{aligned}
 \int K_{i,n}U(R'_j-R_j)
   &=\int V_j\,\ddc K_{i,n}\,U\\
   &=\int V_j(P_{i,n}^+-Q_n)U .
 \end{aligned}
\end{equation}
One might be tempted to omit $-Q_n$ at once, since we seek an upper bound. We shall do so only after excising neighborhoods of the totally invariant subspaces which meet $|Z|$. On these neighborhoods the cancellation in \eqref{partsV} is essential.

Both forms will be obtained from a single logarithm by truncation at different levels. For convenience recall the following regularization of the maximum \cite[Ch.~I, Lemma~5.18]{Dem},
\[
    \mc_\delta(u,v)=v+\int_\R (u-v-\delta t)_+\varphi(t)\,\dd t ,
\]
where $\varphi$ is a smooth even probability density supported in $[-1,1]$. If the integral is denoted by $\chi_\delta(u-v)$, then $\chi_\delta(s)=s_+$ for $|s|\ge\delta$, $0\le\chi_\delta'\le1$ and $0\le\chi_\delta''\le C/\delta$. Differentiating and omitting the nonnegative term containing $\chi_\delta''$ gives, with $\lambda=\chi_\delta'(u-v)$,
\[
 \Omega+\ddc\mc_\delta(u,v)
 \ge \lambda(\Omega+\ddc u)+(1-\lambda)(\Omega+\ddc v).
\]
We record also the homogeneity in all three arguments,
\begin{equation}\label{scale}
            \mc_{t\delta}(tu,tv)=t\mc_\delta(u,v),\qquad t>0.
\end{equation}

Choose homogeneous equations $P_a=0$ for $A$, of a common degree $e_A$, and normalize them so that $\sum_a\|P_a\|^2\le1$ in the Fubini--Study metric. Then
\begin{equation}\label{logA}
 B_A=1-\frac1{2e_A}\log\sum_a\|P_a\|^2
 \qquad\text{satisfies}\qquad \omega-\ddc B_A\ge0 .
\end{equation}
Indeed, in a local frame the metric term cancels $\omega$ and what remains is $1/e_A$ times $\ddc$ of the logarithm of the Euclidean norm of the tuple. The Lipschitz bound on the tuple gives the first inequality below and \eqref{loj} gives the second,
\begin{equation}\label{logcomp}
       c(1+L_A)\le B_A\le C(1+L_A).
\end{equation}
Fix $0<\beta\le\beta_0$ as in Lemma~\ref{volume} and take $0<c_0<1$ so small that $2c_0\le c$. After pullback the first inequality reads, on the set of \eqref{hitset},
\begin{equation}\label{trunclevel}
 u_j=-D^{-j} B_A\circ F_j,\qquad s_j=c_0D^{-\beta j},
 \qquad -u_j\ge2s_j\quad\text{on }E_j .
\end{equation}
A constant level $-s_j$ will give the required pullback, in view of \eqref{scale}. To get a multiple of $\omega$ in the second form we add to the level a small negative multiple of $g_j$, since $-\ddc g_j=\omega-\Omega_j$. Take $M>2+\sup_j\|g_j\|_\infty$, then $\eps_2>0$ so small that $\eps_2(M+\sup_j\|g_j\|_\infty)<1/2$, and put $\rho_j=\eps_2s_j/4$. Define
\begin{align}
 a_j&=\mc_{\rho_j}(u_j,-s_j),&
                     R_j&=\Omega_j+\ddc a_j,\label{pure}\\
 a'_j&=\mc_{\rho_j}(u_j,-\eps_2 s_j(M+g_j)),&
                     R'_j&=\Omega_j+\ddc a'_j.\label{tilt}
\end{align}
The variable level lies between $-s_j/2$ and $-2\eps_2s_j$. Consequently the logarithm drops out of both maxima on a neighborhood of $E_j$, in particular near its poles. This gives smooth closed forms of mass one. They are semipositive by the inequality for the regularized maximum, since $\Omega_j+\ddc u_j=D^{-j}F_j^*(\omega-\ddc B_A)\ge0$ off the poles and the two levels give semipositive forms. More precisely, on $E_j$ one has $R_j=\Omega_j$ and
\begin{equation}\label{domarea}
 R'_j=(1-\eps_2s_j)\Omega_j+\eps_2s_j\omega\ge\eps_2s_j\omega .
\end{equation}
To see that $R_j$ is a pullback, put
\[
      \widehat a_j=\mc_{D^j\rho_j}(-B_A,-D^j s_j),\qquad
                   B^{(j)}=\omega+\ddc\widehat a_j .
\]
The potential $\widehat a_j$ is constant in a neighborhood of $A$. It follows as above that $B^{(j)}$ is smooth, semipositive and closed of mass one. By \eqref{scale},
\begin{equation}\label{purepull}
       a_j=D^{-j}\widehat a_j\circ F_j,\qquad R_j=D^{-j}F_j^*B^{(j)} .
\end{equation}

It remains to locate the support of $V_j=a'_j-a_j$. As the second entry increases by at most $s_j$, we have $0\le V_j\le s_j$. For some $c_1>0$ and all sufficiently large $j$ we have
\begin{equation}\label{V}
   \supp V_j\subseteq\{x:L_A(x_j)\ge c_1D^{(1-\beta)j}\}.
\end{equation}
In fact, if $-u_j<\eps_2s_j$, both maxima agree with $u_j$. Hence $B_A(x_j)\ge\eps_2 c_0D^{(1-\beta)j}$ on $\supp V_j$, which proves \eqref{V} by \eqref{logcomp}.

We record also a bound for $a_j$ itself, to be used in Section~\ref{terminal}. By convexity $a_j\ge\max(u_j,-s_j)$, while in the transition region $a_j\le-s_j+2\rho_j\le0$. Hence
\begin{equation}\label{amin}
              0\le-a_j\le\min(s_j,D^{-j}B_A(x_j)).
\end{equation}
Finally, there is a fixed constant $C$ with
\begin{equation}\label{der}
 \|R_j\|_\infty+\|R'_j\|_\infty+\|g_j+a_j\|_{C^2}
          +\|g_j+a'_j\|_{C^2}\le \exp(CD^j).
\end{equation}
Only the region $B_A(x_j)\le CD^j$ matters in differentiating the logarithm. There its argument in \eqref{logA} is bounded below by $\exp(-CD^j)$. The derivatives of $F_j$ up to order two cost at most $C^{j+1}$ and the second derivatives of the regularized maximum at most $C/s_j$, proving \eqref{der} uniformly for small $\beta$. The potentials $g_j+a_j$ and $g_j+a'_j$ themselves are uniformly bounded, by \eqref{green}, \eqref{amin} and $0\le V_j\le s_j$.

\subsection{Inverse-image matching away from \texorpdfstring{$A$}{A}}\label{awayA}
Consider the complement of the union of the $E_j$, $j\in\J_i$. We agree that $E_j=\varnothing$ and $U=\omega^q$ if $A=\varnothing$. In the other case $U$ is given by \eqref{old}. In either case, by \eqref{der} and the restriction $t_\mu\le\gamma_0 i$,
\begin{equation}\label{density}
                  U\le C\exp(C_2D^{\gamma_0 i})\omega^q .
\end{equation}
How large $\gamma_0$ may be depends on the radius we can obtain in Proposition~\ref{tube}.

\begin{lem}\label{hit}
There exist $\beta_1,\gamma_0>0$ such that for every $0<\beta\le\beta_1$ and every $c_*>0$ the following holds for all sufficiently large $n$. If $c_*n\le i\le vn$ and $U$ is as above, then
\begin{equation}\label{hiteq}
       \int K_{i,n} U\omega\le \Cst D^{-\beta\sigma i/4}
               +\sum_{j\in\J_i}\int_{E_j}K_{i,n} U\omega .
\end{equation}
The lower bound on $n$ may depend on $\beta$ and $c_*$.
\end{lem}
\begin{proof}
By \eqref{sigma} we have $\Delta_\sigma:=(1-a_*)(1-\sigma)-(k-1)\sigma>0$. Choose $0<\beta_1\le\beta_0$ with $\beta_1\sigma/4<\Delta_\sigma/4$, put $\chi=\Delta_\sigma/2$ and fix $0<\gamma_0<\chi/2$.
Let $\lambda_0=\beta\sigma/4$, $t=D^{(1-\lambda_0)i}$ and
\[
       W=F_{n-i}^*Z,\qquad V=F_n^{-1}|Z|,\qquad
                   E=\bigcup_{j\in\J_i}E_j.
\]
The hypothesis of Proposition~\ref{tube} to be checked is the implication
\[
 x\notin E,\quad \dist(x_i,|W|)\le C_0e^{-t}
       \quad\Longrightarrow\quad \dist(x,V)\le\rho:=\exp(-D^{\chi i}).
\]
Fix $x$ satisfying the two conditions on the left. Starting with a nearest point $y_i$ of $|W|$ to $x_i$, we shall choose its successive inverse images $y_{j-1}\in F^{-1}y_j$.

Write $l_j=-\log\dist(x_j,y_j)$. We may suppose $l_j<\infty$, for in case of coincidence we need only follow the given orbit back to $x$.

Put $j_0=\lc{\sigma i}-1$. Down to time $j_0$ the natural unit in which to measure $l_j$ is $M_j=t\delta^{-(i-j)}$, in view of the exponent in \eqref{match}. For $j>j_0$ we have $L_A(x_j)<D^{(1-\beta)j}$, whereas
\[
 \frac{M_j}{D^{(1-\beta)j}}
 =D^{(1-a_*)(i-j)+\beta j-\lambda_0 i}\ge D^{3\lambda_0 i}.
\]
Hence $l_j\ge M_j/2$ implies $l_j>L_A(x_j)+\log 2$ for large $i$. We may then use \eqref{match} to choose $y_{j-1}$ with
\[
 \frac{l_{j-1}}{M_{j-1}}\ge\frac{l_j}{M_j}-CD^{-3\lambda_0 i}.
\]
For fixed $\beta>0$ we have $l_i/M_i\ge1-o(1)$ and $iD^{-3\lambda_0 i}=o(1)$. Hence by descending induction $l_j\ge M_j/2$ down to $j=j_0$.

For the first $j_0$ iterates of $x$ we have no information on the distance to $A$. The global estimate \eqref{globalmatch} still gives $l_{j-1}\ge D^{-k}l_j-C$. Iterating it we find
\[
 l_0\ge\tfrac12 D^{(1-a_*)(i-j_0)-(k-1)j_0-\lambda_0 i}-C
       \ge D^{\chi i}
\]
for $i$ large. Indeed $j_0<\sigma i$, so the exponent in the first bound is at least $(\Delta_\sigma-\lambda_0)i>3\Delta_\sigma i/4$. This proves the implication since $F_i y_0=y_i\in|W|$ and $F_i^{-1}|W|=V$.

We have verified \eqref{tubecondition}. Apply Proposition~\ref{tube} to $K_i(W)=K_{i,n}$ with $R=U\omega$. Using \eqref{density} and bounding the degree of the reduced set $V$ by $D^{pn}\deg Z$, we find
\begin{align*}
  \int K_{i,n} U\omega
  &\le rD^{-\lambda_0 i}
     +\Cst\exp(C_2D^{\gamma_0 i})D^{pn}\rho^2(1+|\log\rho|)\\
  &\hspace{2em}+\sum_{j\in\J_i}\int_{E_j}K_{i,n} U\omega .
\end{align*}
The logarithm of the middle term is at most $-D^{\chi i}$ for large $n$, since $i\ge c_*n$ and $\gamma_0<\chi/2$. This gives \eqref{hiteq}.
\end{proof}

\subsection{Localized test forms and truncation of potentials}\label{localforms}
Assume henceforth in this subsection that $A\ne\varnothing$. Near $\E$ we need an estimate for the difference in \eqref{partsV}. We give it for a pair of potentials, since the same question arises in Section~\ref{terminal} with the sign reversed.

Consider smooth semipositive $(1,1)$ forms $B=\omega+\ddc h$ satisfying
\begin{equation}\label{class}
     \|h\|_\infty\le M_0,\qquad
             \|h\|_{C^2}+\|B\|_\infty\le\exp(CD^{vn}).
\end{equation}
The constants here may be enlarged a fixed number of times independently of $n$. Taking a fixed power of the second bound or multiplying it by $e^{Cn}$ only changes $C$. By \eqref{der} and the potential bounds, $R_j,R'_j$ satisfy \eqref{class} for $j\le vn$. So does $\Omega_n$, since the first two derivatives of $F_n$ grow at most exponentially.

\smallskip
\noindent\emph{A closed test form supported near $H$.}
For $H\in\mathscr H_f$, put $D_{j,H}=\{x:L_H(x_j)\ge H_j\}$, where $H_j$ is given in \eqref{thresholds}. We first deduce from Proposition~\ref{local} a local estimate for products of forms satisfying \eqref{class}.
\begin{lem}\label{mixed}
Fix $c_*>0$ and $c_*n\le j\le vn$. Take either $j\le i\le vn$ or $i=n$. Let $B_1,\ldots,B_r$ satisfy \eqref{class}. For $H\in\mathscr H_+$ we have
\begin{equation}\label{localmass}
        \int_{D_{j,H}}K_{i,n} B_1\cdots B_r
                 \le\Cst \tau_j^{-r}(e^{-b_*n}+D^{-i}).
\end{equation}
For $i=n$ omit the term $D^{-i}$. The estimate persists with $H_j$ replaced in the set by $H_j/N$ for any fixed $N\ge1$, with a constant depending on $N$.
\end{lem}
\begin{proof}
We seek a test form for Proposition~\ref{local}, with $l=j$, which on $D_{j,H}$ majorizes a small multiple of $B_1\cdots B_r$. To localize its support we use the projection in the normal directions to $H$.

Indeed, put $\bar B=r^{-1}\sum_{a=1}^r B_a=\omega+\ddc h$. Then $\bar B^r\ge (r!/r^r)B_1\cdots B_r$, while on $\PP^k\setminus H$ we have by \eqref{normal}
\[
 \omega-\ddc L_H=\pi^*\omega_{\PP^{c-1}},\qquad
 \pi[z:w]=[w],\qquad (\omega-\ddc L_H)^r=0
\]
since $c-1<r$. We can therefore make the $r$th power vanish wherever we keep the potential of the projection. To interpolate between the two potentials put
\[
 u=-D^{-j}L_H\circ F_j,\quad w_j=\eps_0\tau_j(h-g_j-M),\quad
 R=\left(\Omega_j+\ddc\mc_{\eps_1\tau_j}(u,w_j)\right)^r .
\]
Choose $M$ so that $1\le M+g_j-h\le C_1$ and take $\eps_0\in(0,1)$ with $\eps_0C_1\le1/4$. For $\eps_1=\eps_0/4$ we then have $-\tau_j/4\le w_j\le-4\eps_1\tau_j$.

In a neighborhood of $F_j^{-1}H$ only $w_j$ enters the maximum, giving $(1-\eps_0\tau_j)\Omega_j+\eps_0\tau_j\bar B$ in parentheses. Where only $u$ enters, we get $D^{-j}F_j^*(\omega-\ddc L_H)$ and its $r$th power is zero. As in Section~\ref{auxforms}, $R$ is smooth, strongly positive and closed of mass one. We have proved that
\[
   \supp R\subset\{u\le w_j+\eps_1\tau_j\}
                        \subset\{L_H(x_j)\ge3\eps_1 H_j\}.
\]
The last set has image under $F_j$ within distance $e^{-n^2}$ of $H$ for large $n$, since $j\ge c_*n$. As for the second condition in \eqref{suppR}, the derivatives of $u$ occur only where $u\ge w_j-\eps_1\tau_j$ and hence $\dist(x_j,H)\ge\exp(-CD^j)$. The first two derivatives of $F_j$ are bounded by $C^{j+1}$ and the second derivatives of the regularized maximum by $C/\tau_j$. Together with \eqref{class} these bounds give $R\le\exp(C'D^{vn})\omega^r$, as required.

On $D_{j,H}$, on the contrary, $u\le-\tau_j$ and consequently
\[
       R\ge(\eps_0\tau_j)^r\bar B^r
                  \ge(\eps_0\tau_j)^r\frac{r!}{r^r}B_1\cdots B_r .
\]
Pair with $K_{i,n}$ and extend the integral of $K_{i,n}R$ to $\PP^k$. For $i=n$ this integral is bounded by $\Cst e^{-b_*n}$ by Proposition~\ref{local}, and for $i<n$ we incur the additional error $\Cst D^{-i}$ by Lemma~\ref{compare}. This proves \eqref{localmass}. For the last assertion carry out the construction with $\tau_j/N$ in place of $\tau_j$. The loss in the last display is a factor $N^r$.
\end{proof}

\smallskip
\noindent\emph{Truncation of a difference of potentials.}
In cutting off a difference $V=v_1-v_2$ near the subspaces in $\mathscr H_+$ one encounters the first derivatives of $V$ after integration by parts. We avoid estimating them by truncating $v_1$ and $v_2$ at the same level and then subtracting.
\begin{lem}\label{signed}
Let $U$ be a product of $q$ forms satisfying \eqref{class}, with $U=1$ if $q=0$. Suppose $V=v_1-v_2\ge0$ and both $B_s=\omega+\ddc v_s$ satisfy \eqref{class} with the indicated potentials. Under the time restrictions of Lemma~\ref{mixed} there is a smooth $0\le\widehat V\le V$, zero whenever $L_H(x_j)\ge2H_j$ for some $H\in\mathscr H_+$, such that
\begin{equation}\label{signedeq}
 \left|\int (V-\widehat V)\,\ddc K_{i,n}\,U\right|
       \le C_{\mathcal Y}\tau_j^{-(r+1)}(e^{-b_*n}+D^{-i}).
\end{equation}
For $i=n$ again omit $D^{-i}$.
\end{lem}
\begin{proof}
Put $N=\#\mathscr H_+$. If $N=0$ take $\widehat V=V$. Otherwise define
\[
  T_j=\sum_{H\in\mathscr H_+}\frac{L_H(x_j)}{H_j},\qquad
  \widehat v_s=\mc_1\big(v_s+C_0(3/2-T_j),0\big),\qquad
  \widehat V=\widehat v_1-\widehat v_2 ,
\]
where $C_0>2(M_0+1)$. For $T_j\le1$ the two maxima return their first arguments, so the term containing $T_j$ cancels out in the difference. For $T_j\ge2$ both vanish identically, which also accounts for smoothness at the poles. Monotonicity and the Lipschitz bound one in the first argument give $0\le\widehat V\le V$. In particular $\ddc(V-\widehat V)$ is supported where $T_j\ge1$, hence where $L_H(x_j)\ge H_j/N$ for at least one $H$.

To see what is lost by truncation, recall that $\ddc(L_H\circ F_j)\le D^j\Omega_j$ off the poles by the projection formula above. Division by $H_j$ replaces the coefficient $D^j$ by $1/\tau_j$. Thus if $a=C_0N/\tau_j$, the $\ddc$ of either entry in the maximum is bounded below by $-\omega-a\Omega_j$. It follows that
\[
             \widehat B_s=
           \frac{\omega+a\Omega_j+\ddc\widehat v_s}{1+a}\ge0 .
\]
A uniformly bounded potential of $\widehat B_s$ is $(ag_j+\widehat v_s)/(1+a)$. In differentiating $T_j$ we may restrict ourselves to $T_j\le2$, where $L_H(x_j)\le2H_j$ for every $H\in\mathscr H_+$. The derivative estimate in the proof of Lemma~\ref{mixed} applies here as well, giving \eqref{class} for $\widehat B_s$. Now
\[
 \ddc(V-\widehat V)=B_1-B_2-(1+a)(\widehat B_1-\widehat B_2).
\]
Integrating by parts, we have to pair the left hand side with $K_{i,n}U$. First restrict to the union of the sets $\{L_H(x_j)\ge H_j/N\}$ by the support property just proved. We can now estimate each of the four terms on the right separately by Lemma~\ref{mixed}. Since $1+a\le C/\tau_j$, we obtain \eqref{signedeq}.
\end{proof}

\smallskip
\noindent\emph{Subspaces disjoint from the target.}
When $H\in\mathscr H_-$, the two terms in $\ddc K_{i,n}=P_{i,n}^+-Q_n$ can be treated separately. Indeed, if $x\in\supp Q_n$, then $x_n\in|Z|$ stays a fixed distance from $H$. For all $0\le j\le n$ we have
\begin{equation}\label{misssupport}
                         L_H(x_j)\le\Cst+Cn
\end{equation}
since $F(H)=H$ and $\Lip(F_{n-j})\le C^{n-j}$. We claim also that for any smooth strongly positive closed $(q,q)$ form $U$ of mass one,
\begin{equation}\label{missP}
             \int_{D_{j,H}}P_{i,n}^+U\le C e^{-cH_j},
                           \qquad c_*n\le j\le i\le vn.
\end{equation}
In fact, $P_{i,n}^+\le C\Omega_i^p$, and $F_i(D_{j,H})$ lies in the $s$-neighborhood of $H$ for $s=C^i e^{-H_j}$. The current $D^{-pi}(F_i)_*U$ has dimension $p$ and mass one. By Lelong monotonicity \cite[Ch.~III, (5.8)]{Dem} its trace mass on a ball of radius $2s$ is bounded by $Cs^{2p}$. Covering $H$ by $O(s^{-2\dim H})$ balls of radius $s$, we obtain the bound $Cs^{2(p-\dim H)}$, which gives \eqref{missP} since $\dim H<p$.

\subsection{Comparison of the auxiliary forms}\label{auxcompare}
We can now estimate the right hand side of \eqref{partsV}.
\begin{lem}\label{trade}
Suppose $A\ne\varnothing$ and decrease $\gamma_0$ so that $\gamma_0<\sigma\nu/2$, with $\nu$ as in Lemma~\ref{volume}. For $U$ as in \eqref{old} and $j\in\J_i$,
\begin{equation}\label{tradeeq}
             \int K_{i,n} U R'_j\le\int K_{i,n} U R_j+\Cst D^{-i/2}.
\end{equation}
\end{lem}
\begin{proof}
In \eqref{partsV} take $v_1=g_j+a'_j$ and $v_2=g_j+a_j$, so $v_1-v_2=V_j$. Lemma~\ref{signed} applies with $\sigma c_*$ in place of $c_*$ since $j\in\J_i$. By \eqref{choicev} and \eqref{thresholds} the error in substituting $\widehat V_j$ for $V_j$ is at most
\[
        \Cst D^{(r+1)\eta j}(e^{-b_* n}+D^{-i})
              \le \Cst D^{i/20}(D^{-2i}+D^{-i})
              \le 2\Cst D^{-i/2}.
\]
We may now omit the term $-\widehat V_j Q_nU$. Over $\bigcup_{H\in\mathscr H_-}D_{j,H}$ we get at most $Ce^{-cH_j}$ from $\widehat V_j P_{i,n}^+U$ by \eqref{missP} and $\widehat V_j\le1$. At all remaining points where $\widehat V_j>0$, \eqref{V} and Lemma~\ref{signed} give
\[
          L_A(x_j)\ge c_1D^{(1-\beta)j},\qquad L_\E(x_j)\le2H_j .
\]
By Lemma~\ref{volume} this set has volume at most $\exp(-D^{\nu j})$. Recalling \eqref{density} and $P_{i,n}^+\le C^i\omega^p$, we are left with the bound
\[
                     C^i\exp(C_2D^{\gamma_0 i}-D^{\nu j}),
\]
which is $o(D^{-i/2})$ since $\nu j\ge\nu\sigma i>2\gamma_0 i$.
\end{proof}

\subsection{Proof of Proposition~\ref{recur}}\label{proofrecur}
For $A=\varnothing$ the assertion follows from \eqref{compareeq} and \eqref{hiteq} with $U=\omega^q$. Otherwise take $\gamma_0$ as in Lemma~\ref{hit}, decreased if necessary as in Lemma~\ref{trade}. This choice is independent of $\beta$ and $c_*$.

In view of Lemmas~\ref{compare} and~\ref{hit} we need only estimate \eqref{hitset}. This is where we use both auxiliary forms. By \eqref{domarea}, Lemma~\ref{trade} and finally Lemma~\ref{compare} applied to the closed form $UR_j$,
\begin{align*}
 \int_{E_j}K_{i,n} U\omega
 &\le(\eps_2 s_j)^{-1}\int K_{i,n} U R'_j\\
 &\le(\eps_2 s_j)^{-1}\left(\int K_{i,n} U R_j+\Cst D^{-i/2}\right)\\
 &\le C D^{\beta i}\left(J_n(UR_j)+\Cst(D^{-i}+D^{-i/2})\right).
\end{align*}
For $\beta<1/8$ the sum of the additional errors is at most $\Cst(1+i)D^{(\beta-1/2)i}$, which is absorbed by the first term in \eqref{receq}.\qed

\section{Inverse-image counting}\label{terminal}
If all the $R_{j_h}$ in Proposition~\ref{endprop} were replaced by $\Omega_n$, the assertion would follow at once from $J_n(\Omega_n^r)=D^{-n}\|K_{0,0}\|$ by \eqref{diskmass}. We make this replacement successively, starting with $R_{j_1}$. The reason for the order will appear in \eqref{prob}.
\subsection{The common pullback}\label{commonpull}
Let $A\ne\varnothing$ and put $j_{r+1}=n$. Suppose the first $h-1$ factors have been replaced. Write $j=j_h$, $j'=j_{h+1}$ and let
\begin{equation}\label{Uend}
          U=\Omega_n^{h-1}\prod_{a>h} R_{j_a},\qquad \mu=Q_n U .
\end{equation}
Our purpose is to estimate $J_n(R_jU)$ in terms of $J_n(\Omega_n U)$. Since $R_j=\Omega_j+\ddc a_j$, it follows from \eqref{longdisk} that
\[
 J_n(R_jU)-J_n(\Omega_jU)=\int(-a_j)(Q_n-P_{n,n}^+)U .
\]
Notice the change of sign as compared with \eqref{partsV}. There $V_j\ge0$ and we had to estimate an integral with respect to $P_{i,n}^+U$. Here $a_j\le0$ and the measure in the positive term is $\mu=Q_nU$. We will again keep the two terms together near $\E$.

The choice of $j$ ensures that all factors of $U$ are normalized pullbacks by the \emph{same} map $F_{j'}$. Indeed, for $a>h$ we have $R_{j_a}=D^{-j'}F_{j'}^*B'$ with $B'=D^{-(j_a-j')}F_{j_a-j'}^*B^{(j_a)}$ by \eqref{purepull}. For $\Omega_n$ take $B'=\Omega_{n-j'}$. Hence $U=D^{-qj'}F_{j'}^*U'$ with $U'$ smooth positive closed of mass one. As $Q_n=D^{-pj'}F_{j'}^*Q_{n-j'}$ and $p+q=k$, we get
\begin{equation}\label{prob}
 \mu=D^{-kj'}F_{j'}^*(Q_{n-j'}U').
\end{equation}
In other words, for every bounded Borel function $\varphi$ we have by Lemma~\ref{trace}
\[
 \int\varphi\,\dd\mu
     =\int D^{-kj'}\!\!\sum_{F_{j'}x=y}m_x(F_{j'})\varphi(x)
                                      \,\dd(Q_{n-j'}U')(y).
\]
One can therefore obtain the measure $\mu$ as follows. Choose $x_{j'}$ with distribution $Q_{n-j'}U'$. Given $x_b$ at any step, choose $x_{b-1}=z$ among the inverse images of $x_b$ with probability $m_z(F)/D^k$. The product formula in the proof of Proposition~\ref{degreebound} shows that $x_0$ has distribution $\mu$. In particular this description applies also when $x_b$ is a branch value.

\subsection{Counting with multiplicities}
We use the argument of Dinh and Sibony \cite[proof of Theorem~1.3]{DSspeed}. The time interval from $j$ to $j'$ has length at least $j$. The following observation will allow us to use this fact.

For $s,t>0$ set $G(s,t)=\{L_\E\le s,\ L_A\ge t\}$. Suppose $t>Ms-\log c$. For each $y\in G(s,t)$ there is, by \eqref{escapeeq}, a point $z\in F^{-1}y$ with $L_A(z)\le Ms-\log c<t$. Thus the conditional probability of leaving $G(s,t)$ at the next inverse step is at least $D^{-k}$. Conditioning successively on $x_{j+m},\ldots,x_{j+1}$ gives, for $0\le m\le j'-j$,
\begin{equation}\label{stay}
 \mu\{x_{j+a}\in G(s,t)\ \text{for }0\le a\le m\}
                         \le (1-D^{-k})^m .
\end{equation}
It suffices now to find $s,t$ as above such that the conditions on $x_j$ in the following lemma imply $x_{j+a}\in G(s,t)$ for $0\le a\le\lf{\ell j}$, where $\ell>0$ is independent of $j$.
\begin{lem}\label{count}
There is $\kappa_0>0$ depending only on $F,A$ and $\eta$ such that
\begin{equation}\label{probability}
       \mu\{L_A(x_j)\ge D^{(1-\eta/2)j},\
                    L_\E(x_j)\le2D^{(1-\eta)j}\}
                                    \le C D^{-\kappa_0 j}.
\end{equation}
\end{lem}
\begin{proof}
Under forward iteration the two logarithms satisfy $1+L_\E(Fx)\le C_0(1+L_\E(x))$ and $L_A(Fx)\ge L_A(x)-C$. The first follows from total invariance and \eqref{loj}, the second from $F(A)\subseteq A$ and the Lipschitz bound for $F$. Take $C_0>1$ and fix $0<\ell<1/2$ with $\ell\log_D C_0<\eta/8$. Put $m_j=\lf{\ell j}$. For large $j$ the conditions in \eqref{probability} imply, for $0\le a\le m_j$,
\begin{equation}\label{twolevels}
 L_\E(x_{j+a})\le D^{(1-3\eta/4)j},\qquad
 L_A(x_{j+a})\ge\tfrac12 D^{(1-\eta/2)j}.
\end{equation}
Indeed, we have $L_\E(x_{j+a})\le3C_0^a D^{(1-\eta)j}$ and $L_A(x_{j+a})\ge L_A(x_j)-Ca$. The claim follows from our choice of $\ell$.

Denote the bounds in \eqref{twolevels} by $s$ and $t$, respectively. Then $t/s=\tfrac12 D^{\eta j/4}$, so $t>Ms-\log c$ for large $j$. As $j+m_j\le j'$, we can apply \eqref{stay} with $m=m_j$. The measure in \eqref{probability} is consequently bounded by
\[
 (1-D^{-k})^{m_j}\le C D^{-\kappa_0 j},
 \qquad \kappa_0=-\ell\log_D(1-D^{-k})>0.\qedhere
\]
\end{proof}

\subsection{Estimate for products of pullback forms}
\begin{proof}[Proof of Proposition~\ref{endprop}]
We return to the integral in Section~\ref{commonpull}. The difference $\Omega_j-\Omega_n=\ddc(g_j-g_n)$ contributes at most $2\|g_j-g_n\|_\infty$, since $P_{n,n}^+U$ and $Q_nU$ both have mass one. Hence by \eqref{green},
\begin{equation}\label{firstout}
 J_n(R_jU)\le J_n(\Omega_n U)+CD^{-j}
                         +\int(-a_j)(Q_n-P_{n,n}^+)U.
\end{equation}
Put $V=-a_j=g_j-(g_j+a_j)$. The forms involved satisfy \eqref{class}, so we can apply Lemma~\ref{signed} with $i=n$. By \eqref{choicev} and \eqref{thresholds}, replacing $V$ by $\widehat V$ costs at most $\Cst D^{(r+1)\eta j}e^{-b_*n}\le\Cst D^{-j/2}$.

As $\widehat V\ge0$, it remains to estimate $\int\widehat V\,\dd\mu$. Suppose $x\in\supp\mu$ and $\widehat V(x)>0$. If $H\in\mathscr H_+$, then $L_H(x_j)<2H_j$ by Lemma~\ref{signed}. If $H\in\mathscr H_-$, the same conclusion follows for $n$ large from \eqref{misssupport}, since $x\in\supp Q_n$. Consequently $L_\E(x_j)\le2H_j$.

On the set where $L_A(x_j)<D^{(1-\eta/2)j}$, \eqref{amin} and \eqref{logcomp} imply $\widehat V\le-a_j\le CD^{-\eta j/2}$. On the remaining set we have $\widehat V\le1$ and Lemma~\ref{count} applies wherever $\widehat V>0$ on $\supp\mu$. We have proved
\[
       J_n(R_jU)\le J_n(\Omega_n U)+\Cst D^{-\kappa j},
                 \qquad \kappa=\min(1/2,\eta/2,\kappa_0).
\]
Summing for $h=1,\ldots,r$ leaves $J_n(\Omega_n^r)=D^{-n}\|K_{0,0}\|$. This proves \eqref{endmass}, also for $q=0$ when $U=1$.
\end{proof}

\section{Reduced inverse images and asymptotic volumes}\label{redproof}
How many of the $d^{kj}$ inverse images of a point $a$ under $f^j$ are distinct? In passing from $f^{-(j-1)}(a)$ to $f^{-j}(a)$ we lose at most $d^k-1$ points for each point of $f^{-j}(a)$ on $\Crit(f)$. Thus it suffices to count the inverse images on a fixed hypersurface.

We use the same argument for $V$ as in \tc. Returning to the original map $f$, put
\[
 W_j=(f^j)^*V,\qquad V_j=(f^{-j}V)_{\rm red},\qquad
 b_j=\frac{\deg V_j}{d^{pj}\deg V}.
\]

\subsection{Degree growth and multiplicities}
\begin{lem}\label{reddegree}
Put $s=\deg V$ and let $\mathcal C=\Crit(f)$ with its reduced structure. There exists $b(V)\in[0,1]$ such that for all $n\ge0$,
\begin{equation}\label{redrate}
  0\le b_n-b(V)\le
  \frac{(d^k-1)\deg\mathcal C}{d-1}\,(q+1)^{p-1}s^{p-2}d^{-n}.
\end{equation}
The limit is zero if and only if $V\subseteq\E$. It is one if and only if no irreducible component of $V$ is contained in the branch locus of any iterate of $f$.
\end{lem}
\begin{proof}
Let $j\ge1$. Reducing the cycle $f^*V_{j-1}$ gives $V_j$, and therefore
\[
       b_{j-1}-b_j=\frac{\deg(f^*V_{j-1}-V_j)}{d^{pj}s}\ge0 .
\]
In particular $b(V):=\lim b_j$ exists and belongs to $[0,1]$. In the numerator it is enough to look at the components contained in $\mathcal C$. Indeed, by Lemma~\ref{trace}, the coefficient of $X$ in $f^*V_{j-1}$ is the local degree at a general point of $X$, hence at most $d^k$ and equal to one if $X\not\subset\mathcal C$. We obtain
\[
       b_{j-1}-b_j\le\frac{d^k-1}{d^{pj}s}
                         \sum_{X\subset\mathcal C}\deg X .
\]

For later use let us estimate the sum for an arbitrary hypersurface $S$ in place of $\mathcal C$. We claim that
\[
       \sum_{X\subset S}\deg X\le(\deg S)\big((q+1)sd^j\big)^{p-1},
\]
the sum extending over the irreducible components of $V_j$ contained in $S$. If $p=1$, these are already components of $S$.

Suppose $p>1$. The equations $T_U R_V=0$ in Lemma~\ref{chowchoice} define $V$ set-theoretically, irrespective of any intersection condition. Composing with a homogeneous lift of $f^j$ gives equations of degree $e=(q+1)sd^j$ defining $V_j$. Starting with $S_0=S$, intersect successively with $p-1$ general linear combinations of these equations. At the $a$th step every component of $S_{a-1}$ has dimension $k-a>q$, and hence none is contained in the base locus. The resulting cycle $S_{p-1}$ has degree $e^{p-1}\deg S$ by B\'ezout's theorem \cite[Section~8.4]{Ful}. Each $X$ in the sum lies in its support and has the same dimension, which proves the claim.

Taking $S=\mathcal C$, we obtain
\[
 b_{j-1}-b_j\le (d^k-1)(\deg\mathcal C)(q+1)^{p-1}s^{p-2}d^{-j}.
\]
Summing from $j=n+1$ to infinity gives \eqref{redrate}.

The same computation settles one of the two extreme cases. If $V\subseteq\E$, every $V_j$ lies in any fixed hypersurface $S$ containing $\E$. We get
\[
     b_j\le(\deg S)(q+1)^{p-1}s^{p-2}d^{-j}\longrightarrow0 .
\]
Conversely, suppose $V\not\subseteq\E$. In \cite[Theorem~6.1 and Lemma~6.10]{DS08} take $X=\PP^k$, $g=f$ and $m=1$. The exceptional set is then $\E$. By that lemma $V_j$ contains a pure $q$-dimensional algebraic set of degree at least $\theta d^{(k-q)j}$, where $\theta>0$ is independent of $j$. Hence $b(V)\ge\theta/s$.

At the other extreme, $b(V)=1$ means that every $W_j$ is reduced, by monotonicity and $b_0=1$. A multiple component of $W_j$ lies in $\Crit(f^j)$ and its image is a component of $V$ in the branch locus, by Lemma~\ref{trace}. Conversely let $Y$ be such a component of $V$. The finite map $\Crit(f^j)\cap(f^j)^{-1}Y\to Y$ is surjective, so one of the components of its source maps onto $Y$. This component has dimension $q$ and is thus a component of $V_j$. By the same lemma its coefficient in $W_j$ exceeds one.
\end{proof}

In particular, $\# f^{-j}(a)=b(\{a\})d^{kj}+O(d^{(k-1)j})$, with $b(\{a\})>0$ if and only if $a\notin\E$. For points with Zariski dense backward orbit this recovers the growth rate in \cite[arXiv version, Corollary~1.21]{Xie} on $\PP^k$.

One may ask whether $b(V)>0$ already implies that $Q_j(V)\to T^p$. Consider $f(z)=z^d$ on $\PP^1$ and $V=\{0,1\}$. There are $d^j+1$ distinct inverse images, so $b(V)=1/2$. But $0$ has multiplicity $d^j$ and hence $Q_j(V)$ has mass $1/2$ at $0$ for every $j$, while the Green measure is supported on the unit circle.

\subsection{Equidistribution after removal of multiplicities}
Discarding all multiplicities at once would give an error of mass $1-b_n$, in general bounded away from zero. There is a useful intermediate cycle, namely the full pullback of $V_m$ by $f^{n-m}$. It lies between $V_n$ and $W_n$ and differs from $V_n$ by only $b_m-b_n$ in normalized mass.

\begin{lem}\label{redmeasure}
Fix the averaging data in \eqref{Kdef}. For all $0\le m\le n$ and $i=n-m$,
\begin{equation}\label{redsplit}
 b_n\dual{\frac{[V_n]}{\deg V_n}-T^p}2
       \le C\bigl(d^{-i}+\|K_i(W_m)\|+b_m-b_n\bigr).
\end{equation}
\end{lem}
\begin{proof}
For $i=n-m$ the reduction of $(f^i)^*V_m$ is $V_n$. With a common denominator we have
\[
 \frac{[(f^i)^*V_m]}{d^{pn}\deg V}=b_m Q_i(V_m),\qquad
 \frac{[V_n]}{d^{pn}\deg V}=b_n\frac{[V_n]}{\deg V_n}.
\]
Thus $b_mQ_i(V_m)-b_n[V_n]/\deg V_n$ is positive of mass $b_m-b_n$. Its difference from $(b_m-b_n)T^p$ has dual norm at most $C(b_m-b_n)$, which gives
\[
 b_n\dual{\frac{[V_n]}{\deg V_n}-T^p}2
       \le b_m\dual{Q_i(V_m)-T^p}2+C(b_m-b_n).
\]
It remains by \eqref{error} to bound $b_m\|K_i(V_m)\|$. With the same averaging data for both cycles, $W\mapsto(\deg W)K_i(W)$ is additive and positive on effective cycles. Apply this to $W_m-V_m\ge0$ and use $\deg V_m=b_m\deg W_m$ to get $b_m K_i(V_m)\le K_i(W_m)$.
\end{proof}

\Needspace{15\baselineskip}
\begin{proof}[Proof of \tc]
It remains, in view of Lemma~\ref{reddegree}, to prove the assertions on equidistribution. Suppose $Q_n(V)\to T^p$. Necessarily $b(V)>0$, for otherwise $V\subseteq\E$ and all the $Q_n(V)$ are supported on $\E$. This is impossible since the trace measure of $T^p$ is a probability measure giving no mass to $\E$ by \cite[Corollary~1.3]{DNS}.

The point of retaining $W_m$ in \eqref{redsplit} is that we can now apply Lemma~\ref{compare} to $V$ itself. With the same averaging data throughout and $R=\omega^r$, it gives for $i=n-m$
\[
 \bigl|\,\|K_i(W_m)\|-\|K_n(V)\|\,\bigr|\le Cd^{-i}.
\]
The other error satisfies $0\le b_m-b_n\le b_m-b(V)\le C_Vd^{-m}$ by \eqref{redrate}. Choose $m=\lf{n/2}$ and divide \eqref{redsplit} by $b_n\ge b(V)>0$. We find
\[
 \dual{\frac{[V_n]}{\deg V_n}-T^p}2
         \le C_V\bigl(d^{-n/2}+\|K_n(V)\|\bigr).
\]
The right hand side tends to zero by Corollary~\ref{masscriterion}\textup{(i)}, proving weak convergence.

If $\dual{Q_n(V)-T^p}2=O(e^{-an})$, take $\lambda=\min\{e^a,\sqrt d\}$. Then $1<\lambda<d$, so Corollary~\ref{masscriterion}\textup{(ii)} yields $\|K_n(V)\|=O(\lambda^{-n})$, as desired.
\end{proof}

\subsection{Volumes and branch values}\label{branchvol}
We return to the volume question following \cite[Conjecture~3.1]{DS}. If $Q_n(V)\to T^p$ weakly, as in \ta\ or \tb, then by \tc
\[
 \frac{[V_n]}{d^{pn}\deg V}
   = b_n\frac{[V_n]}{\deg V_n}\longrightarrow b(V)T^p
 \quad\text{weakly}.
\]
Let $\theta$ be any smooth Hermitian form on $\PP^k$ and $U$ an open set such that $(T^p\wedge\theta^q)(\partial U)=0$. Taking trace measures with respect to $\theta$, we obtain
\begin{equation}\label{vollimit}
 \lim_{n\to\infty}\frac{\operatorname{Vol}_\theta(V_n\cap U)}{d^{pn}\deg V}
    = b(V)\int_U T^p\frac{\theta^q}{q!},\qquad
 \operatorname{Vol}_\theta(V_n\cap U)=\int_{V_n\cap U}\frac{\theta^q}{q!}.
\end{equation}
For $V,V'$ of the same degree and codimension satisfying the convergence assumption, the limiting ratio in $U$ is thus $b(V)/b(V')$ if the integral in \eqref{vollimit} is positive. Counting multiplicities gives the limit one.

For fixed $j\ge1$ the condition $\dim(V\cap f^j(\Crit(f^j)))=q$ is closed in the Chow space by upper semicontinuity and fails for a general translate of $V$. Outside the countable union of these loci, $b(V)=1$ by Lemma~\ref{reddegree}. Intersecting with the open set in \ta, we get equality of the two limits for very general reduced targets.

Does this equality hold on some nonempty Zariski open set? Take $f(z)=z^2+1$ on $\PP^1$ and $a_s=f^s(0)$, $s\ge1$. The only finite value having just one inverse image is $1$. Since the orbit of $0$ has no repetitions, $1\in f^{-j}(a_s)$ exactly when $j=s-1$. We lose one point at step $s$ and none at any other step. Thus
\[
   \# f^{-n}(a_s)=(2^s-1)2^{n-s}\quad(n\ge s),\qquad
                   b(\{a_s\})=1-2^{-s}.
\]
The backward orbit of each $a_s$ is infinite, so \tb\ and \tc\ give exponential equidistribution for the reduced inverse images. Yet every nonempty Zariski open set in $\PP^1$ contains $a_s,a_t$ with $s\ne t$, for which
\[
 \lim_{n\to\infty}\frac{\# f^{-n}(a_s)}{\# f^{-n}(a_t)}
           =\frac{1-2^{-s}}{1-2^{-t}}\ne1 .
\]

\medskip
\noindent\textbf{Acknowledgments}\par\nobreak
\smallskip
\noindent We are grateful to Professor Fusheng Deng for his kind and thoughtful advice.\par

\medskip
\noindent\textbf{Declaration on the use of AI assistance}\par\nobreak
\smallskip
\noindent ChatGPT assisted the authors in exploring and assessing proof ideas, drafting and revising the manuscript, and reviewing its mathematical exposition. In particular, building on the authors’ idea of using structural discs, ChatGPT developed the subsequent proof strategy and provided a detailed proof. It also assisted with literature searches, checking bibliographic details, locating relevant results, and clarifying the relationship between the present work and earlier research. The authors take full responsibility for the mathematical results, all proofs, and the final content of the paper.\par

\end{document}